\documentclass[12pt, reqno]{amsart}
\usepackage{amsmath, amsthm, amscd, amsfonts, amssymb, graphicx, xcolor, mathrsfs, tikz-cd}
\usepackage[bookmarksnumbered, colorlinks, plainpages]{hyperref}
\hypersetup{colorlinks=true,
linkcolor = blue,
citecolor = black,
}
\usepackage[all]{xy}

\newcommand{\Ad}{\mathrm{Ad}}

\newcommand{\Ker}{\textrm{Ker}}

\newcommand{\benum}{\begin{enumerate}}
\newcommand{\eenum}{\end{enumerate}}

\newcommand{\R}{\mathbb{R}}

\newcommand{\C}{\mathbb{C}}
\newcommand{\Z}{\mathbb{Z}}
\newcommand{\N}{\mathbb{N}}

\newcommand{\gl}{\mathfrak{gl}}

\newcommand{\Hom}{\mathrm{Hom}}
\newcommand{\End}{\mathrm{End}}

\newcommand{\PGL}{\mathrm{PGL}}
\newcommand{\SU}{\mathrm{SU}}
\newcommand{\U}{\mathrm{U}}
\newcommand{\GL}{\mathrm{GL}}
\newcommand{\SO}{\mathrm{SO}}

\newcommand{\m}{\mathfrak{m}}

\newcommand{\fs}{\mathfrak{S}}

\newcommand{\specc}{\widehat{S}^{p,q}_{\mathbf{b}}}
\newcommand{\speccqq}{\widehat{S}^{q,q}_{\mathbf{b}}}
\newcommand{\specr}{\widetilde{S}^{p,q}_{\mathbf{b}}}

\newtheorem{theorem}{Theorem}[section]
\newtheorem{lemma}[theorem]{Lemma}
\newtheorem{proposition}[theorem]{Proposition}
\newtheorem{corollary}[theorem]{Corollary}
\theoremstyle{definition}
\newtheorem{definition}[theorem]{Definition}
\newtheorem{example}[theorem]{Example}

\theoremstyle{remark}
\newtheorem{remark}[theorem]{Remark}

\numberwithin{equation}{section}

\newtheorem*{theorem*}{Theorem}
\begin{document}
\setcounter{page}{1}

\centerline{}

\centerline{}

\title[Spectral and cameral data for $\mathrm{U}(p,q)$-Higgs bundles]{Spectral and cameral data for $\mathrm{U}(p,q)$-Higgs bundles via central gerbe extensions}

\author[A. Fr\"{u}h]{Alexander Fr\"{u}h}
\email{afruh99@gmail.com}
\address{Faculty of Mathematics, University of Santiago de Compostela, Santiago de Compostela, Spain.}

\author[A. Pe\'{o}n-Nieto]{Ana Pe\'{o}n-Nieto}
\email{ana.peon@usc.es}
\address{Faculty of Mathematics, University of Santiago de Compostela, Santiago de Compostela, Spain.}



\thanks{The authors acknowledge support from the following funding schemes:  Proyectos de Generación del Conocimiento 2023  project  ref.  PID2023-147785NA-I0, funded by  MICIU/AEI
/10.13039/501100011033 and the 
FSE+; Proyectos de Colaboración Internacional 2024, project ref. PCI2024-155049-2, funded by 
MICIU/AEI
/10.13039/501100011033 y
Cofunded by the European Union; and Proyectos de Consolidación Investigadora 2022, project ref. CNS2022-136042, funded by MICIU/AEI
/10.13039/501100011033 and the European Union
NextGenerationEU/PRTR}

\begin{abstract}
    We introduce central gerbe extensions as a tool for studying the Hitchin
fibration on the moduli space of $\mathrm{U}(p,q)$-Higgs bundles over a smooth
projective curve of genus $g>1$. We show that for $p>q$ the regular locus is a
central extension of gerbes. Its centre is governed by the quasi-split group
$\mathrm{U}(q+1,q)$, and its quotient is a relative moduli stack of
quasi-parabolic $\mathrm{PGL}(p-q,\mathbb{C})$-bundles. This gives a hands-on way to study cameral data in the non-quasi-split
case $|p-q|\geq 2$, where regular centralisers are non-abelian,
complementing the general description of Hameister--Morrissey. We also make cameral data explicit in the quasi-split
cases $|p-q|<2$. In parallel, we describe spectral data for $\mathrm{U}(p,q)$
and realise the moduli space birationally as an étale projective bundle. From
this we deduce that generic Hitchin fibres are irreducible, and we describe
their geometry. As a by-product, we give a new existence proof for stable
$\mathrm{U}(p,q)$-Higgs bundles whenever the Toledo invariant satisfies the
Milnor--Wood inequality, including the case of vanishing Toledo invariant.
\end{abstract}

\maketitle
\tableofcontents

\section{Introduction}

The seminal papers of \cite{Hitchin1} and \cite{Hitchin2} introduced the moduli space of Higgs bundles on a complex projective curve, together with its structure as an integrable system via the Hitchin fibration. It has become a cornerstone in the contemporary study of geometry, sitting at the interface of differential and algebraic geometry, geometric representation theory, and mathematical physics.

In the usual setting, a Higgs bundle has an associated complex structure group $G$, but even from the beginning of the subject in \cite{Hitchin1}, an important variant has been studied associated to a real form $G_\R$ of $G$. $G_\R$-Higgs bundles are the correct objects needed to formulate the non-abelian Hodge correspondence for the group $G_\mathbb{R}$ \cite{Simpson}, and are defined via the isotropy representation for $G$ associated to the real form. Concretely, the anti-holomorphic involution fixing $G_\mathbb{R}$ in $G$ is exchanged under hyperkähler rotation with the data of a \emph{holomorphic} involution on $G$.

In addition to their role in the study of character varieties for $G_\mathbb{R}$
\cite{GPGMIR}, moduli spaces of $G_\mathbb{R}$-Higgs bundles provide a source of
$(B,A,A)$-branes for mirror symmetry \cite{HT,KW,Hitchin4}, and natural examples
for a relative version of the Dolbeault geometric Langlands conjecture
\cite{HLM,CHY}, in the spirit of \cite{BZSV}. In \cite{LeePN}, the second author
and Lee relate the spectral data of $\mathrm{U}(p,q)$-Higgs bundles to modules
over the even Clifford algebra of a conic fibration. This links
$\mathrm{U}(p,q)$-Higgs bundles to the Diaconescu--Donagi--Pantev correspondence
\cite{DDP} between Hitchin systems and Calabi--Yau intermediate Jacobian
fibrations. Such correspondences originate in B-model large $N$ duality
\cite{DDP+}. Each of these applications requires a detailed understanding of
the Hitchin fibration on the moduli space. Unlike in the complex case, this
fibration is no longer an integrable system, and its fibres need not be abelian
varieties. The explicit description of the $\mathrm{U}(p,q)$-Hitchin fibres given
here, in particular for $|p-q|\geq 2$, is a natural first step towards making
such correspondences explicit for real forms with non-abelian regular
centralisers.

Nevertheless, the tools from spectral data \cite{Hitchin2}, \cite{BNR} and cameral data \cite{DG}, \cite{Ngo2} can still be used to study the $G_\R$-Hitchin map. A great number of examples have been studied using spectral data \cite{HS}, \cite{Schaposnik}, \cite{Branco},  \cite{BS}, \cite{BBS}. Meanwhile, work of the second author and García-Prada establishes a general cameral description for the $G_\R$-Hitchin fibration when $G_\R$ is quasi-split \cite{GPPN}, and the first author has extended this to describe abelianised cameral data for arbitrary $G_\R$ \cite{Fruh}. A general form of the regular $G_\R$-Hitchin fibre is known \cite{HM} but the geometry of the fibre is not clear from this description.

In this paper, we will investigate in detail the real forms $G_\R = \U(p,q)$ of $\GL(n;\C)$, the unitary groups of signature $(p,q)$. For $n =p+q$ fixed, the groups $\U(p,q)$ form an inner class of real forms of $\GL(n,\C)$, which are quasi-split exactly when $|p-q| \leq 1$. The moduli spaces of semistable $\U(p,q)$-Higgs bundles were constructed and their global properties were studied in \cite{BGPG}. They play a specific role in determining wobbliness of components of the nilpotent cone for $\GL(n,\C)$, as shown by the second author in \cite{Peon-Nieto3}.  The $\U(p,q)$-Hitchin fibration has been studied in detail only in the quasi-split cases \cite{Peon-Nieto1}, \cite{Schaposnik} (although see the sketch for $\SU(p,q)$ given by the first author in \cite{Fruh}, and the cyclic quiver spectral data of the second author and Lee in \cite{LeePN}). 

We study the $\U(p,q)$-Hitchin fibration from two perspectives. The first is more familiar, and involves decomposing the spectral data for the $\U(p,q)$-Hitchin fibres into a strictly abelian part ($\U(q,q)$-spectral data, as studied in \cite{Schaposnik}), a strictly non-abelian part (rank $(p-q)$ vector bundles on the curve), and extension data. This is similar to the spectral data for $\SO(p,q)$ calculated in \cite{BS}. In the second perspective, we calculate the cameral data explicitly in the quasi-split cases using \cite{GPPN}, and (for $p > q$) describe the regular $\U(p,q)$-Hitchin fibration using a central gerbe extension \cite{Yekutieli}. The role of the centre is played by the $\U(q+1,q)$-Hitchin fibration, which extends a relative moduli of quasi-parabolic $\PGL(r,\C)$-bundles to produce a full cameral description for $\U(p,q)$. Similar constructions will also be possible for other non-quasi-split real forms and to describe certain parts of the singular locus of the Hitchin fibration; the $\U(p,q)$-case provides a simple first example. This construction is also related to the Picard stack action on the moduli stack of $\GL(n,\C)$-Higgs bundles constructed in \cite{Ngo1}.

We work primarily with the moduli stack of $\U(p,q)$-Higgs bundles, rather than the coarse moduli space. We give a concrete description of the moduli stack, and give a global version of our spectral decomposition into abelian and non-abelian parts via a ``kernel-quotient'' map; this essentially makes fully explicit the abelianisation construction of \cite{Fruh}. We deduce descriptions for the coarse moduli spaces using a generic stability result, which in particular proves existence of stable $\U(p,q)$-Higgs bundles for Toledo invariant $0$, a case inaccessible to the techniques of \cite{BGPG}. We also give an explicit birational description of the geometry of generic $\U(p,q)$-Hitchin fibres for arbitrary values of $p$ and $q$.

\subsection*{Main results}
Throughout, we assume $p>q$ and set $r=p-q$. For ${\bf b}$ in the open subset $B^{sm}_{p,q}$ of the Hitchin base (Section~\ref{SpectralCurvessbn}), let $D_{\bf b}\subset\Sigma$ be the set of $4q(g-1)$ zeroes of the top coefficient $b_q\in H^0(\Sigma,K^{2q})$, and let $C_{\bf b}$ be the associated $q$-sheeted cover of $\Sigma$ defined by \eqref{IntSpectraleqn}.

\begin{theorem*}[Theorem~\ref{CentralExtensionthm}, Propositions~\ref{PicardActionprp}, \ref{PicardQuotientprp} and~\ref{CentralExtensionSUpqprp}]
The gerbe $[\mathfrak{m}^{reg}_{p,q}\otimes K/H_{p,q}]$ of regular $\U(p,q)$-Higgs fields over the Chevalley base $\mathfrak{c}_{p,q;K}$ is a central extension of gerbes, whose centre is the gerbe governing the quasi-split group $\U(q+1,q)$. Globally, the Picard stack ${\bf P}^\sigma_+(q+1,q)$ of $\U(q+1,q)$-spectral data, namely of line bundles on the nodal curves $C_{\bf b}\cup\Sigma$, acts on ${\bf M}^{sm}(p,q)$ preserving the regular locus. The fibre over ${\bf b}$ of the quotient of the regular locus by this action is the stack ${\bf Q}(D_{\bf b},r)$ of quasi-parabolic $\PGL(r,\C)$-bundles on $\Sigma$ with flags at $D_{\bf b}$. The analogous statements hold for $\SU(p,q)$.
\end{theorem*}

Thus the regular fibre splits into abelian central data, coming from the quasi-split form $\U(q+1,q)$, and non-abelian parabolic data. In contrast, the abelianised cameral data of \cite{Fruh} reduces to a line bundle on $C_{\bf b}$ and a line bundle on $\Sigma$ (Corollary~\ref{Upqcamcor}), and loses precisely the extension data recorded by the parabolic structure. 

The approach of this theorem applies whenever the centre of a non-abelian regular centraliser is controlled by a quasi-split subgroup, and we expect it to describe other non-quasi-split real forms, as well as certain strata of the singular locus of the Hitchin fibration, complementing the general description of \cite{HM}. Nonetheless, Example~\ref{SOpqex} shows that for $\SO(p,q)$ with $p>q+2$ the right notion is a non trivial generalisation of our results hereby, and pinpoints the mechanism that must be modified in general.

\begin{theorem*}[Proposition~\ref{RegSpecCorrprp} and Theorem~\ref{QSCameralthm}]
For ${\bf b}\in B^{sm}_{p,q}$, the regular $\U(p,q)$-Hitchin fibre is a fibre bundle over ${\bf N}(r)\times{\bf Pic}^\sigma_+(S^{sm}_{\bf b})$ with fibre $(\C^r\setminus\{0\})^{4q(g-1)}$. In the quasi-split cases, cameral data is completely explicit:
\begin{itemize}
    \item[(i)] for $p=q+1$, the regular fibre is the Picard stack of line bundles on the nodal curve $C_{\bf b}\cup\Sigma$;
    \item[(ii)] for $p=q$, the fibre decomposes into $2^{4q(g-1)}$ open and closed substacks, each a torsor under ${\bf Pic}(C_{\bf b})$, indexed by sign patterns $\epsilon\colon D_{\bf b}\to\{\pm1\}$; the Toledo invariant on the component indexed by $\epsilon$ is $\tau=2q(g-1)-|\epsilon^{-1}(-1)|$.
\end{itemize}
\end{theorem*}

Our second perspective is spectral. The kernel-quotient map decomposes a $\U(p,q)$-Higgs bundle into a strictly abelian part (a $\U(q,q)$-Higgs bundle), a strictly non-abelian part (the rank $r$ kernel of the Higgs field) and extension data, and identifies an open substack of ${\bf M}(p,q)$ with the total space of a universal extension bundle over ${\bf N}(r)\times{\bf M}^\circ(q,q)$ (Proposition~\ref{DecompUnivprp}). Combined with a generic stability result for extensions (Proposition~\ref{UpqLangeprp}), this yields the following.

\begin{theorem*}[Proposition~\ref{stabledecompprp} and Theorem~\ref{StableHitchinFibrethm}]
Suppose the topological invariants $(p,q;a,b)$ satisfy the Milnor--Wood inequality strictly, and set $d=a-b-2q(g-1)$. Then $M^s(p,q;a,b)$ contains a non-empty open subscheme which is open in an \'etale projective bundle over $N^*(r;d)\times M^{sm}(q,q;b+2q(g-1),b)$, with fibres the projectivised spaces of $\tilde{A}_1$-extensions. Moreover, for ${\bf b}\in B^{sm}_{p,q}$, the Hitchin fibre $(h^{ss}_{p,q})^{-1}({\bf b})$ is irreducible and birational to an \'etale projective bundle over $N^{ss}(r;d)\times\mathrm{Pic}^{\sigma,e}_+(S^{sm}_{\bf b})$, where $e=2b+4q^2(g-1)$.
\end{theorem*}

\begin{theorem*}[Corollary~\ref{ToledoZerocor} and Remark~\ref{ToledoZerormk}]
For all $p,q\geq 0$, stable $\U(p,q)$-Higgs bundles with vanishing Toledo invariant exist. For $p=q$, some of them are strictly semistable as $\GL(2p,\C)$-Higgs bundles.
\end{theorem*}

\section{Preliminaries on moduli spaces of \texorpdfstring{$\U(p,q)$}{U(p,q)}-Higgs bundles}\label{Prelimssbn}

We fix a smooth projective algebraic curve $\Sigma$ over $\mathbb{C}$ of genus $g > 1$, and we denote its canonical line bundle by $K$.

We recall the theory of $\U(p,q)$-Higgs bundles as developed in \cite{BGPG}. 

We begin by recalling the definition of a $\U(p,q)$-Higgs bundle.

\begin{definition}\label{UpqHiggsdef}
    A \emph{$\U(p,q)$-Higgs bundle} on $\Sigma$ is a Higgs bundle of the form $(V \oplus W, \Phi)$, where $V$ and $W$ are vector bundles on $\Sigma$ of rank $p$ and $q$ respectively and the Higgs field $\Phi$ has the block form
    \begin{equation}\label{UpqHiggseqn}
        \Phi = \begin{pmatrix}
        0 & \beta \\
        \gamma & 0 
        \end{pmatrix}
    \end{equation}
    for $\beta \in H^0(\mbox{Hom}(W,V\otimes K))$ and $\gamma \in H^0(\mbox{Hom}(V,W\otimes K))$. 
\end{definition}

\begin{remark}\label{UpqHiggsrmk}
    We will in general assume that $p \geq q$; the data of a $\U(q,p)$-Higgs bundle is equivalent to that of a $\U(p,q)$-Higgs bundle. We will usually denote $n=p+q$ and $r=p-q \geq 0$. We will use the notation $\beta$ and $\gamma$ for a given $\U(p,q)$-Higgs bundle $(V \oplus W, \Phi)$ to denote the block-entries of $\Phi$ belonging to $\mbox{Hom}(W,V\otimes K)$ and $\mbox{Hom}(V,W\otimes K)$ respectively, as in (\ref{UpqHiggseqn}), with any appropriate additional annotations (e.g. $\beta_1$ and $\gamma_1$ for $\Phi_1$).
\end{remark}

The definition above is motivated by non-abelian Hodge theory, and can be derived from the isotropy representation associated to $\U(p,q)$ \cite[Section 3.2]{BGPG}. Namely, if $\sigma$ is the anti-holomorphic involution on $\GL(n,\mathbb{C})$ fixing $\U(p,q)$ and $\tau$ is the involution fixing the compact form $\U(n)$ of $\GL(n,\mathbb{C})$, then $\theta = \sigma\tau$ is the holomorphic involution on $\GL(n,\mathbb{C})$ determined by conjugation by
\begin{equation}\label{isotropyinveqn}
    \begin{pmatrix}
        I_p & 0\\
        0 & -I_q
    \end{pmatrix}.
\end{equation}
The \emph{isotropy representation} associated to $\U(p,q)$ is then the representation of the $\theta$-fixed subgroup $H_{p,q}$ of $\GL(n,\mathbb{C})$ on the subspace $\mathfrak{m}_{p,q} \subseteq \mathfrak{gl}(n,\mathbb{C})$ of $\theta$-anti-invariants. Explicitly, the group 
\begin{equation}
    \label{eq:Hpq}
    H_{p,q}:= (\GL(p+q)^\theta) = \GL(p,\mathbb{C}) \times \GL(q,\mathbb{C})
\end{equation}
acts by conjugation on the space $\mathfrak{m}_{p,q}$ consisting of matrices of the block form
\begin{equation}\label{isotropyrepeqn}
    \begin{pmatrix}
        0_p & A_1\\
        A_2 & 0_q
    \end{pmatrix}
\end{equation}
where $A_1$ is a $p \times q$ matrix and $A_2$ is a $q \times p$ matrix. The data of a $\U(p,q)$-Higgs bundle on $\Sigma$ is equivalent to that of a pair $(P, \Phi)$, where $P$ is a principal $H_{p,q}$-bundle on $\Sigma$ and $\Phi$ is a global section of the vector bundle $(P \times^{H_{p,q}} \mathfrak{m}_{p,q}) \otimes K$. 

It will be useful to have terminology which does not fix the rank of the vector bundles involved (i.e. allows the integers $p$ and $q$ to vary); this can be done using quiver bundles, as in \cite{Gothen}. Let $Q$ be a quiver with vertices $Q_v$ and arrows $Q_a$, and with source and target maps $s:Q_v \rightarrow Q_a$ and $t:Q_v \rightarrow Q_a$ respectively. We have the following definition as in \cite{Gothen}.

\begin{definition}\label{AIIIHiggsdef}
    A \emph{($K$-twisted) $Q$-bundle} is a collection $((V_i)_{i\in Q_v}, (\phi_\alpha)_{\alpha \in Q_a})$ of vector bundles $V_i$ on $\Sigma$ for each $i \in Q_v$ and homomorphisms $\phi_\alpha:V_{s(\alpha)} \rightarrow V_{t(\alpha)} \otimes K$ for each arrow $\alpha \in Q_a$.
    
    A \emph{homomorphism of $Q$-bundles} from $((V_i)_{i\in Q_v},(\phi_\alpha)_{\alpha\in Q_a})$ to $((W_i)_{i \in Q_v},(\psi_\alpha)_{\alpha\in Q_a})$ is a collection $(f_i)_{i\in Q_v}$ of vector bundle homomorphisms $f_i:V_i \rightarrow W_i$ such that 
    \begin{equation}\label{AIIIHiggs1eqn}
        f_{t(\alpha)} \circ  \phi_\alpha = \psi_\alpha \circ f_{s(\alpha)}
    \end{equation}
    for each $\alpha \in Q_a$.
\end{definition}

From now on, we will exclusively work with the extended Dynkin quiver $\tilde{A}_1$:
\begin{equation}\label{Quivereqn}
\tilde{A}_1\quad:=\quad\begin{tikzcd}
\circ \arrow[r, bend left] & \circ \arrow[l, bend left]
\end{tikzcd}
\end{equation}
An $\tilde{A}_1$-bundle is exactly a $\U(p,q)$-Higgs bundle for some choice of non-negative integers $p$ and $q$. 

\begin{remark}
    In this work, quiver bundles are used effectively as a bookkeeping tool; but the quiver bundle perspective is more fully studied in \cite{LeePN}, where the spectral data is given in terms of the quiver path algebra.
\end{remark}
\begin{remark}\label{UpqTopInvrmk}
As an $\tilde{A}_1$-bundle $(V\oplus W,\Phi)$ is defined in terms of two vector bundles, it has four independent topological invariants. We will denote the tuple of these invariants by $(p,q;a,b)$; here, $p$ is the rank of $V$, $q$ is the rank of $W$, $a$ is the degree of $V$, and $b$ is the degree of $W$.
\end{remark}

An important topological invariant which affects the moduli theory for $\tilde{A}_1$-bundles is the Toledo invariant \cite{BGPG}.

\begin{definition}\label{Toledodef}
    The \emph{Toledo invariant} of an $\tilde{A}_1$-bundle $(V \oplus W, \Phi)$ on $\Sigma$ is
    \begin{equation}\label{Toledoeqn}
        \tau (V \oplus W,\Phi) = \tau(p,q;a,b) = 2\frac{qa-pb}{p+q}.
    \end{equation}
\end{definition}

We recall the appropriate stability condition needed to describe moduli spaces of $\tilde{A}_1$-bundles, which is much the same as the usual stability conditions for vector bundles or $\GL(n,\mathbb{C})$-Higgs bundles.

\begin{definition}\label{AIIISemistabledef}
 An $\tilde{A}_1$-bundle $(V \oplus W,\Phi)$ on $\Sigma$ is \emph{semistable} if for all proper $\tilde{A}_1$-subbundles $(V' \oplus W', \Phi')$ of $(V \oplus W, \Phi)$ (or equivalently for all $V' \subseteq V$ and $W' \subseteq W$ such that $V' \oplus W'$ is $\Phi$-invariant), the slope stability condition 
 \begin{equation}\label{AIIISemistableeqn}
    \mu(V' \oplus W') \leq \mu(V \oplus W)
\end{equation}
 is satisfied; the \emph{slope} $\mu$ here is defined to be
\begin{equation}\label{slopeeqn}
    \mu(E)=\frac{\mbox{deg}(E)}{\mbox{rank}(E)}.
\end{equation} 
We say $(V \oplus W,\Phi)$ is \emph{stable} if the inequality (\ref{AIIISemistableeqn}) is always strict.
\end{definition}

\begin{remark}\label{SSUpqrmk}
In fact, a $\U(p,q)$-Higgs bundle is semistable if and only if it is semistable when viewed as a $\GL(n,\mathbb{C})$-Higgs bundle, and, if $\tau \neq 0$ or $p \neq q$, it is stable if and only if it is stable as a $\GL(n,\mathbb{C})$-Higgs bundle. See \cite[Theorem 2.3]{Gothen} and Remark \ref{ToledoZerormk} below.
\end{remark}

\begin{remark}\label{Simplermk}
    As is the case for vector bundles, stability of $\tilde{A}_1$-bundles implies that any endomorphism of a stable $\tilde{A}_1$-bundle is multiplication by a constant scalar in $\mathbb{C}$.
\end{remark}

The existence of semistable $\tilde{A}_1$-bundles is controlled by the Toledo invariant.

\begin{theorem}\label{SSExistencethm}\cite[Theorem A(1)]{BGPG}
    Semistable $\tilde{A}_1$-bundles on $\Sigma$ with Toledo invariant $\tau$ exist if and only if the \emph{Milnor-Wood inequality}
    \begin{equation}\label{MWeqn}
        |\tau| \leq 2q(g-1) 
    \end{equation}
    is satisfied. 
    
     Stable $\U(q,q)$-Higgs bundles with Toledo invariant $\tau$ exist whenever (\ref{MWeqn}) is satisfied, while for $p > q$, stable $\U(p,q)$-Higgs bundles with Toledo invariant $\tau$ exist if and only if (\ref{MWeqn}) is satisfied as a strict inequality.
\end{theorem} 

\begin{remark}\label{SSExistencermk}
    We have corrected a slight misstatement in \cite[Theorem A(1)]{BGPG} here - as we show in Corollary \ref{ToledoZerocor}, stable $\tilde{A}_1$-bundles of Toledo invariant $0$ exist for all values of $p$ and $q$. Indeed, this is not prohibited by Theorems 6.1 and 6.5 of \cite{BGPG}.
\end{remark}

We have the other usual definitions associated with a stability condition, required to describe the moduli space of semistable objects.

\begin{definition}\label{JHdef}
    A \emph{Jordan-H\"{o}lder filtration} for a semistable $\tilde{A}_1$-bundle $(V \oplus W,\Phi)$ on $\Sigma$ is a filtration of $V \oplus W$ by $\Phi$-invariant subbundles of the form
    \begin{equation}\label{JHeqn}
        0=V_0\oplus W_0 \subsetneq V_1 \oplus W_1 \subsetneq ... \subsetneq V_m \oplus W_m = V \oplus W
    \end{equation}
    such that each induced $\tilde{A}_1$-bundle $(V_i/V_{i-1} \oplus W_i/W_{i-1},\Phi_i)$ is stable and
    \begin{equation}
        \mu(V_i/V_{i-1} \oplus W_i/W_{i-1}) = \mu(V \oplus W).
    \end{equation}
\end{definition}

\begin{definition}\label{AGradeddef}
    The \emph{associated graded $\tilde{A}_1$-bundle} of a semistable $\tilde{A}_1$-bundle $(V \oplus W,\Phi)$ on $\Sigma$ is the $\tilde{A}_1$-bundle defined by
    \begin{equation}\label{AGradedeqn}
        \mbox{gr}(V \oplus W,\Phi) = \bigoplus_{i=1}^m (V_i/V_{i-1} \oplus W_i/W_{i-1},\Phi_i),
    \end{equation}
    for some Jordan-H\"{o}lder filtration (\ref{JHeqn}).
\end{definition}

\begin{remark}\label{vJHrmk}
    Every semistable $\tilde{A}_1$-bundle admits a Jordan-H\"{o}lder filtration, and the $\tilde{A}_1$-bundle (\ref{AGradedeqn}) is independent of the choice of filtration (up to isomorphism) as in   \cite[Theorem 2.1]{Seshadri}, so that Definition \ref{AGradeddef} makes sense.
\end{remark}

\begin{definition}\label{vSequivalencedef}
    Two $\tilde{A}_1$-bundles are said to be \emph{S-equivalent} if their associated graded bundles are isomorphic.
\end{definition}

The main moduli-theoretic result for $\U(p,q)$-Higgs bundles is the following.

\begin{theorem}\label{UpqSchemethm}\cite[Theorem A(3)]{BGPG}, \cite[Theorem 2.8.1.2]{Schmitt}
     For each fixed set of topological invariants satisfying (\ref{MWeqn}), there exists a coarse moduli scheme $M^{ss}(p,q;a,b)$ parametrising S-equivalence classes of semistable $\U(p,q)$-Higgs bundles $(V \oplus W, \Phi)$ on $\Sigma$ such that $V$ has degree $a$ and $W$ has degree $b$. The scheme $M^{ss}(p,q;a,b)$ is a quasi-projective variety.

     If the topological invariants are such that stable $\U(p,q)$-bundles with these invariants exist (as in Theorem \ref{SSExistencethm}), $M^{ss}(p,q;a,b)$ contains a smooth open subscheme $M^{s}(p,q;a,b)$ parametrising isomorphism classes of stable Higgs bundles on $\Sigma$.
\end{theorem}

\begin{remark}\label{UpqSchemermk}
    This space was first constructed using analytic techniques in \cite{BGPG}. An algebraic construction can be deduced from the general results of \cite{Schmitt}, which in particular constructs the moduli spaces of $G_{\mathbb{R}}$-Higgs bundles for any real form $G_{\mathbb{R}}$. 
\end{remark}

We now consider how to relate the moduli space $M^{s(s)}(p,q;a,b)$ of (semi)stable $\U(p,q)$-Higgs bundles to the moduli space $H^{s(s)}(n;d)$ of (semi)stable $\GL(n;\mathbb{C})$-Higgs bundles.

By Remark \ref{SSUpqrmk}, there is a well-defined map
\begin{equation}\label{UpqtoGLneqn}
    j^{ss}:M^{ss}(p,q;a,b) \rightarrow H^{ss}(n;a+b)
\end{equation}
sending a point represented by an S-equivalence class of $\U(p,q)$-Higgs bundles to the point represented by the same S-equivalence class of $\GL(n,\mathbb{C})$-Higgs bundles. Provided $p \neq q$ or $a \neq 0$, the restriction of $j^{ss}$ to $M^{s}(p,q;a,b)$ has image in $H^{s}(n;a+b)$ and is a closed embedding, by \cite[Proposition 3.11]{BGPG}; thus we can identify $M^s(p,q;a,b)$ with its image in $H^{s}(n;a+b)$. 

The image of $j^{ss}$ is a component of the fixed point set of the involution $\Theta$ on $H^{ss}(n;a+b)$ sending a point represented by $(E,\Phi)$ to a point represented by $(E,-\Phi)$; specifically, it is the fixed point component of points $(E, \Phi)$ such that there is a vector bundle involution of $E$ sending $\Phi$ to $-\Phi$ with $+1$-eigenspace of dimension $p$ over each point $z \in \Sigma$ \cite{Schaposnik}. With respect to a splitting $E \cong V \oplus W$, this automorphism can be chosen to be
\begin{equation}\label{vbundleautomorphismeqn}
    \begin{pmatrix}
        I_V & 0 \\
        0 & -I_W
    \end{pmatrix}.
\end{equation}

There is also a closely related theory of $\SU(p,q)$-Higgs bundles.

\begin{definition}\label{SUpqHiggsdef}
    An \emph{$\SU(p,q)$-Higgs bundle} is a $\U(p,q)$-Higgs bundle $(V \oplus W, \Phi)$ such that $\det V \cong (\det W)^*$, i.e. $(V \oplus W, \Phi)$ also defines an $SL(n,\mathbb{C})$-Higgs bundle.
\end{definition}

\begin{remark}
   As $\deg(V) = -\deg(W)$, $\SU(p,q)$-Higgs bundles have only one independent topological invariant, which can be chosen to be the Toledo invariant $\tau = 2\deg(V)$ taking values in $2\mathbb{Z}$.
\end{remark}

An $\SU(p,q)$-Higgs bundle is said to be semistable if it is semistable as a $\U(p,q)$-Higgs bundle. Whenever the Toledo invariant $\tau$ satisfies the Milnor-Wood inequality (\ref{MWeqn}), there is a moduli space $M_0^{ss}(p,q;\tau)$ parametrising S-equivalence classes of semistable $\SU(p,q)$-Higgs bundles. Indeed, there is a map 
$$\det:M^{ss}(p,q;\tau/2,-\tau/2) \rightarrow \text{Jac}(\Sigma)$$
sending a $\U(p,q)$-Higgs bundle $(V \oplus W, \Phi)$ to its determinant line bundle $\det(V) \otimes \det(W)$; one can then identify $M_0^{ss}(p,q;\tau)$ with the fibre $\text{det}^{-1}(0)$ over the identity $0 \in \text{Jac}(\Sigma)$. In particular, $M_0^{ss}(p,q;\tau)$ is naturally identified with a closed subscheme of $M^{ss}(p,q;\tau/2,-\tau/2)$.

\section{The stack of \texorpdfstring{$\U(p,q)$}{U(p,q)}-Higgs bundles}\label{Moduliscn}
We give now a description of the stack of $\U(p,q)$-Higgs bundles on $\Sigma$, and define a map on an open substack which will allow us to relate the moduli of $\U(p,q)$-Higgs bundles to the moduli spaces of $\U(q,q)$-Higgs bundles and the moduli of vector bundles of rank $r = p-q$. We also explain how $\U(p,q)$-Higgs bundles arise in terms of extensions. 

\subsection{Construction of the moduli stack}

We will use the terminology of $\tilde{A}_1$-bundles as in Section \ref{Prelimssbn}.

\begin{definition}\label{RAIIIHdef}
    Let $X$ be a $\mathbb{C}$-scheme. A \emph{relative $\tilde{A}_1$-bundle} on $X \times \Sigma$ is a pair $(V_X \oplus W_X,\Phi_X)$, where $V_X$ and $W_X$ are vector bundles on $X \times \Sigma$ and $\Phi_X$ is a global section of $\End(V_X\oplus W_X) \otimes K_X$ of the form
    \begin{equation}\label{RAIIIH1eqn}
        \Phi_X = \begin{pmatrix}
        0 & \beta_X \\
        \gamma_X & 0 
        \end{pmatrix}
    \end{equation}
    for $\beta_X \in H^0(\mbox{Hom}(W_X,V_X\otimes K_X))$ and $\gamma_X \in H^0(\mbox{Hom}(V_X,W_X\otimes K_X))$; here $K_X$ denotes the pullback of $K$ to $X \times \Sigma$.
    
    If $V_X$ has rank $p$ and $W_X$ has rank $q$, $(V_X \oplus W_X,\Phi_X)$ is a \emph{relative $\U(p,q)$-Higgs bundle}.
\end{definition}

\begin{remark}\label{RAIIHrmk}
    We can define morphisms of relative $\tilde{A}_1$-bundles in a similar way to Definition \ref{AIIIHiggsdef}.
\end{remark}
\begin{remark}\label{RHToledormk}
    If $X$ is connected, we can define relative versions of the topological invariants; e.g., the Toledo invariant of a relative $\U(p,q)$-Higgs bundle $(V_X \oplus W_X,\Phi_X)$ on $X \times \Sigma$ for a connected scheme $X$ is the Toledo invariant of $((V \oplus W)|_{x \times \Sigma}, \Phi|_{x \times\Sigma})$ for any geometric point $x$ of $X$. For arbitrary $X$, these relative invariants can still be defined whenever the value of the invariant does not depend on the component of $X$.  
\end{remark}

\begin{definition}\label{UpqStackdef}
    The \emph{moduli stack} ${\bf M}$ \emph{of $\tilde{A}_1$-bundles on $\Sigma$} is the following category fibered in groupoids over $\mathbb{C}$:
    \begin{itemize}
        \item the objects over a $\mathbb{C}$-scheme $X$ are relative $\tilde{A}_1$-bundles on $X \times \Sigma$,
        \item the morphisms over a fixed morphism of $\mathbb{C}$-schemes $f:Y \rightarrow X$, from an object $(V_{Y} \oplus W_{Y},\Phi_{Y})$ over $Y$ to an object $(V_{X} \oplus W_{X}, \Phi_{X})$ over $X$, are isomorphisms of relative $\tilde{A}_1$-bundles from $(V_{Y} \oplus W_{Y},\Phi_{Y})$ to $(f^*V_{X} \oplus f^*W_{X}, f^*\Phi_{X})$.
    \end{itemize}

    For any non-negative integers $p$ and $q$, the full subcategory ${\bf M}(p,q)$ of ${\bf M}$ whose objects are relative $\U(p,q)$-Higgs bundles is the \emph{moduli stack of $\U(p,q)$-Higgs bundles on $\Sigma$}.
\end{definition}

This stack has an equivalent description based on \cite[Definition 2.3]{GPPN}, which we will consider in Section \ref{CGerbeExtsbn}.

\begin{remark}\label{UpqStackrmk}
    The stack ${\bf M}$ (and hence also the stack ${\bf M}(p,q)$ for any $p$ and $q$) is an algebraic stack, locally of finite type over $\mathbb{C}$ as in \cite[Theorem 7.18]{CMW}.

    We denote the full substack of ${\bf M}(p,q)$ whose objects are relative $\tilde{A}_1$-bundles with fixed topological invariants $(p,q;a,b)$ by ${\bf M}(p,q;a,b)$ (see Remark \ref{RHToledormk}). Similarly, we denote the stack of relative $\U(p,q)$-Higgs bundles of fixed Toledo invariant $\tau$ by ${\bf M}(p,q;\tau)$. 
\end{remark}

We can also derive a description of the stack of $\SU(p,q)$-Higgs bundles.

\begin{definition}
    The \emph{moduli stack ${\bf M}_0(p,q)$ of $\SU(p,q)$-Higgs bundles on $\Sigma$} is the stack-theoretic fibre of the map $\det:{\bf M}(p,q) \rightarrow {\bf Pic}(\Sigma)$ (sending a relative $\U(p,q)$-Higgs bundle to its determinant line bundle) over the $\mathbb{C}$-point of ${\bf Pic}(\Sigma)$ defined by the trivial line bundle $\mathcal O_\Sigma$.
\end{definition}

If we denote the moduli stack of Higgs bundles on $\Sigma$ by ${\bf H}$ (defined as in \cite[Section 7.4.1]{CMW}), there is a natural map of stacks ${\bf M} \rightarrow {\bf H}$ sending a relative $\tilde{A}_1$-bundle to the corresponding (usual) relative Higgs bundle.

\begin{remark}\label{UpqStack3rmk}
    By the same argument as \cite[Proposition 3.1]{Nitsure}, stability and semistability are open conditions on families of $\tilde{A}_1$-bundles; so ${\bf M}$ contains open substacks ${\bf M}^s$ (resp. ${\bf M}^{ss}$) whose objects over a $\mathbb{C}$-scheme $X$ are relative $\tilde{A}_1$-bundles $(V_X \oplus W_X,\Phi_X)$ on $X \times \Sigma$ such that $((V_X \oplus W_X)|_{x \times \Sigma}, \Phi_X|_{x \times\Sigma})$ is stable (resp. semistable) for any geometric point $x$ of $X$.
\end{remark}

For each tuple $(p,q;a,b)$ of topological invariants satisfying (\ref{MWeqn}), there is a canonical map $\rho:{\bf M}^{ss}(p,q;a,b) \rightarrow M^{ss}(p,q;a,b)$ to the coarse moduli space of Theorem \ref{UpqSchemethm} (see e.g. \cite[Remark 2.2.4.11]{Schmitt}).

\begin{lemma}\label{Upqgerbelem}
    The restriction to the stable locus $\rho:{\bf M}^s(p,q;a,b) \rightarrow M^s(p,q;a,b)$ is an \'{e}tale $\mathbb{G}_m$-gerbe.
\end{lemma}
\begin{proof}
    By Remark \ref{Simplermk}, the inertia stack of ${\bf M}^s(p,q;a,b)$ is constant, so in particular smooth on ${\bf M}^s(p,q;a,b)$.  Since $\rho$ is bijective on $\mathbb{C}$-points when restricted to ${\bf M}^s(p,q;a,b)$, and since $M^s(p,q;a,b)$ is non-singular, $\rho$ realises the rigidification of ${\bf M}^s(p,q;a,b)$ by its inertia stack, in the sense of \cite[Appendix A]{AOV}. The statement is then clear from \cite[Theorem A.1]{AOV} and \cite[Remark A.2]{AOV}.
\end{proof}

For $p > q$, the stack ${\bf M}(p,q)$ carries a ``kernel-quotient map'' compatible with the Hitchin map (which we will define in Section \ref{Hitchinscn}), which we will use to relate the structure of the Hitchin fibration of ${\bf M}(p,q)$ to that of ${\bf M}(q,q)$. We first must restrict to an open substack of ${\bf M}$.
\begin{definition}\label{FUpqStackdef}
    We define ${\bf M}^\circ$ to be the full subcategory of ${\bf M}$ whose objects over a $\mathbb{C}$-scheme $X$ are relative $\tilde{A}_1$-bundles $(V_X \oplus W_X, \Phi_X)$ on $X \times \Sigma$ such that $\gamma_X$ is surjective and $\beta_X$ is universally injective, i.e. $f^*\beta_X$ is injective for any morphism $f:Y \rightarrow X$.
\end{definition}

\begin{remark}\label{FUpqStackrmk}
    Note that surjectivity implies universal surjectivity for endomorphisms of sheaves, since the pullback functor is right-exact; so ${\bf M}^\circ$ is a fibered subcategory of ${\bf M}$.
\end{remark}
\begin{lemma}\label{FUpqStacklem}
    ${\bf M}^\circ$ is an open substack of ${\bf M}$.
\end{lemma}
\begin{proof} Let $X$ be a $\mathbb{C}$-scheme, and $(V_X \oplus W_X,\Phi_X)$ be a relative $\U(p,q)$-Higgs bundle on $X \times \Sigma$. We consider the exterior powers of the relevant maps:
\begin{equation}\label{FUpqStack1eqn}
    \wedge^q \gamma_X:\wedge^q V_X \rightarrow \wedge^q W_X \otimes K^q;
\end{equation}
\begin{equation}\label{FUpqStack2eqn}
    \wedge^q \beta_X:\wedge^q W_X \rightarrow \wedge^q V_X \otimes K^q.
\end{equation}
Let $\pi_X:X\times \Sigma \rightarrow X$ be the projection map. Let $Z \subseteq X \times \Sigma$ be the vanishing locus of $\wedge^q \gamma_X$; this is the locus over which $\gamma_X$ fails to be surjective. $Z$ is closed, and since $\pi$ is proper, $\pi(Z)$ is closed in $X$. Then $f^*\gamma_X$ is surjective for a morphism $f:Y \rightarrow X$ if and only if $f$ factors through the open inclusion $X \backslash \pi(Z) \subseteq X$.

Let $A$ be the $X$-scheme representing the functor
\begin{equation}\label{FUpqStack3eqn}
    \mathscr{H}om_{X \times \Sigma/X}\left(\mathcal O_{X \times \Sigma}, \wedge^q W_X^* \otimes \wedge^q V_X \otimes K^q\right),
\end{equation}
with zero-section $A_0$ as a linear $X$-scheme (using \cite[Section 7.7]{Grothendieck1}). Then $\wedge^q \beta_X$ determines a morphism $\wedge^q \beta_X:X \rightarrow A$; let $U \subseteq X$ be the open subscheme which is the preimage of $A\backslash A_0$ under this morphism. Then $f^*\beta_X$ is universally injective over $\Sigma$ for a morphism $f:Y \rightarrow X$ if and only if $f$ factors through $U \subseteq X$. Thus both conditions in Definition \ref{FUpqStackdef} are open.
\end{proof}

Denote by ${\bf N}(r)$ the stack of rank $r$ vector bundles on $\Sigma$.

\begin{proposition}\label{Decompositionprp}
    There is a morphism of stacks
    \begin{equation}\label{Decomposition1eqn}
        F_{p,q}:{\bf M}^\circ(p,q) \rightarrow {\bf N}(r) \times {\bf M}(q,q)
    \end{equation}
    defined on objects as follows: if $X$ is a $\mathbb{C}$-scheme, and $(V_X \oplus W_X, \Phi_X)$ is an object of ${\bf M}^\circ(p,q)(X)$, then
    \begin{equation}\label{Decomposition2eqn}
        F_{p,q}(V_X \oplus W_X,\Phi_X)=(\Ker(\Phi_X), ((V_X \oplus W_X)/\Ker(\Phi_X), \overline{\Phi}_X))
    \end{equation}
    where $\overline{\Phi}_X$ is the induced Higgs field on the quotient.

    We call this morphism the \emph{kernel-quotient map}.
\end{proposition}

\begin{proof}
    First, fix such an object $(V_X \oplus W_X,\Phi_X)$; we show that the right hand side of (\ref{Decomposition2eqn}) defines an object of ${\bf N}(r)(X) \times {\bf M}(q,q)(X)$. Let $N_X = \mbox{Ker}(\Phi_X)$.

Since $\beta_X$ is injective,
\begin{equation}\label{Decomposition3eqn}
    N_X = \mbox{Ker}(\gamma_X) \subseteq V_X
\end{equation}
so
\begin{equation}\label{Decomposition4eqn}
    (V_X \oplus W_X)/N_X=(V_X/N_X) \oplus W_X.
\end{equation}
As $N_X$ is a subsheaf of the locally free sheaf $V_X$, it is locally free, and moreover has rank $r=p-q$. Also, since $\gamma_X$ is surjective, it defines an isomorphism
\begin{equation}\label{Decomposition5eqn}
    V_X/N_X = V_X/\mbox{Ker}(\gamma_X) \cong W_X \otimes K
\end{equation}
and thus $V_X/N_X$ is locally free of rank $q$. It follows that $(V_X/N_X\oplus W_X,\overline{\Phi}_X)$ defines a relative $U(q,q)$-Higgs bundle on $X \times \Sigma$.

Next, we check that, for any morphism $f:Y \rightarrow X$, the object $F_{p,q}(f^*(V_X \oplus W_X),f^*\Phi)$ is isomorphic to $f^*F_{p,q}(V_X \oplus W_X,\Phi_X)$. By right-exactness of pullback of sheaves, we need only check that $f^*N_X = \Ker(f^*\Phi_X)$. Since $V_X/N_X$ is locally free, so in particular $\mbox{Tor}^X_1(\mathcal O_Y, f^*(V_X/N_X))$ vanishes, the short exact sequence
\begin{equation}\label{Decomposition6eqn}
\begin{tikzcd}
0 \arrow[r] & N_X \arrow[r] & V_X \arrow[r] & V_X/N_X \arrow[r] & 0
\end{tikzcd}
\end{equation}
pulls back to a short exact sequence
\begin{equation}\label{Decomposition7eqn}
\begin{tikzcd}
0 \arrow[r] & f^*N_X \arrow[r] & f^*V_X \arrow[r] & f^*(V_X/N_X) \arrow[r] & 0;
\end{tikzcd}
\end{equation}
that is,
\begin{equation}\label{Decomposition8eqn}
    f^*N_X = \mbox{Ker}(f^*\gamma_X) = \mbox{Ker}(f^*\Phi_X)
\end{equation}
where the latter equality follows from injectivity of $f^*\beta_X$.

It remains to observe that there is also a functorial assignment on morphisms of ${\bf M}^\circ(p,q)$ compatible with the assignment on objects; this is straightforward.
\end{proof}

\begin{remark}\label{UqqMfrmk}
If $(V_X \oplus W_X,\Phi_X) \in {\bf M}(q,q)(X)$ has $\gamma_X$ surjective, then in fact $\gamma_X$ is an isomorphism, and in particular $(V_X \oplus W_X,\Phi)$ has maximal Toledo invariant $2q(g-1)$ (see \cite[Section 3.4]{BGPG}); the converse also holds. Hence, ${\bf M}^\circ(q,q)$ is contained in ${\bf M}(q,q;2q(g-1))$.

In contrast, for $p>q$, ${\bf M}^\circ(p,q;a,b)$ is non-empty for every pair $(a,b) \in \Z^2$. For example, we can take an arbitrary vector bundle $W$ on $\Sigma$ of rank $q$ and degree $b$, an arbitrary vector bundle $N$ on $\Sigma$ of rank $r$ and degree $d=a-b -2q(g-1)$, and a non-zero section $s\in H^0(\Sigma;K^2)$, and define the $\U(p,q)$-Higgs bundle $(N\oplus WK)\oplus W$ with Higgs field
\begin{equation}
    \Phi = \begin{pmatrix}
        0 & 0 & 0 \\
        0 & 0 & s\otimes \mathrm{id}_V \\
        0 & \mathrm{id}_V & 0
    \end{pmatrix};
\end{equation}
this defines a $\C$-point of ${\bf M}^\circ(p,q;a,b)$.
\end{remark}

\begin{remark}\label{SmoothSpectralCurvermk}
For $p=q$, there is another useful open substack ${\bf M}^{sm}(q,q)$ of ${\bf M}(q,q)$ whose $\mathbb{C}$-points correspond to $U(q,q)$-Higgs bundles with smooth spectral curve; see Section \ref{SpectralCurvessbn} for the precise definition.

    The points of ${\bf M}^{sm}(q,q)$ satisfy the following useful properties:
\begin{itemize}
    \item[(i)] $\beta_X$ and $\gamma_X$ are both universally injective for any $X$-point $(V_X \oplus W_X,\Phi_X)$ of ${\bf M}^{sm}(q,q)$;
    \item[(ii)] $\wedge^q\beta$ and $\wedge^q\gamma$ have simple zeroes on $\Sigma$ for any $\mathbb{C}$-point $(V \oplus W,\Phi)$ of ${\bf M}^{sm}(q,q)$;
    \item[(iii)] for any $\mathbb{C}$-point $(V \oplus W, \Phi)$, the characteristic polynomial (\ref{RUpqCharacteristiceqn}) of $\Phi$ is irreducible; in particular $(V \oplus W, \Phi)$ is stable (see \cite{Schaposnik}). 
\end{itemize}

We note that by property (i) and Remark \ref{UqqMfrmk}, the stack ${\bf M}^\circ(q,q)$ contains ${\bf M}^{sm}(q,q;2q(g-1))$ as an open substack.
\end{remark}

\subsection{Extensions of \texorpdfstring{$\tilde{A}_1$}{A~1}-bundles}\label{Extensionssbn}
In order to describe the fibers of the decomposition map, we must consider extensions of relative $\tilde{A}_1$-bundles.

\begin{definition}\label{AIIIExtensiondef}
    An \emph{extension of relative $\tilde{A}_1$-bundles on $X \times \Sigma$} (or an \emph{$\tilde{A}_1$-extension}, or, where there is no ambiguity, simply an \emph{extension}) of $(V_X \oplus W_X, \Phi_X)$ by $(V''_X \oplus W''_X, \Phi''_X)$ is a relative $\tilde{A}_1$-bundle $(V'_X \oplus W'_X, \Phi'_X)$ together with a short exact sequence of locally free sheaves
    \begin{equation}\label{AIIIExtensioneqn}
\begin{tikzcd}
0 \arrow[r] & V''_X \oplus W''_X \arrow[r] & V'_X \oplus W'_X \arrow[r] & V_X \oplus W_X \arrow[r] & 0
\end{tikzcd}
    \end{equation}
    where the arrows in (\ref{AIIIExtensioneqn}) are homomorphisms of relative $\tilde{A}_1$-bundles; note in particular that the extension (\ref{AIIIExtensioneqn}) decomposes into extensions of the $V$ and $W$ factors separately.
\end{definition}
We will sometimes refer to an extension by its $\tilde{A}_1$-bundle, omitting the short exact sequence for notational convenience.

\begin{definition}\label{Extequivdef}
An \emph{equivalence of extensions} (between $(V'_{1,X} \oplus W'_{1,X}, \Phi'_{1,X})$ and $(V'_{2,X} \oplus W'_{2,X}, \Phi'_{2,X})$) of $(V_X \oplus W_X, \Phi_X)$ by $(V''_X \oplus W''_X,\Phi''_X)$ is an isomorphism of relative $\tilde{A}_1$-bundles $g:(V'_{1,X} \oplus W'_{1,X}, \Phi'_{1,X}) \rightarrow (V'_{2,X} \oplus W'_{2,X}, \Phi'_{2,X})$, such that the diagram
\begin{equation}\label{Extequiveqn}
\begin{tikzcd}
            &                                  & V'_{1,X} \oplus W'_{1,X} \arrow[rd] \arrow[dd, "g"] &                      &   \\
0 \arrow[r] & V''_X \oplus W''_X \arrow[ru] \arrow[rd] &                                           & V_X \oplus W_X \arrow[r] & 0 \\
            &                                  & V'_{2,X} \oplus W'_{2,X} \arrow[ru]                 &                      &  
\end{tikzcd}
\end{equation}
commutes.
\end{definition}

We can describe the space of extensions of $\tilde{A}_1$-bundles via the hypercohomology of a two-term complex.

\begin{proposition}\label{ExtCalculationprp}
    The space of extensions of $(V_X \oplus W_X,\Phi_X)$ by $(V''_X \oplus W''_X, \Phi''_X)$ up to equivalence can be identified with $\mathbb{H}^1(C_X^\bullet)$, the first hypercohomology group of the two term complex $C_X^\bullet$:
    \begin{equation}\label{ExtCalculation1eqn}
\begin{tikzcd}
{\Hom(V_X,V''_X)\oplus \Hom(W_X,W''_X)} \arrow[r] & { \Hom(V_X,W''_X \otimes K) \oplus \Hom(W_X,V''_X \otimes K)} \\
{(s_{V,X},s_{W,X})} \arrow[r, maps to]                    & {(s_{W,X}\gamma_X-\gamma''_Xs_{V,X}, s_{V,X}\beta_X-\beta''_Xs_{W,X})}.          
\end{tikzcd}
    \end{equation}
    Moreover, this identification is natural, in the sense that pullbacks of extensions correspond to pullbacks of cohomology classes.
\end{proposition}

\begin{proof} 
This can be shown with a \v{C}ech cohomology calculation similar to that of {\bf(3.5)} in \cite{Thaddeus}.
\end{proof}

\begin{remark}\label{IsomorphismvsEquivalence}
    We note that equivalence of extensions is finer than isomorphism of the corresponding $\tilde{A}_1$-bundles. In particular, the $\mathbb{G}_m$-action of scaling on $\mathbb{H}^1(C_X^\bullet)$ does not change the isomorphism class of the corresponding $\tilde{A}_1$-bundle.
\end{remark}

We will restrict our attention to the case where the relative $\tilde{A}_1$-bundle $(V''_X \oplus W''_X,\Phi''_X)$ takes the form $(N_X \oplus 0,0)$, and denote it simply by the vector bundle $N_X$. In this case, the complex $C^{\bullet}_X$ of (\ref{ExtCalculation1eqn}) simplifies to
\begin{equation}\label{ExtComplexeqn}
\begin{tikzcd}
{C^{\bullet}_X\colon\mbox{Hom}(V_X,N_X)} \arrow[r] & {\mbox{Hom}(W_X,N_X\otimes K)} \\
s_X \arrow[r, maps to]        & s_X\beta_X.                    
\end{tikzcd}
\end{equation}

\begin{remark}\label{CechRepresentativesrmk}
   For suitably nice $X$, e.g. if $X$ is separated and Noetherian, elements of $\mathbb{H}^1(C^\bullet_X)$ can be represented by \v{C}ech cohomology classes $[(s_{\mu \nu})_{\mu,\nu},(\phi_\mu)_{\mu}]$ with respect to a suitable open cover $\mathcal U$ of $X \times \Sigma$. Here, the indices $\mu$ and $\nu$ run over an indexing set for $\mathcal U = \{U_{\mu}\}$, the $s_{\mu\nu}$ are local sections of Hom$(V_X,N_X)$ defined over $U_{\mu} \cap U_{\nu}$, and the $\phi_{\mu}$ are local sections of Hom$(W_X,N_X\otimes K)$ defined over $U_{\mu}$. Collectively, they satisfy the following cocycle conditions, on triple and double overlaps respectively:
   \begin{equation}\label{Cocycle1eqn}
    s_{ \mu \nu} + s_{ \nu \xi} = s_{ \mu \xi},
\end{equation}
\begin{equation}\label{Cocycle2eqn}
    \phi_{ \nu} = \phi_{\mu} + s_{\mu \nu}\beta_X.
\end{equation}
Two cocycles $((s^1_{\mu \nu})_{\mu,\nu},(\phi^1_\mu)_{\mu})$ and $((s^2_{\mu \nu})_{\mu,\nu},(\phi^2_\mu)_{\mu})$ define the same cohomology class if there is a family $(g_{\mu})_{\mu}$ of local sections of Hom$(V_X,N_X)$ defined over $U_{\mu}$ such that
\begin{equation}\label{Coboundary1eqn}
    s^2_{\mu \nu} = s^1_{\mu \nu} +g_{\nu}-g_{\mu},
\end{equation}
\begin{equation}\label{Coboundary2eqn}
    \phi^2_{ \mu} = \phi^1_{\mu} + g_{ \mu}\beta_{X}.
\end{equation}
\end{remark}

We can describe the space of $\tilde{A}_1$-extensions under certain conditions. Let $(V_X \oplus W_X, \Phi_X)$ be a relative $\U(q,q)$-Higgs bundle and $N_X$ be a rank $r$ vector bundle, and denote by $C^\bullet_X$ the complex (\ref{ExtComplexeqn}).  

\begin{proposition}\label{ExtDimensionprp}
    If $\beta_X$ is universally injective, then 
    \begin{equation}\label{ExtDimension0eqn}
           \mathbb{H}^0(C^{\bullet}_X) = 0, 
    \end{equation}
    i.e. the extensions in $\mathbb{H}^1(C^{\bullet}_X)$ admit no autoequivalences.
    
    If moreover the scheme $X = \mathrm{Spec}(k)$ for some field extension $k$ of $\mathbb{C}$, then also
    \begin{equation}\label{ExtDimension1eqn}
           \mathbb{H}^2(C^{\bullet}_X) = 0 
    \end{equation}
    and
    \begin{equation}\label{ExtDimension2eqn}
           \text{\emph{dim}}_k(\mathbb{H}^1(C_X^{\bullet})) = r(2q(g-1)+\tau(V_X \oplus W_X,\Phi_X)).
    \end{equation}
\end{proposition}

\begin{proof}
The long exact sequence for hypercohomology is
\begin{equation}\label{LESHypercohomologyeqn}
\begin{tikzcd}
0 \arrow[r]                               & \mathbb{H}^0(C^{\bullet}_X) \arrow[r] & {H^0(\mbox{Hom}(V_X,N_X))} \arrow[lld, "\delta_0"] \\
{H^0(\mbox{Hom}(W_X,N_X\otimes K_X))} \arrow[r] & \mathbb{H}^1(C_X^{\bullet}) \arrow[r] & {H^1(\mbox{Hom}(V_X,N_X))} \arrow[lld, "\delta_1"] \\
{H^1(\mbox{Hom}(W_X,N_X\otimes K_X))} \arrow[r] & \mathbb{H}^2(C_X^{\bullet}) \arrow[r] & {H^2(\mbox{Hom}(V_X,N_X)).}                                  
\end{tikzcd}
\end{equation}
The diagonal maps $\delta_0$ and $\delta_1$ are the maps on cohomology defined by right multiplication by $\beta_X$. Since $\beta_X$ is injective, $\delta_0$ is also injective and hence $\mathbb{H}^0(C_X^{\bullet}) = 0$.

Suppose now $X = \text{Spec}(k)$ for some field $k$; then the last term in (\ref{LESHypercohomologyeqn}) is $0$, and it suffices to show that $\delta_1$ is surjective. Applying Serre duality, it is dual to the map
\begin{equation}\label{ExtDimension3eqn}
    \delta_1^* :H^0(\mbox{Hom}(N_X,W_X)) \rightarrow H^0(\mbox{Hom}(N_X,V_X \otimes K_X))
\end{equation}
defined by left multiplication by $\beta_X$. Since $\delta_1^*$ is injective, its dual must be surjective, and so $\mathbb{H}^2(C_X^{\bullet}) = 0$.

Thus,
\begin{equation}\label{ExtDimension4eqn}
    \mbox{dim}(\mathbb{H}^1(C_X^{\bullet})) = \chi(\mbox{Hom}(W_X, N_X \otimes K_X))-\chi(\mbox{Hom}(V_X,N_X))
\end{equation}
for $\chi$ the Euler characteristic, and (\ref{ExtDimension2eqn}) follows by the Riemann-Roch theorem.
\end{proof}

\begin{remark}\label{ExtDimensionrmk}
    In particular, if $N$ is a rank $r$ vector bundle on $\Sigma$, and $(V\oplus W,\Phi)$ is an object of ${\bf M}^\circ(q,q)(\mathbb{C})$, then the extension space has dimension $4qr(g-1)$.
\end{remark}

There is a simpler alternative description of the extension space if the Higgs bundle has smooth spectral curve. We let $(V \oplus W, \Phi)$ be a $\U(q,q)$-Higgs bundle on $\Sigma$ with smooth spectral curve and $N$ be a rank $r$ vector bundle on $\Sigma$, and we denote by $C^\bullet$ the complex analogous to (\ref{ExtComplexeqn}).

\begin{proposition}\label{TorsionExtprp}
     There is a natural isomorphism
    \begin{equation}\label{TorsionExt1eqn}
        \mathbb{H}^1(C^\bullet)\cong H^0(T)
    \end{equation}
    where $T$ is the torsion sheaf
    \begin{equation}\label{TorsionExt2eqn}
        T = \mathrm{Coker}(\beta^*)\otimes N \otimes K.
    \end{equation}
\end{proposition}

\begin{proof}
The torsion sheaf $T$ has support at the points $z \in \Sigma$ such that $\beta_z$ is not an isomorphism, i.e. $\beta_z$ has non-zero kernel. At a point $z \in \mbox{supp}(T)$, we have a canonical identification
\begin{equation}\label{TorsionExt3eqn}
    \mbox{Coker}(\beta^*)_z=\mbox{Coker}(\beta_z^*)=(\mbox{Ker}(\beta_z))^*
\end{equation}
and hence an identification
\begin{equation}\label{TorsionExt4eqn}
    T_z=\mbox{Hom}(\mbox{Ker}(\beta_z),N_z \otimes K_z).
\end{equation}
We can define a linear map
\begin{equation}\label{TorsionExtIso1eqn}
\psi:\mathbb{H}^1(C^\bullet)\rightarrow H^0(T)
\end{equation}
represented in \v{C}ech cohomology with respect to an open cover $\mathcal U = \{U_\mu\}$ by
\begin{equation}\label{TorsionExtIso2eqn}
     [(s_{\mu \nu})_{\mu,\nu},(\phi_\mu)_\mu] \mapsto \phi_z|_{\text{Ker}(\beta_z)}
\end{equation}
where $\phi_z$ denotes $(\phi_{\mu})_z$ for any choice of $\mu$ such that $z \in U_\mu$, and the points $z$ range over $\mbox{supp}(T)$.

To check that $\psi$ is well-defined, observe first that if $z \in U_\mu \cap U_\nu$, then by (\ref{Cocycle2eqn}),
\begin{equation}\label{TorsionExt5eqn}
    (\phi_{\nu})_z = (\phi_{\mu})_z + (s_{\mu \nu})_z\beta_z
\end{equation}
so $(\phi_{\mu})_z$ and $(\phi_{\nu})_z$ restrict to the same map on $\mbox{Ker}(\beta_z)$. Moreover, if
\begin{equation}\label{TorsionExt6eqn}
    [(\tilde{s}_{\mu \nu})_{\mu,\nu},(\tilde{\phi}_{\mu})_{\mu}] = [(s_{\mu \nu})_{\mu,\nu},(\phi_\mu)_\mu]
\end{equation}
as \v{C}ech cohomology classes, then by (\ref{Coboundary2eqn}),
\begin{equation}\label{TorsionExt7eqn}
    \tilde{\phi}_z=\phi_z + g_z\beta_z
\end{equation}
for some $g_z \in \mbox{Hom}(V_z,N_z)$. In particular $\tilde{\phi}_z$ and $\phi_z$ restrict to the same map on $\mbox{Ker}(\beta_z)$.

It is straightforward to calculate that $H^0(T)$ has the same dimension as $\mathbb{H}^1(C^\bullet)$ using Proposition \ref{ExtDimensionprp}, by Property (i) of Remark \ref{SmoothSpectralCurvermk} for $\U(p,q)$-Higgs bundles with smooth spectral curve. To show that $\psi$ is an isomorphism, it suffices to check that it is in particular injective.

Suppose $[(s_{\mu \nu})_{\mu,\nu},(\phi_\mu)_\mu]$ is a class in the kernel of $\psi$. Since $\phi_\mu$, when restricted to $z \in \mbox{supp}(T)$, vanishes on $\mbox{Ker}(\beta_z)$, and since $\wedge^q\beta$ has simple zeros (by Property (ii) of Remark \ref{SmoothSpectralCurvermk}), $(-\phi_\mu\beta^{-1}_\mu)_\mu$  defines a \v{C}ech 0-cochain of $\mbox{Hom}(V,N)$. By (\ref{Coboundary2eqn}), using translation by this 0-cochain
\begin{equation}
    [(s_{\mu \nu})_{\mu,\nu},(\phi_\mu)_\mu] = [(\tilde{s}_{\mu \nu})_{\mu,\nu},0]
\end{equation}
for suitable $\tilde{s}_{\mu \nu}$. Now (\ref{Cocycle2eqn}) implies that $\tilde{s}_{\mu \nu}\beta_{\mu \nu}=0$; but $\beta_{\mu \nu}$ is generically an isomorphism, so as in the proof of Proposition \ref{ExtDimensionprp}, $\tilde{s}_{\mu \nu}=0$.
\end{proof}

\subsection{The universal extension bundle}\label{Univsbn}
We can describe the kernel-quotient map of Proposition \ref{Decompositionprp} in terms of the $\tilde{A}_1$-extensions of the previous section.
\begin{proposition}\label{DecompUnivprp}
    Over the open substack ${\bf N}(r) \times {\bf M}^\circ(q,q)$ of ${\bf N}(r) \times {\bf M}(q,q)$, the kernel-quotient map $F_{p,q}$ identifies ${\bf M}^\circ(p,q)$ with the total space of the locally free sheaf $R^1\alpha_*({\bf C}^\bullet)$ on ${\bf N}(r) \times {\bf M}^\circ(q,q)$. 
    Here 
    \begin{equation}\label{DecompUniv1eqn}
        \alpha:{\bf N}(r) \times {\bf M}^\circ(q,q) \times \Sigma \rightarrow {\bf N}(r) \times {\bf M}^\circ(q,q)
    \end{equation}
    is the projection map, and ${\bf C}^\bullet$ is the complex
    \begin{equation}\label{UniversalComplexeqn}
        \begin{tikzcd}
            {\mathrm{Hom}({\bf V},{\bf E})} \arrow[r, "{\bf B}^*"] & {\mathrm{Hom}({\bf W},{\bf E}\otimes K),}
        \end{tikzcd}
    \end{equation}
    where ${\bf E}$ is the universal vector bundle on ${\bf N}(r) \times \Sigma$ and $({\bf V} \oplus {\bf W},{\bf \Phi})$ is the universal $\U(q,q)$-Higgs bundle on ${\bf M}(q,q) \times \Sigma$.
\end{proposition}
We regard $R^1\alpha_*({\bf C}^\bullet)$ as the \emph{universal extension bundle} over ${\bf N}(r) \times {\bf M}^\circ(q,q)$.

Since ${\bf N}(r)$ and ${\bf M}^\circ(q,q)$ are locally Noetherian, to prove Proposition \ref{DecompUnivprp} it suffices to prove the following proposition.
\begin{proposition}\label{NoetherianDecompprp}
    Let $X$ be a Noetherian $\mathbb{C}$-scheme. The fiber of $F_{p,q}$ over an $X$-valued point $(N_X,(V_X \oplus W_X, \Phi_X))$ of ${\bf N}(r) \times {\bf M}^\circ(q,q)$ is the total space of the locally free sheaf $R^1\alpha_*(C^{\bullet}_X)$, where $\alpha:X \times \Sigma \rightarrow X$ is the projection map and $C_X^\bullet$ is the complex (\ref{ExtComplexeqn}).
\end{proposition}
 The following lemma is the version of the standard base change theorem we require for our context.
\begin{lemma}\label{BaseChangelem}
    Let $f:Z \rightarrow X$ be a flat projective morphism of Noetherian schemes, and let $\mathcal C^{\bullet}$ be a bounded complex of locally free sheaves on $Z$. For any morphism $u:X' \rightarrow X$ of Noetherian schemes, inducing a morphism $f':Z'=(Z \times_X X') \rightarrow X'$ and a complex $\mathcal C'^\bullet$ on $Z'$ by pullback, there is a canonical base change homomorphism
    \begin{equation}\label{BaseChangeeqn}
    U^i(u):u^*R^if_*(\mathcal C^\bullet) \rightarrow R^if'_*(\mathcal C'^\bullet).
    \end{equation}
    In particular, for any $x \in X$, we have the base change homomorphism
    \begin{equation}\label{BaseChangepteqn}
        U^i(x):R^if_*(\mathcal C^{\bullet}) \otimes_X k(x) \rightarrow \mathbb{H}^i(\mathcal C^{\bullet}|_x).
    \end{equation}
    Suppose $x \in X$ has $U^i(x)$ surjective. Then
    \begin{itemize}
        \item[(i)] there exists a neighbourhood $U$ of $x$ such that $U^i(x')$ is an isomorphism  for all $x' \in U$; and
        \item[(ii)] $U^{i-1}(x)$ is surjective if and only if $R^i f_*(\mathcal C^{\bullet})$ is locally free over a neighbourhood of $x$.
    \end{itemize}
\end{lemma}

\begin{proof}
The proof is the same as the usual base change theorem for a single sheaf (e.g. \cite[Theorem 12.11]{Hartshorne}).
\end{proof}

\begin{remark}\label{BaseChangermk}
    As in \cite{Lange1}, we say that $R^if_*(\mathcal C^\bullet)$ \emph{commutes with base change} if for every $x \in X$ the base change homomorphism (\ref{BaseChangepteqn}) is an isomorphism. This implies that for any $u:X' \rightarrow X$, the base change homomorphism (\ref{BaseChangeeqn})
is an isomorphism (by considering the homomorphism stalk-locally as in \cite[Proposition A.8]{LK}).
\end{remark}

\begin{lemma}\label{SBaseChangelem}
    With the setup and notation of Proposition \ref{NoetherianDecompprp}:
    \begin{itemize}
        \item[(i)] $R^1\alpha_*(C^\bullet_X)$ commutes with base change and is locally free; and
        \item[(ii)] the sheaf $R^0\alpha_*(C^{\bullet}_X)$ is the zero sheaf.
    \end{itemize}
\end{lemma}

\begin{proof}
    First note that the projection map $\alpha$ is flat and projective. For $i=2$, since $(V_X \oplus W_X, \Phi_X)$ has $\beta_X$ universally injective over $\Sigma$, by Proposition \ref{ExtDimensionprp}, $\mathbb{H}^2(C^{\bullet}_{X}|_x)=0$ for all $x \in X$; so the conditions of Lemma \ref{BaseChangelem} are satisfied. Hence, $R^2\alpha_*(C^{\bullet}_X)=0$, which is in particular locally free, so $U^1(x)$ is surjective for all $x \in X$; so, again using Lemma \ref{BaseChangelem}, we have that $U^1(x)$ is an isomorphism for all $x \in X$. By Proposition \ref{ExtDimensionprp}, $\mathbb{H}^0(C^{\bullet}_{X}|_x)=0$ for all $x \in X$. So, applying both parts of Lemma \ref{BaseChangelem} once more, $R^1\alpha_*(C^\bullet_X)$ is locally free and $R^0\alpha_*(C^{\bullet}_X)=0$.
\end{proof}

\begin{proof}[Proof of Proposition \ref{NoetherianDecompprp}] Let us denote the fiber of $F_{p,q}$ over $(N_X,(V_X \oplus W_X, \Phi_X))$ by ${\bf F}$. We will explicitly describe ${\bf F}$ as a fibered category. For a morphism $f:Y \rightarrow X$ of $\mathbb{C}$-schemes, the objects of ${\bf F}(Y)$ are triples 
\begin{equation}\label{Noetherianfibereqn}
    ((V'_Y\oplus W'_Y,\Phi'_Y),g_{N,Y},(g_{V,Y}\oplus g_{W,Y}))
\end{equation}
where:
\begin{itemize}
    \item $(V'_Y \oplus W'_Y, \Phi'_Y)$ is a $\U(p,q)$-Higgs bundle relative to $Y$;
    \item $g_{N,Y}:f^*N_X \rightarrow \mbox{Ker}(\Phi'_Y)$ is an isomorphism;
    \item $(g_{V,Y}\oplus g_{W,Y}):f^*(V_X \oplus W_X,\Phi_X) \rightarrow ((V'_Y \oplus W'_Y, \Phi'_Y)/\mbox{Ker}(\Phi'_Y), \overline{\Phi'}_Y)$ is an isomorphism.
\end{itemize}
Note that the isomorphisms ensure that $(V'_Y \oplus W'_Y, \Phi'_Y) \in {\bf M}^\circ(p,q)(Y)$. The morphisms in ${\bf F}(Y)$ are isomorphisms of relative $\U(p,q)$-Higgs bundles compatible with the defining isomorphisms on $f^*N_X$ and $f^*(V_X \oplus W_X,\Phi_X)$. 

The data of an object is equivalent to that of an extension of $f^*(V_X \oplus W_X,\Phi_X)$ by $f^*N_X$ and the morphisms correspond to equivalences of extensions; so by Propositions \ref{ExtCalculationprp} and \ref{ExtDimensionprp}, this category is equivalent to the set $\mathbb{H}^1(f^*C^{\bullet}_X)$.

We finish the proof by showing that this set is also naturally identified with the space of global sections of $f^*R^1\alpha_*(C_X^\bullet)$ on $Y$. Using the results of \cite[Section 8.5]{Grothendieck2}, it will suffice to consider the case when $Y$ is Noetherian. We let $\alpha_Y:Y\times \Sigma \rightarrow Y$ be the projection map; as in \cite[Section 2]{Lange1}, there is an exact sequence arising from the Grothendieck spectral sequence:
\begin{equation}
\begin{tikzcd}
0 \arrow[r] & {H^1(Y,R^0(\alpha_Y)_*(f^*C^{\bullet}_X))} \arrow[r] & \mathbb{H}^1(f^*C^{\bullet}_X) \arrow[ld] \\
            & {H^0(Y,R^1(\alpha_Y)_*(f^*C^{\bullet}_X))} \arrow[r] & {H^2(X,R^0(\alpha_Y)_*(f^*C^{\bullet}_X))}  
\end{tikzcd}
\end{equation}
By Lemma \ref{SBaseChangelem} the first and last potentially non-trivial terms in this sequence are in fact both 0; and by the base change property,
\begin{equation}
    H^0(Y,R^1(\alpha_Y)_*(f^*C^{\bullet}_X)) = H^0(Y,f^*R^1\alpha_*(C^\bullet_X)),
\end{equation}
so $H^0(Y,f^*R^1\alpha_*(C^\bullet_X))$ is naturally isomorphic to $\mathbb{H}^1(f^*C^{\bullet}_X)={\bf F}(Y)$.
\end{proof}

\subsection{Stability of extensions}\label{Stabilitysbn}

We now prove a genericity result for stability of $\tilde{A}_1$-extensions, which allows us to give a version of Proposition \ref{DecompUnivprp} for the coarse moduli space.

In the context of vector bundles on $\Sigma$, it is known that, if stable vector bundles $E_1$ and $E_2$ with fixed topological invariants satisfying $\mu(E_1) < \mu(E_2)$ are chosen suitably generically, extensions of $E_2$ by $E_1$ are generically stable \cite{RT}.

The same statement is true for extensions of arbitrary Higgs bundles, simply by observing that for a generic Higgs bundle the underlying vector bundle is stable. This is not true when working with $\U(p,q)$-Higgs bundles, whose underlying vector bundle can never be stable if neither of $p$ and $q$ are zero. We can however use more detailed results of \cite{RT} to prove the following statement.

We fix a $\U(q,q)$-Higgs bundle $(V \oplus W, \Phi)$ with smooth spectral curve (as in Remark \ref{SmoothSpectralCurvermk}), and denote $\text{deg}(V) = a$ and $\text{deg}(W)=b$. Fix $d \in \mathbb{Z}$ and $r \in \mathbb{N}$ satisfying
\begin{equation}\label{UpqLange1eqn}
        \frac{d}{r} < \frac{a+b}{2q}
    \end{equation}
    and 
\begin{equation}\label{UpqLange2eqn}
        \frac{b}{q} - (g-1) < \frac{d+a+b}{2q+r}.
\end{equation}

\begin{proposition}\label{UpqLangeprp}
     For a generic choice of stable vector bundle $N$ of degree $d$ and rank $r$, the generic $\tilde{A}_1$-extension of $(V \oplus W, \Phi)$ by $N$ is stable.

    Moreover, if the topological invariants of  $(V \oplus W, \Phi)$ and $N$ are such that either of the inequalities (\ref{UpqLange1eqn}) or (\ref{UpqLange2eqn}) do not hold, then no $\tilde{A}_1$-extension of $(V \oplus W, \Phi)$ by $N$ is stable.
\end{proposition}

\begin{remark}\label{UpqMilnorWoodrmk}
    The inequalities (\ref{UpqLange1eqn}) and (\ref{UpqLange2eqn}) can be restated in terms of Toledo invariants. Let $N$ be as in the statement of Proposition \ref{UpqLangeprp}, and let $(V'\oplus W', \Phi')$ be some extension of $(V \oplus W,\Phi)$ by $N$. If $\tau'$ and $\tau$ are the Toledo invariants of $(V' \oplus W', \Phi')$ and $(V \oplus W, \Phi)$ respectively, the inequalities (\ref{UpqLange1eqn}) and (\ref{UpqLange2eqn}) are equivalent to
    \begin{equation}\label{UpqMilnorWoodeqn}
        -2q(g-1) < \tau' < \tau.
    \end{equation}
    This in particular ensures that $\tau'$ satisfies the Milnor-Wood inequality (\ref{MWeqn}) - note that $(V \oplus W, \Phi)$ is stable since it has smooth spectral curve (as a consequence of Lemma \ref{SubExtensionslem} below).

    We note that if the inequality (\ref{UpqMilnorWoodeqn}) fails to hold, then no $\tilde{A}_1$-extension of $(V \oplus W, \Phi)$ by $N$ is stable; in this case, one of the subbundles $N$ or $W \otimes K^{*} \oplus W$ is a destabilising subbundle as in \cite[Section 3.4]{BGPG}.
\end{remark}

Let $(V' \oplus W',\Phi')$ be some extension of $(V \oplus W,\Phi)$ by $N$ as in Remark \ref{UpqMilnorWoodrmk}. We will use the following lemmas to characterise the $\tilde{A}_1$-subbundles of $(V' \oplus W', \Phi')$ which we must check to verify stability.

\begin{lemma}\label{SubExtensionslem}
    Any $\tilde{A}_1$-subbundle $(V'_0 \oplus W'_0, \Phi'_0)$ of $(V' \oplus W', \Phi')$ can be expressed as an $\tilde{A}_1$-subextension, i.e. there exist $\tilde{A}_1$-subbundles $N_0$ of $N$ and $(V_0 \oplus W_0, \Phi_0)$ of $(V \oplus W, \Phi)$ making the following diagram commute:
    \begin{equation}\label{SubExtensionseqn}
\begin{tikzcd}
0 \arrow[r] & N_0 \arrow[r] \arrow[d, hook] & V_0' \oplus W_0' \arrow[r] \arrow[d, hook] & V_0 \oplus W_0 \arrow[r] \arrow[d, hook] & 0 \\
0 \arrow[r] & N \arrow[r]                   & V' \oplus W' \arrow[r]                     & V \oplus W \arrow[r]                     & 0.
\end{tikzcd}
    \end{equation}
Moreover, either $V_0 \oplus W_0 = 0$, or $V_0 \oplus W_0$ has rank $2q$ and the inclusion  map $V_0 \oplus W_0 \hookrightarrow V \oplus W$ is generically an isomorphism.
\end{lemma}

\begin{proof}
Defining $N_0 = N \cap V'_0$ and $(V_0 \oplus W_0, \Phi_0)$ as the induced quotient Higgs bundle defines the diagram (\ref{SubExtensionseqn}). For the second statement, see the argument after Proposition 2.2 in \cite{Schaposnik} (which uses property (iii) of ${\bf M}^{sm}(q,q)$ from Remark \ref{SmoothSpectralCurvermk}). \end{proof}

\begin{remark}\label{Subextensionsrmk}
    Note that the inclusion of $V_0 \oplus W_0$ in $V \oplus W$ need not be saturated, i.e. it may not induce an inclusion on all fibers over points of $\Sigma$.
\end{remark}

\begin{lemma}\label{Saturatedsubbdlelem}
   Suppose $(V'_0 \oplus W'_0, \Phi'_0)$ is a saturated $\tilde{A}_1$-subbundle of $(V' \oplus W',\Phi')$ which is not contained in $N$. Then, denoting $V_0 \oplus W_0$ as in (\ref{SubExtensionseqn}) and $i:V_0 \hookrightarrow V$ the inclusion map,  we have $W_0=W$ and, for each point $z \in \Sigma$, the rank of $i_z$ is at least the rank of $\beta_z$. In particular $i$ is an isomorphism away from the support of the torsion sheaf $T$ defined in Proposition \ref{TorsionExtprp}; moreover, at the points $z \in\Sigma$ where $i_z$ drops rank, the image of $i_z$ is determined by $\beta$.
   \end{lemma}
   
\begin{proof}
Since both projection maps in (\ref{SubExtensionseqn}) are isomorphisms on the second factor, $W_0$ is a saturated subbundle of $W$; but since $W_0$ has rank $q$, $W_0 =W$. The remaining statements then follow by observing that $\beta = i \circ \beta_0$.
\end{proof}

\begin{lemma}\label{Subextndimlem}
     Let $N_0 \subseteq N$ be a saturated subbundle, $W_0=W$, and $i:V_0 \hookrightarrow V$ be a subbundle such that the rank of $i_z$ is at least the rank of $\beta_z$ for every point $z \in \Sigma$ and $V_0 \oplus W_0$ is an $\tilde{A}_1$-subbundle of $V \oplus W$.
    
    The subset of $H^0(T)$ corresponding to extensions admitting subextensions of the form (\ref{SubExtensionseqn}), with $N_0$ and $V_0 \oplus W_0$ as specified, is a vector subspace which can be canonically identified with $H^0(T_0) \oplus H^0(T|_\Delta)$, where $H^0(T_0)$ is the extension space of $(V_0 \oplus W, \Phi)$ by $N_0$, and $\Delta$ is the divisor of $\Sigma$ where $i$ drops rank. 
    
    In particular, this space has dimension $(a_0-b+2q(g-1))r_0+(a-a_0)r$, where $a_0$ is the degree of $V_0$ and $r_0$ is the rank of $N_0$.
\end{lemma}

\begin{proof}
An extension class in $H^0(T)$ is given by a collection of linear maps from $\mbox{Ker}(\beta_z)$ to $(N \otimes K)_z$ for $z \in \mbox{supp}(T)$, which are the restrictions of the Higgs field $\Phi'_z$ of the corresponding extension. Over points such that $i_z$ is an isomorphism, $\Phi'_z$ must have image in $(N_0)_z$ in order for this extension to admit a subextension of the form (\ref{SubExtensionseqn}) with $V_0' \oplus W_0'$ a $\Phi'$-invariant subbundle. Conversely, given an extension class such that $\Phi'_z$ has image in $(N_0)_z$ for all such $z$, it is straightforward to see that the corresponding extension has a subextension of the form (\ref{SubExtensionseqn}). This gives the required description since the points over which $i$ and $\beta_0$ drop rank partition $\mbox{supp}(T)$. The dimension calculation follows from Proposition~\ref{TorsionExtprp}, using that $\Delta$ has degree $a-a_0$.
\end{proof}

\begin{proof}[Proof of Proposition \ref{UpqLangeprp}] By \cite[Theorem 0.2]{RT}, a generic stable vector bundle $N$ of rank $r$ and degree $d$ satisfies the following properties: $N$ has no subbundles of rank $r_0$ (with $0 < r_0 < r$) and degree $d_0$ for
\begin{equation}\label{RT1eqn}
    r_0d - rd_0 < r_0(r-r_0)(g-1)
\end{equation}
and, if
\begin{equation}\label{RT2eqn}
    \frac{d_0+a+b}{2q+r_0} \geq \frac{d+a+b}{2q+r},
\end{equation}
the dimension of the space $A_{r_0,d_0}(N)$ of saturated subbundles of $N$ of rank $r_0$ and degree $d_0$ is $r_0d - rd_0 - r_0(r-r_0)(g-1)$ whenever
\begin{equation}\label{RT3eqn}
    r_0d - rd_0 \geq r_0(r-r_0)(g-1).
\end{equation}
We are using here that there are finitely many pairs $(r_0, d_0)$ satisfying (\ref{RT2eqn}) and (\ref{RT3eqn}), as then we choose $N$ satisfying finitely many genericity conditions (one for each choice of $(r_0,d_0)$) imposed by repeatedly applying \cite[Theorem 0.2]{RT}.

First we observe that for any extension $V' \oplus W'$ of $V \oplus W$ by $N$, and any subbundle $N_0$ of $N$,
\begin{equation}\label{UpqLange3eqn}
    \mu(N_0) < \mu(N) < \mu(V' \oplus W')
\end{equation}
from (\ref{UpqLange1eqn}). Therefore the only obstructions to stability of extensions must arise from subextensions of the form (\ref{SubExtensionseqn}) where $W_0 = W$ and $i:V_0 \hookrightarrow V$ is a subbundle such that the rank of $i_z$ is at least the rank of $\beta_z$, by Lemma \ref{Saturatedsubbdlelem}. 

Let $(\Delta,r_0,d_0)$ be a triple, where $\Delta$ is a subdivisor of the vanishing locus of $\wedge^q \beta$, and $r_0$ and $d_0$ are integers, with either $0 < r_0 < r$ or $r_0=d_0=0$, and satisfying the inequalities (\ref{RT3eqn}) and
\begin{equation}\label{RT4eqn}
    \frac{d_0+a_0+b}{2q+r_0} \geq \frac{d+a+b}{2q+r}
\end{equation}
for $a_0=\mbox{deg}(V_0)$. There are finitely many such triples, so to show that a generic extension $(V' \oplus W',\Phi')$ is stable, it suffices to show for each such triple that the dimension of the space $\tilde{A}_{r_0,d_0;\Delta}$ of extensions $(V' \oplus W',\Phi')$ admitting a subextension of the form described in Lemma \ref{Saturatedsubbdlelem}, such that $N_0$ has rank $r_0$ and degree $d_0$ and the inclusion $i:V_0 \hookrightarrow V$ drops rank exactly at $\Delta$, is less than $r(a-b+2q(g-1))$, the dimension of $H^0(T)$. Note that the inequality (\ref{RT4eqn}) is exactly the condition for the subextension to define a destabilising subbundle.

Now
\begin{equation}\label{UpqLangedimeqn}
    \mbox{dim}(\tilde{A}_{r_0,d_0;\Delta}) \leq \mbox{dim}(A_{r_0,d_0}(N)) + (a_0 - b +2q(g-1))r_0 +(a-a_0)r
\end{equation}
by Lemma \ref{Subextndimlem}. The inequalities (\ref{RT4eqn}) and $a \geq a_0$ imply (\ref{RT2eqn}), so we can substitute the dimension of $A_{r_0,d_0}(N)$ into (\ref{UpqLangedimeqn}); then we have that the codimension of $\tilde{A}_{r_0,d_0;\Delta}$ in $H^0(T)$ satisfies
\begin{equation}\label{UpqLangecodim1eqn}
    \mbox{codim}(\tilde{A}_{r_0,d_0;\Delta}) \geq (r-r_0)(a_0-b+(2q+r_0)(g-1)) - r_0d +rd_0.
\end{equation}
We can rearrange (\ref{RT4eqn}) to give
\begin{equation}\label{RT5eqn}
    d_0 \geq \frac{2q+r_0}{2q+r}(d+a)-a_0 - \frac{r-r_0}{2q+r}b
\end{equation}
and substituting this into (\ref{UpqLangecodim1eqn}) and using that $a \geq a_0$ gives
\begin{equation}\label{UpqLangecodim2eqn}
    \mbox{codim}(\tilde{A}_{r_0,d_0;\Delta}) \geq (r-r_0)\left(\frac{2q}{2q+r}(a+d) - \frac{2(q+r)}{2q+r}b+(2q+r_0)(g-1)\right).
\end{equation}
Since $r_0 \geq 0$, rearranging again gives the inequality
\begin{equation}\label{UpqLangecodim3eqn}
    \mbox{codim}(\tilde{A}_{r_0,d_0;\Delta}) \geq 2q(r-r_0)\left(\frac{d+a+b}{2q+r} - \left(\frac{b}{q}-(g-1)\right)\right)
\end{equation}
and so by (\ref{UpqLange2eqn}), the right hand side is strictly greater than 0. This completes the proof of the statement.
\end{proof}

\begin{remark}\label{Reg=Stablermk}
    In the case $p=q+1$, provided the inequalities (\ref{UpqLange1eqn}) and (\ref{UpqLange2eqn}) are satisfied by the topological invariants, extensions of $\U(q,q)$-Higgs bundles (with smooth spectral curve) by line bundles are stable if they are regular in the sense of Definition \ref{RegularUpqHiggsdef} (see Proposition \ref{RegSpecCorrprp}).
\end{remark}

We first note as a corollary of Proposition \ref{UpqLangeprp} the existence of stable $\U(p,q)$-Higgs bundles with Toledo invariant $0$; we note that this case was inaccessible with the techniques of \cite{BGPG}.

\begin{corollary}\label{ToledoZerocor}
  For any $p,q,a,b \in \mathbb{Z}$ with $p, q\geq 0$ and $\tau(p,q;a,b) = 0$, there exists a stable $\tilde{A}_1$-bundle on $\Sigma$ with topological invariants $(p,q;a,b)$.
\end{corollary}

\begin{proof}
We consider the cases $p=q$ and $p \neq q$ separately. 

If $p=q$, then $\tau(p,q;a,b) = 0$ implies that $a = b$. Choose any stable vector bundle $V$ of degree $a$ and rank $p$, and let $s$ be any non-zero global section of $K$. Consider the $\U(p,p)$-Higgs bundle $(V \oplus V, \Phi)$, with
\begin{equation}\label{ToledoZero1eqn}
    \Phi = \begin{pmatrix}
        0 & s \otimes \text{id}_V \\
        s \otimes \text{id}_V & 0
    \end{pmatrix}.
\end{equation}
Suppose for contradiction that $(W_1 \oplus W_2, \Psi)$ is a proper $\tilde{A}_1$-subbundle of $(V \oplus V, \Phi)$ with
\begin{equation}\label{ToledoZero2eqn}
    \mu(W_1 \oplus W_2) \geq \mu(V \oplus V) = \mu(V).
\end{equation}
Since $V$ is stable, the only possible subbundles $W_i$ satisfying (\ref{ToledoZero2eqn}) have exactly one of the $W_i$ equal to $V$, and the other of the $W_i$ equal to $0$. But these do not define an $\tilde{A}_1$-subbundle since $s$ is non-zero. Hence $(V \oplus V, \Phi)$ is stable as a $\U(p,p)$-Higgs bundle.

Now suppose that $p \neq q$ and as usual assume without loss of generality that $p >q$. Denote $r = p-q$, $d=a-b-2q(g-1)$ and $\overline{a} = b+2q(g-1)$. Then by Proposition \ref{UpqLangeprp}, for any $\tilde{A}_1$-bundle $(\overline{V} \oplus W, \overline{\Phi})$ with topological invariants $(q,q;\overline{a},b)$ and with smooth spectral curve, there is a vector bundle $N$ of degree $d$ and rank $r$ and a stable $\tilde{A}_1$-extension $(V \oplus W, \Phi)$ of $(\overline{V} \oplus W, \overline{\Phi})$ by $N$. Such an $\tilde{A}_1$-bundle $(\overline{V} \oplus W, \overline{\Phi})$ exists e.g. by the results of \cite{Schaposnik}, and $(V \oplus W, \Phi)$ is a stable $\tilde{A}_1$-bundle with the required invariants.
\end{proof}

\begin{remark}\label{ToledoZerormk}
    The example of a stable $\U(p,p)$-Higgs bundle with Toledo invariant $0$ constructed in the proof of Corollary \ref{ToledoZerocor} is stable as a $\U(p,p)$-Higgs bundle, but strictly semistable as a $\GL(2p,\mathbb{C})$-Higgs bundle, giving a counterexample to \cite[Theorem 2.3]{Gothen}; we note that these are the only possible counterexamples, so that \cite[Theorem 2.3]{Gothen} holds in all other cases. 
    
    It is also possible to indirectly construct stable $\U(p,p)$-Higgs bundles with Toledo invariant $0$ which are stable as $\GL(2p,\mathbb{C})$-Higgs bundles using the results of Section \ref{sec:cam_quasi_split}. By Theorem \ref{QSCameralthm}, the set of $\U(q,q)$-Higgs bundles with Toledo invariant $0$ corresponding to any fixed smooth spectral curve is non-empty (in the notation of Theorem \ref{QSCameralthm}, the corresponding function $\epsilon:D_{\bf b} \rightarrow \{\pm 1\}$ is defined by any partition of $D_{\bf b}$ which sends exactly $2q(g-1)$ points to $+1$). But any such $\U(q,q)$-Higgs bundle is automatically stable, as a $\GL(2q,\C)$-Higgs bundle by property (iii) in Remark \ref{SmoothSpectralCurvermk}.
\end{remark}

We also apply this to describe the fibres of the kernel-quotient map $F_{p,q}$ when restricted to the stable locus ${\bf M}^s(p,q)$.

\begin{corollary}\label{stabledecompstackcor}
    If $p > q$, and the topological invariants $a$ and $b$ are chosen satisfying the Milnor-Wood inequality (\ref{MWeqn}) strictly (i.e. without attaining extremal values of the Toledo invariant), there are non-empty open substacks ${\bf M}^*(p,q;a,b)$ of ${\bf M}^s(p,q;a,b)$ and ${\bf N}^*(r;d)$ of ${\bf N}^s(r;d)$ such that the kernel-quotient map $F_{p,q}$ restricts to an essentially surjective morphism
    \begin{equation}\label{stabledecompstackeqn}
        F_{p,q}:{\bf M}^*(p,q;a,b) \rightarrow {\bf N}^*(r;d) \times {\bf M}^{sm}(q,q;\overline{a},b)
    \end{equation}
    where $d = a-b-2q(g-1)$ and $\overline{a}=b+2q(g-1)$.
\end{corollary}

\begin{proof} 
Let ${\bf N}^*(r;d)$ be the substack of ${\bf N}^s(r;d)$ determined by the genericity condition of Proposition \ref{UpqLangeprp} (note from the proof that this does not depend on the choice of $\U(q,q)$-Higgs bundle in the proposition). Then we can set ${\bf M}^*(p,q;a,b)$ as the intersection of the fiber of $F_{p,q}$ over ${\bf N}^*(r;d) \times {\bf M}^{sm}(q,q;\overline{a},b)$ with ${\bf M}^s(p,q;a,b)$.
\end{proof}

We can use this to give a version of Proposition \ref{DecompUnivprp} for the coarse moduli space. We first require the following lemma.

\begin{lemma}\label{StableExtIsomlem}
    Let $N$ be a stable vector bundle on $\Sigma$, let $(V \oplus W,\Phi)$ be a $\U(q,q)$-Higgs bundle on $\Sigma$ with smooth spectral curve, and denote by $C^\bullet$ the complex (\ref{ExtComplexeqn}). Two classes in $\mathbb{H}^1(C^\bullet)$ represent $\tilde{A}_1$-extensions of $(V \oplus W,\Phi)$ by $N$ which are isomorphic (as $\tilde{A}_1$-bundles) if and only if they are related by the scalar $\mathbb{G}_m$-action on $\mathbb{H}^1(C^\bullet)$.
\end{lemma}

\begin{proof}
It is clear that scaling the extension class does not change the isomorphism type of the $\tilde{A}_1$-bundle. So we check the converse, and assume we have an isomorphism between two $\tilde{A}_1$-extensions. This isomorphism must preserve the kernel of the Higgs field, i.e. must restrict to an automorphism of $N$, and induce an automorphism of $(V \oplus W,\Phi)$. But since these are stable, their only automorphisms are scalars; thus the isomorphism of $\tilde{A}_1$-extensions corresponds to a scaling in $\mathbb{H}^1(C^\bullet)$. \end{proof}

Denote by $N^{s(s)}(r;d)$ the coarse moduli space of vector bundles on $\Sigma$ of rank $r$ ad degree $d$.

\begin{proposition}\label{stabledecompprp}
    There exist non-empty open subschemes $ M^*(p,q;a,b)$ of $ M^s(p,q;a,b)$ and $N^*(r;d)$ of $N^s(r;d)$ and a surjective morphism
    \begin{equation}\label{stabledecompeqn}
        F_{p,q}^s: M^*(p,q;a,b) \rightarrow  N^*(r;d) \times  M^{sm}(q,q;\overline{a},b),
    \end{equation}
    where $\overline{a}$ and $d$ are as in Corollary \ref{stabledecompstackcor}.

    This morphism realises $M^*(p,q;a,b)$ as a non-empty open subscheme of an \'{e}tale projective bundle on $N^*(r;d) \times M^{sm}(q,q;\overline{a},b)$; the fiber of this projective bundle, over a point representing a pair $(N,(V \oplus W,\Phi))$, is the space of isomorphism classes of non-trivial $\tilde{A}_1$-extensions of $(V \oplus W,\Phi)$ by $N$.
\end{proposition}

\begin{proof}
Let $M^*(p,q;a,b)$ and $N^*(r;d)$ be the images of the substacks ${\bf M}^*(p,q;a,b)$ of ${\bf M}^s(p,q;a,b)$ and ${\bf N}^*(r;d)$ of ${\bf N}^s(r;d)$ respectively under the canonical maps to the coarse moduli spaces (as in Lemma \ref{Upqgerbelem}) - since these maps are gerbes, $M^*(p,q;a,b)$ and $N^*(r;d)$ are open subschemes in $ M^s(p,q;a,b)$ and $N^s(r;d)$ respectively. The map $F^s_{p,q}$ can be defined \'{e}tale locally on $M^*(p,q;a,b)$ by choosing local sections of the gerbe ${\bf M}^*(p,q;a,b)$.

Choose an \'{e}tale cover $X$ of $N^*(r;d) \times M^{sm}(q,q;\overline{a},b)$ over which the gerbe ${\bf N}^*(r;d)\times {\bf M}^{sm}(q,q;\overline{a},b)$ is trivial. Choosing a section over $X$ gives a choice of pullback $\mathcal F_X$ of the universal extension bundle $R^1\alpha_*({\bf C}^\bullet)$ (defined as in Proposition \ref{DecompUnivprp}) to $X$. Note that the projectivisation $\mathbb{P}(\mathcal F_X)$ is independent of the choice of section, and moreover descends to an \'{e}tale projective bundle on $N^*(r;d) \times M^{sm}(q,q;\overline{a},b)$, which we will denote by $\mathbb{P}(\mathcal F)$. The statement then follows from Proposition \ref{DecompUnivprp} and Lemma \ref{StableExtIsomlem} (noting that trivial extensions of $(V \oplus W,\Phi)$ by $N$ are never stable).
\end{proof}

\begin{remark}\label{semistabledecomprmk}
    Since stability is an open condition in the moduli spaces of semistable $\tilde{A}_1$-bundles, we can replace $M^s(p,q;a,b)$ with $M^{ss}(p,q;a,b)$ in the statement of Proposition \ref{stabledecompprp}.

    If the Toledo invariant $\tau \neq 0$ then the arguments of \cite[Section 4]{BGPG} show that $M^s(p,q;a,b)$ is connected, so Proposition \ref{stabledecompprp} implies that $M^s(p,q;a,b)$ is birational to an \'{e}tale projective bundle over $N^s(r;d) \times M^s(q,q; \bar{a},b)$. While \cite[Theorem 5.1]{BGPGH} implies that $M^{ss}(p,q;a,b)$ is always connected, it does not necessarily ensure that $M^{ss}(p,q;a,b)$ is irreducible, so that we cannot immediately deduce the corresponding statement with stability replaced by semistability.
\end{remark}

\begin{remark}\label{ExtremalToledormk}
    For extremal values of the Toledo invariant, \cite[Theorem 3.32]{BGPG} gives a description which can be viewed as a degenerate version of Proposition \ref{stabledecompprp}. We can also give versions of Proposition \ref{UpqLangeprp} and Corollary \ref{stabledecompstackcor} with stability replaced with semistability. However, the interaction between the description for the moduli stack and the coarse space is somewhat different for the extremal Toledo cases, which can be interpreted in terms of the behaviour of the canonical map $\rho:{\bf M}^{ss}(p,q;a,b) \rightarrow M^{ss}(p,q;a,b)$. For these values of the Toledo invariant, $\rho$ generically has $(4qr(g-1)-2)$-dimensional fibres whose points parametrise $\tilde{A}_1$-extensions (up to isomorphisms of $\U(p,q)$-Higgs bundles); in these cases, all possible extensions define the same S-equivalence class. In particular, while $M^{ss}(p,q;a,b)$ has dimension lower than expected \cite[Theorem 3.32]{BGPG}, the stack ${\bf M}^{ss}(p,q;a,b)$ has the expected dimension $n^2(g-1)$.
\end{remark}

\begin{remark}\label{SUpqstabledecomprmk}
    If we denote the intersection of $M^*(p,q;\tau/2,-\tau/2)$ with the moduli space $M_0^{ss}(p,q;\tau)$ of semistable $\SU(p,q)$-Higgs bundles by $M^*_0(p,q;\tau)$, then the restriction of $F_{p,q}^s$ to $M_0^*(p,q;\tau)$ defines a map
    \begin{equation}\label{SUpqstabledecompeqn}
        F_{0;p,q}^s: M_0^*(p,q;\tau) \rightarrow  N^*(r;d) \times  M^{sm}(q,q;\overline{a},b).
    \end{equation}
    The fibres of $F_{0;p,q}^s$ are the same as the fibres of $F_{p,q}^s$, while the image of $F_{0;p,q}^s$ is the closed subvariety of $N^*(r;d) \times M^{sm}(q,q;\overline{a},b)$ of points $(N,(V \oplus W,\Phi))$ such that $\det(N)^* \cong \det(V) \otimes \det(W)$.
\end{remark}

\section{The \texorpdfstring{$\U(p,q)$}{U(p,q)}-Hitchin fibration}\label{Hitchinscn}
\subsection{Spectral curves and the spectral correspondence}\label{SpectralCurvessbn}
The Hitchin fibration (introduced in \cite{Hitchin2}) is one of the key features of the moduli space of Higgs bundles; we will study the Hitchin map for $\U(p,q)$-Higgs bundles. We will consider the Lie-theoretic definition for this (defined in \cite{GPPN}) in Section \ref{CGerbeExtsbn}, but we begin by giving a more concrete description. The fibres of the $\U(p,q)$-Hitchin map for the specific case of $p=q$ were described in \cite{Schaposnik} by incorporating involutions into the spectral correspondence for usual Higgs bundles. We generalise this approach to arbitrary $p$ and $q$.

Let $X$ be a $\mathbb{C}$-scheme. For a relative $\U(p,q)$-Higgs bundle $(V_X \oplus W_X,\Phi_X)$ we can consider the formal expression determined by the characteristic polynomial $\text{det}(T-\Phi_X)$. This can be expanded as a polynomial in $T$ with coefficients given by sections of suitable powers of $K_X$ (the pullback of the canonical line bundle $K$ to $X \times \Sigma$). These coefficients satisfy certain constraints; since $(V_X\oplus W_X,\Phi_X)$ is isomorphic to $(V_X \oplus W_X, -\Phi_X)$, the coefficients of the odd powers in the characteristic polynomial must vanish. Moreover, assuming $p \geq q$ as usual, the maximum possible rank of $\Phi_X$ is $2q$, so the smallest possible non-zero coefficient is that of $T^r$ (for $r=p-q$ as above).

Thus the characteristic polynomial takes the form
\begin{equation}\label{RUpqCharacteristiceqn}
    \mbox{det}(T-\Phi_X)=T^{n}+b_1T^{n-2}+b_2T^{n-4}+ \,...+b_qT^r 
\end{equation}
where each $b_j$ is a section of $K_X^{2j}$; we make the following definition.

\begin{definition}\label{UpqHitchinStackdef}
    The \emph{Hitchin map for the moduli stack of $\U(p,q)$-Higgs bundles} is the morphism of stacks
    \begin{equation}\label{UpqHitchinStack1eqn}
        h_{p,q}:{\bf M}(p,q) \rightarrow B_{p,q} := \bigoplus_{j=1}^q H^0(\Sigma,K^{2j})
    \end{equation}
    sending an object $(V_X \oplus W_X,\Phi_X)$ over a $\mathbb{C}$-scheme $X$ to
    \begin{equation}\label{UpqHitchinStack2eqn}
        (b_1, ..., b_q) \in \bigoplus_{j=1}^q H^0(X \times \Sigma,K_X^{2j}) = B_{p,q}(X)
    \end{equation}
    where the $b_j$ are the coefficients of the characteristic polynomial (\ref{RUpqCharacteristiceqn}).
\end{definition}
\begin{remark}\label{UpqHitchinStackrmk}
    This is the restriction of the usual Hitchin map on the stack of rank $n$ Higgs bundles ${\bf H}(n)$ to ${\bf M}(p,q)$. We refer to $B_{p,q}$ as the \emph{$\U(p,q)$-Hitchin base} (or simply the Hitchin base, when it is unambiguous).
\end{remark}

There is a version of the Hitchin map on the coarse moduli space compatible with this definition, i.e. for any suitable topological invariants, there is a map $h_{p,q}^{ss}:M^{ss}(p,q; a,b) \rightarrow B_{p,q}$ which makes the diagram
\begin{equation}\label{SSHitchineqn}
\begin{tikzcd}
{{\bf M}^{ss}(p,q;a,b)} \arrow[d] \arrow[rd, "{h_{p,q}}"] &           \\
{M^{ss}(p,q;a,b)} \arrow[r, "{h_{p,q}^{ss}}"']             & {B_{p,q}}
\end{tikzcd}
\end{equation}
commute. This follows from the general construction of \cite[Section 2.8.1]{Schmitt}, which moreover shows that $h_{p,q}^{ss}$ is projective \cite[Proposition 2.8.1.4]{Schmitt}. 

Points in the Hitchin base correspond to spectral curves for $\U(p,q)$-Higgs bundles. We recall the definition; let $\pi:\text{Tot}(K) \rightarrow \Sigma$ denote the projection map for the total space of $K$.

\begin{definition}\label{SpectralCurvedef}
    The \emph{spectral curve} $S_{\bf b}$ associated to ${\bf b} = (b_1,...,b_q) \in B_{p,q}$ is the divisor of $\mbox{Tot}(K)$ defined by 
    \begin{equation}\label{Spectraleqn}
        \mbox{det}(\lambda-\Phi)=\lambda^{n}+b_1\lambda^{n-2}+...+b_q\lambda^r=0
    \end{equation}
    where $\lambda$ is the canonical section of $\pi^*K$.
\end{definition}

\begin{remark}\label{SpectralCurvesrmk}
    We can thus view the $\U(p,q)$-Hitchin base as the space parametrising all spectral curves of the form (\ref{Spectraleqn}). We note that for any $p'\in \N$ with $p' \geq q$, $B_{p,q}$ and $B_{p',q}$ are canonically isomorphic as abstract affine spaces by (\ref{UpqHitchinStack1eqn}). However, the spaces $B_{p,q}$ and $B_{p',q}$ should not be regarded as the same, since the spectral curves parametrised by $B_{p,q}$ and $B_{p',q}$ are not isomorphic to one another.
\end{remark}

As well as the spectral curve $S_{\bf b}$, we can define some other auxiliary covers of $\Sigma$ associated to any point ${\bf b} \in B_{p,q}$. We write
\begin{equation}\label{Spectralpolyeqn}
    P_{\bf b}(T) = T^q+b_1T^{q-1} + \cdots + b_q
\end{equation}
for a formal variable $T$. Denoting the canonical section of $\pi^*K$ on $\mathrm{Tot}(K)$ by $\lambda$, we have $S_{\bf b}$ defined by $\lambda^rP_{\bf b}(\lambda^2)=0$. We denote by $S^{sm}_{\bf b}$ the curve defined by
\begin{equation}\label{UqqSpectraleqn}
    P_{\bf b}(\lambda^2) =         \lambda^{2q}+b_1\lambda^{2q-2}+...+b_q=0
\end{equation}
inside $\mathrm{Tot}(K)$; and we denote by $C_{\bf b}$ the curve defined by
\begin{equation}\label{IntSpectraleqn}
    P_{\bf b}(\eta) = \eta^q+b_1\eta^{q-1}+...+b_q=0
\end{equation}
as a divisor in $\mbox{Tot}(K^2)$, where $\eta$ is the canonical section of $\pi_C^*K^2$, for $\pi_C:\mbox{Tot}(K^2) \rightarrow \Sigma$ the projection map. The latter curve also features in the description of $\U(q,q)$-spectral data of \cite{Schaposnik}.

By \cite[Section 5]{Hitchin2}, there is a Zariski open subset $B^{sm}_{p,q}$ of $B_{p,q}$ for which the curve $S_{\bf b}^{sm}$ is smooth. A necessary condition for ${\bf b} =(b_1,\,...,b_q)$ to be in $B^{sm}_{p,q}$ is that the section $b_q$ of $K^{2q}$ has $4q(g-1)$ distinct zeroes.

We restrict now to the case when ${\bf b} \in B_{p,q}^{sm}$. For $p=q$, $S_{\bf b} = S^{sm}_{\bf b}$ is smooth and irreducible. For $p>q$, $S_{\bf b}$ has two irreducible components, $S^{sm}_{\bf b}$ and $S_{\bf b}^{nil}$, the $r$-fold thickening of the zero-section in $\mbox{Tot}(K)$.

\begin{remark}\label{SpectralInvolutionrmk}
    The spectral curve $S_{\bf b}$ carries a natural involution $\sigma$ sending $\lambda$ to $-\lambda$, which restrict to involutions on $S_{\bf b}^{nil}$ and $S_{\bf b}^{sm}$. Its restriction to $S_{\bf b}^{nil}$ has the reduced subscheme $\Sigma \subseteq S_{\bf b}^{nil}$ as its fixed point scheme, and its restriction to $S_{\bf b}^{sm}$ has $4q(g-1)$ fixed points, the zeroes of $b_q$, which are the intersection points of $S_{\bf b}^{sm}$ with $S_{\bf b}^{nil}$ in $S_{\bf b}$ if $r > 0$. 
    
    The quotient of $S_{\bf b}^{sm}$ by $\sigma$ is isomorphic to the curve $C_{\bf b}$. The restriction $\pi:S_{\bf b}^{sm} \rightarrow \Sigma$ is a $2q$-fold cover, while $\pi_C:C_{\bf b} \rightarrow \Sigma$ is a $q$-fold cover; indeed $\pi = \pi_C \circ \rho$ where $\rho:S_{\bf b}^{sm} \rightarrow C_{\bf b}$ is the quotient map.
\end{remark}

As for usual Higgs bundles, there is a spectral correspondence for $\U(p,q)$-Higgs bundles, relating $\U(p,q)$-Higgs bundles with spectral curve $S$ to rank 1 sheaves on $S$ (see \cite{Hitchin2} and \cite{BNR} for the usual correspondence). Our statement is a generalisation of \cite[Proposition 2.2]{Schaposnik} which incorporates the $\mathbb{Z}/2$-action on $S$ determined by the involution $\sigma$. Since if $p-q >1$, $S$ is necessarily non-reduced, we will use the extended spectral correspondence of \cite{Schaub}.

\begin{remark}\label{Rank1rmk}
    Defining the rank of a torsion-free sheaf on a non-reduced scheme is a somewhat delicate matter. In our context, a sheaf $M$ on $S$ will be said to be \emph{rank 1} if for every $x\in S$ which is the generic point of an irreducible component of $S$, $M_x$ has the same length as $\mathcal O_{S,x}$ as an $\mathcal O_{S,x}$-module.
\end{remark}

The $\mathbb{Z}/2$-action on $S$ allows us to consider $\mathbb{Z}/2$-equivariant sheaves on $S$; we will denote these by pairs $(M,\tilde{\sigma})$ where $M$ is a sheaf on $S$ and $\tilde{\sigma}$ is a lift of the involution $\sigma$ to $M$. Recall that the canonical section $\lambda$ of $\pi^*K$ defines a ``multiplication map'' $\lambda:M \rightarrow M \otimes \pi^*K$ for any sheaf $M$ on $S$.

\begin{proposition}\label{SpectralCorrespondenceprp}
    Let ${\bf b}=(b_1,...,b_q) \in B_{p,q}^{sm}$, and let $S_{\bf b}$ be the curve defined by (\ref{Spectraleqn}), with projection map $\pi:S_{\bf b} \rightarrow \Sigma$. There is a functorial bijection between $\U(p,q)$-Higgs bundles $(V\oplus W,\Phi)$ with spectral curve $S_{\bf b}$ and rank 1 torsion-free $\mathbb{Z}/2$-equivariant sheaves $(M,\tilde{\sigma})$ such that $\tilde{\sigma}$ restricts to the identity on $M^{nil}$, where
    \begin{equation}\label{Mnileqn}
        M^{nil}=\Ker(\lambda^r:M \rightarrow M \otimes \pi^*K^r).
    \end{equation}
\end{proposition}

\begin{proof} 
Suppose we have such an $(M,\tilde{\sigma})$; then given a $\sigma$-invariant open set $U \subseteq S_{\bf b}$, there is a splitting
\begin{equation}\label{InvariantSplittingeqn}
    M(U)=M^+(U) \oplus M^-(U)
\end{equation}
into the invariant sections $M^+(U)$ and anti-invariant sections $M^-(U)$ under the action of $\tilde{\sigma}$. Since $\pi$ is $\sigma$-invariant, this defines a corresponding splitting
\begin{equation}\label{BundleSplittingeqn}
    \pi_*M=V \oplus W.
\end{equation}
Since $\pi_*M$ is a torsion-free coherent sheaf on a smooth curve, $V$ and $W$ are vector bundles. One can check that $V$ has rank $p$ and $W$ has rank $q$ by verifying this over any point $z \in \Sigma$ which is not a branch point of $\pi|_{S_{\bf b}^{sm}}$.

The Higgs field $\Phi$, defined as usual by pushforward of the multiplication map by $\lambda$, takes $V$ to $W$ and vice versa; hence we have produced a $\U(p,q)$-Higgs bundle from the pair $(M, \tilde{\sigma})$; and by \cite[Proposition 2.1]{Schaub} (with the correction given by \cite[Remark 2.4.3]{deCataldo}), this $\U(p,q)$-Higgs bundle has spectral curve $S_{\bf b}$.

Conversely, given a U$(p,q)$-Higgs bundle $(V\oplus W,\Phi)$, again by \cite[Proposition 2.1]{Schaub}, there is a rank 1 torsion-free sheaf $M$ on $S_{\bf b}$ such that $\pi_*M=V\oplus W$ and $\Phi$ is induced by the multiplication of $\lambda$ on $M$. Moreover, the vector bundle involution on $V \oplus W$ defined by (\ref{vbundleautomorphismeqn}) sends $\Phi$ to $-\Phi$ and so defines an involution $\tilde{\sigma}$ lifting $\sigma$. The assumption on ${\bf b}$ implies that
\begin{equation}\label{SpectralCorrespondenceeqn}
    \pi_*M^{nil}= \mbox{Ker}(\Phi^r) \subseteq V,
\end{equation}
so $\tilde{\sigma}$ restricts to the identity on $M^{nil}$.

These processes are mutually inverse by construction. Functoriality is the same as for the usual spectral correspondence, noting that a $\GL(n,\mathbb{C})$-Higgs bundle isomorphism defines a $\U(p,q)$-Higgs bundle isomorphism if and only if it intertwines the involution (\ref{vbundleautomorphismeqn}).
\end{proof}

\begin{remark}\label{SUpqSpectralDatarmk}
    There is a notion of norm of a rank 1 torsion-free sheaf $M$ on $S_{\bf b}$ defining a line bundle $\mathrm{Nm}(M)$ on $\Sigma$, which extends the definition of the norm of a line bundle on $S_{\bf b}$ \cite[Definition 2.5.1]{Carbone}. Combining Proposition \ref{SpectralCorrespondenceprp} with \cite[Proposition 4.1.1]{Carbone}, we have that $\SU(p,q)$-Higgs bundles with spectral curve $S_{\bf b}$ for ${\bf b} \in B_{p,q}^{sm}$ correspond to rank 1 torsion-free $\mathbb{Z}/2$-equivariant sheaves $(M, \tilde{\sigma})$ with $\mathrm{Nm}(M) \cong K^{n(n-1)/2}$ and with $\tilde{\sigma}|_{M^{nil}} = \text{id}_{M^{nil}}$.
\end{remark}

In Section \ref{CGerbeExtsbn}, we will need a relative version of this spectral correspondence, which we briefly outline. For an arbitrary $\mathbb{C}$-scheme $X$, and a point ${\bf b} \in B^{sm}_{p,q}(X)$, we can define the corresponding \emph{relative spectral curve} $S_{\bf b}$ as the hypersurface in $\mathrm{Tot}(K_X)$ determined by the relative version of the equation (\ref{Spectraleqn}); $S_{\bf b}$ is a finite cover of $X \times \Sigma$ and carries a natural involution $\sigma$. There is a universal spectral curve $S_{\text{id}}$ corresponding to the identity $\text{id}:B^{sm}_{p,q} \rightarrow B^{sm}_{p,q}$. We consider the stack ${\bf Coh}^\sigma_{S_{\text{id}}/B^{sm}_{p,q} \times \Sigma}$ of $\mathbb{Z}/2$-equivariant sheaves on $S_{\text{id}}$ flat over $B^{sm}_{p,q} \times \Sigma$, and its pushforward $(\pi_1)_*{\bf Coh}^\sigma_{S_{\text{id}}/B^{sm}_{p,q} \times \Sigma}$ under the projection $\pi_1:B^{sm}_{p,q} \times \Sigma \rightarrow B_{p,q}^{sm}$; these are algebraic stacks over $B^{sm}_{p,q}$ by \cite[Theorem 2.1.1]{Lieblich} and \cite[Theorem 1.3]{HR}.

\begin{definition}\label{RelativeSpectraldef}
    We define the \emph{stack ${\bf S}^{sm}(p,q)$ of relative $\U(p,q)$-spectral data} over $B^{sm}(p,q)$ as the full substack of $(\pi_1)_*{\bf Coh}^\sigma_{S_{\text{id}}/B^{sm}_{p,q} \times \Sigma}$ whose objects are defined as follows. For a $\mathbb{C}$-scheme $X$ and an $X$-point ${\bf b}$ of $B^{sm}_{p,q}$, the objects of ${\bf S}^{sm}(p,q)$ over ${\bf b}$ are $\mathbb{Z}/2$-equivariant coherent sheaves $(M,\tilde{\sigma})$ on $S_{\bf b}$, flat over $X \times \Sigma$, such that for each $\mathbb{C}$-point $x \in X$, $M|_{x \times \Sigma}$ has rank $1$ and  $\tilde{\sigma}$ restricts to the identity on ${(M|_{x \times \Sigma})^{nil}}$ (defined as in (\ref{Mnileqn})).
\end{definition}

\begin{proposition}\label{RelativeSpectralprp}
    There is an isomorphism between ${\bf S}^{sm}(p,q)$ and ${\bf M}^{sm}(p,q)$ as stacks over $B^{sm}_{p,q}$.
\end{proposition}

\begin{proof}
    As in the proof of Proposition \ref{SpectralCorrespondenceprp}, the map ${\bf S}^{sm}(p,q) \rightarrow {\bf M}^{sm}(p,q)$ is given by pushforward of $\mathbb{Z}/2$-equivariant sheaves to output Higgs sheaves, using flatness to ensure the underlying sheaf is a vector bundle and using the involution to impose the $\tilde{A}_1$-bundle structure. The fact that the resulting $\tilde{A}_1$-bundle is a $\U(p,q)$-Higgs bundle, and that the map is an isomorphism, follows from Proposition \ref{SpectralCorrespondenceprp}.
\end{proof}

We can make explicit the structure of those $\mathbb{Z}/2$-equivariant sheaves which appear in the statement of Proposition \ref{SpectralCorrespondenceprp}, and how this relates to the structure of the corresponding $\U(p,q)$-Higgs bundles. 

We first note that these equivariant sheaves have a decomposition corresponding to the decomposition for $\U(p,q)$-Higgs bundles given by the kernel-quotient map of Proposition \ref{Decompositionprp}. Let $(V \oplus W, \Phi)$ be a $\U(p,q)$-Higgs bundle with spectral curve $S_{\bf b}$ for some ${\bf b} \in B_{p,q}^{sm}$, and let $(M,\tilde{\sigma})$ be the $\mathbb{Z}/2$-equivariant sheaf on $S_{\bf b}$ corresponding to $(V \oplus W, \Phi)$ under Proposition \ref{SpectralCorrespondenceprp}.

\begin{proposition}\label{SpectralDecompositionprp}
    Let $M^{nil}$ be defined as in (\ref{Mnileqn}) and let $\overline{M} = M/M^{nil}$.
    \begin{itemize}
    \item[(i)] $M^{nil}=\Ker(\lambda)$; hence $N := \Ker(\Phi)=\pi_*M^{nil}$ and $M^{nil} = j_*N$, where $j:\Sigma \hookrightarrow S_{\bf b}$ is the inclusion of the reduced subscheme of $S_{\bf b}^{nil}$.
    \item[(ii)] The involution $\tilde{\sigma}$ induces an involution $\overline{\sigma}$ on $\overline{M}$. The pair $(\overline{M},\overline{\sigma})$ defines a $\mathbb{Z}/2$-equivariant line bundle on $S_{\bf b}^{sm}$ corresponding to the quotient $U(q,q)$-Higgs bundle $(V \oplus W/N, \overline{\Phi})$.
    \end{itemize}  
\end{proposition}

\begin{proof}
Note that for $s$ a local section of $M^{nil}$,
\begin{equation}\label{lambdaactioneqn}
   \lambda s = \tilde{\sigma}(\lambda s) =  \sigma(\lambda)\tilde{\sigma}(s) = - \lambda s,
\end{equation}
so $\lambda$ annihilates $M^{nil}$, and this gives statement (i).

The involution $\overline{\sigma}$ is well-defined by the definition of $M^{nil}$. There is an equality $M|_{S_{\bf b}\backslash S_{\bf b}^{sm}} = M^{nil}|_{S_{\bf b}\backslash S_{\bf b}^{sm}}$ since $\lambda^r$ vanishes on $S_{\bf b}^{nil}$, so $\overline{M}$ is supported on $S_{\bf b}^{sm}$. Since $\pi$ is affine, $\pi_*$ is exact, and we can deduce that the pushforward of $\overline{M}$ defines the Higgs bundle $(V \oplus W/N, \overline{\Phi})$. The proof of Proposition \ref{SpectralCorrespondenceprp} implies that $(\overline{M}, \overline{\sigma})$ is a rank 1 torsion-free $\mathbb{Z}/2$-equivariant sheaf on $S_{\bf b}^{sm}$; so since $S^{sm}_{\bf b}$ is smooth, $\overline{M}$ is a line bundle, and this proves (ii).
\end{proof}

We can view $(M,\tilde{\sigma})$ as an extension of $(\overline{M}, \overline{\sigma})$ by $(M^{nil}, \text{id}_{M^{nil}})$ as $\mathbb{Z}/2$-equivariant sheaves (see also Lemma \ref{Equivariantextlem} below).

We also give a criterion for checking when $(V \oplus W,\Phi)$ defines an object of the stack ${\bf M}^\circ(p,q)$ of Definition \ref{FUpqStackdef}.

\begin{proposition}\label{SpectralToledoprp}
     The $\U(p,q)$-Higgs bundle $(V \oplus W,\Phi)$ defines a $\mathbb{C}$-object of ${\bf M}^\circ(p,q)$ if and only if the involution $\overline{\sigma}$ acts by $+1$ on the fibres of $\overline{M}$ over every point in the ramification locus of $\pi|_{S_{\bf b}^{sm}}$.
\end{proposition}

\begin{proof}
Since ${\bf b} \in B_{p,q}^{sm}$, this is equivalent to the quotient $\U(q,q)$-Higgs bundle $(V \oplus W/N, \overline{\Phi})$ having maximal Toledo invariant $2q(g-1)$ by Remark \ref{UqqMfrmk}. The statement then follows by \cite[Theorem 3.2, (3)]{Schaposnik}.
\end{proof}

\subsection{The geometry of Hitchin fibres}\label{HitchinGeomsbn}

We will use the global results of Section \ref{Moduliscn} and the spectral correspondence of Proposition \ref{SpectralCorrespondenceprp} to describe the geometry of generic Hitchin fibres. We will assume for the rest of this section that $p >q$.

We begin by stating a simple consequence of Proposition \ref{DecompUnivprp}, which follows immediately from the fact that the kernel-quotient map $F_{p,q}$ of Proposition \ref{Decompositionprp} commutes with the relevant Hitchin maps. We recall the universal extension bundle $R^1\alpha_*({\bf C}^\bullet)$ constructed in Section \ref{Univsbn}, and for ${\bf b}\in B_{q,q}$ we denote by $h_{q,q}^{-1}({\bf b};\tau_{\max})$ the intersection of the Hitchin fibre $h^{-1}_{q,q}({\bf b})$ with the stack ${\bf M}(q,q;2q(g-1))$ of $\U(q,q)$-Higgs bundles with maximal Toledo invariant.

\begin{proposition}\label{DecompHitchinFibreprp}
    For ${\bf b} \in B^{sm}_{p,q}$, the Hitchin fibre $h^{-1}_{p,q}({\bf b})$ contains an open substack which can be identified with the total space of the restriction of the universal extension bundle $R^1\alpha_*({\bf C}^\bullet)$ to ${\bf N}(r,d) \times h_{q,q}^{-1}({\bf b}; \tau_{\max})$ (using the canonical isomorphism $B_{q,q} \cong B_{p,q}$ of Remark \ref{SpectralCurvesrmk}).
\end{proposition}

\begin{remark}\label{DecompHitchinFibrermk}
    It is straightforward to see that the open substack of the Hitchin fibre described in Proposition \ref{DecompHitchinFibreprp} intersects ${\bf M}(p,q;a,b)$ for every choice of topological invariants $(p,q;a,b)$.
\end{remark}

We can combine this with the spectral correspondence using Proposition \ref{SpectralDecompositionprp} and the following lemma. As in Section \ref{SpectralCurvessbn}, we denote by $S_{\bf b}$ the spectral curve associated with ${\bf b} \in B_{p,q}^{sm}$, defined by (\ref{Spectraleqn}), with its corresponding involution denoted by $\sigma$ and its smooth and non-reduced components denoted by $S_{\bf b}^{sm}$ and $S^{nil}_{\bf b}$ respectively. We denote by $j:\Sigma \hookrightarrow S_{\bf b}$ the inclusion of the reduced subscheme of $S^{nil}_{\bf b}$.

\begin{lemma}\label{Equivariantextlem}
     Let $M^{nil}=j_*N$ for $N$ a rank $r$ vector bundle on $\Sigma$, and let $(\overline{M},\overline{\sigma})$ be a $\mathbb{Z}/2$-equivariant line bundle on $S_{\bf b}^{sm}$ with corresponding $\U(q,q)$-Higgs bundle $(V \oplus W, \Phi)$ on $\Sigma$. Viewing $M^{nil}$ as a $\mathbb{Z}/2$-equivariant sheaf on $S^{nil}$ with trivial $\mathbb{Z}/2$-action, there is a functorial bijection between $\mathbb{Z}/2$-equivariant extensions of $(\overline{M},\overline{\sigma})$ by $M^{nil}$ and $\tilde{A}_1$-extensions of $(V \oplus W, \Phi)$ by $N$.
\end{lemma}

\begin{proof}
This can be seen from Proposition \ref{SpectralCorrespondenceprp} and Proposition \ref{SpectralDecompositionprp}, observing that an $\tilde{A}_1$-extension of $(V \oplus W, \Phi)$ by $N$ is exactly a Higgs bundle extension such that the involution (\ref{vbundleautomorphismeqn}) on $(V \oplus W, \Phi)$ lifts to a corresponding involution on the extension restricting to the identity on $N$.
\end{proof}

We denote by ${\bf Pic}^{\sigma}_{+}(S_{\bf b}^{sm})$ the stack of $\mathbb{Z}/2$-equivariant line bundles on $S_{\bf b}^{sm}$ with $+1$ action over every point of the ramification of $S_{\bf b}^{sm}$ over $\Sigma$ (as in Proposition \ref{SpectralToledoprp}).

\begin{corollary}\label{SpectralCorrGeom1cor}
    The fibre $h_{p,q}^{-1}({\bf b})$ for ${\bf b} \in B_{p,q}^{sm}$ contains an open substack which can be identified with the total space of the vector bundle $\mathcal F$ on ${\bf N}(r) \times {\bf Pic}^{\sigma}_{+}(S_{\bf b}^{sm})$ whose fibre over a pair $(N,(\overline{M}, \overline{\sigma}))$ is given by the space of $\mathbb{Z}/2$-equivariant extensions of $(\overline{M}, \overline{\sigma})$ by $j_*N$.
\end{corollary}

We can also combine this with \cite[Theorem 9]{Schaposnik}, describing the $\U(q,q)$-Hitchin fibre in terms of line bundles on the quotient curve $C_{\bf b}$ of $S_{\bf b}^{sm}$ (see Section \ref{SpectralCurvessbn}).

\begin{corollary}\label{SpectralCorrGeom2cor}
    The open substack of $h^{-1}_{p,q}({\bf b})$ described in Corollary \ref{SpectralCorrGeom1cor} can be identified with the total space of a vector bundle $\mathcal F$ of rank $4qr(g-1)$ over ${\bf N}(r;d) \times {\bf Pic}(C_{\bf b})$.
\end{corollary}

We incorporate stability to describe Hitchin fibres in the coarse moduli space using the results of Section \ref{Stabilitysbn}.

Fix a tuple $(p,q;a,b)$ of topological invariants satisfying the Milnor-Wood inequality (\ref{MWeqn}) strictly, and consider the Hitchin map on the coarse moduli space $h_{p,q}^{ss}:M^{ss}(p,q;a,b) \rightarrow B_{p,q}$. Let $\text{Pic}^{\sigma,e}_+(S_{\bf b}^{sm})$ denote the variety parametrising isomorphism classes of $\mathbb{Z}/2$-equivariant line bundles on $S_{\bf b}^{sm}$ of degree $e$, with $+1$ action over every ramification point of $\pi|_{S_{\bf b}^{sm}}$. There is a canonical morphism ${\bf Pic}_+^{\sigma,e}(S_{\bf b}^{sm}) \rightarrow \text{Pic}_+^{\sigma,e}(S_{\bf b}^{sm})$ which is a $\mathbb{G}_m$-gerbe, and $\text{Pic}^{\sigma,e}_+(S_{\bf b}^{sm})$ is a torsor for the abelian variety $\text{Pic}^{\sigma,0}_+(S_{\bf b}^{sm})$.

\begin{theorem}\label{StableHitchinFibrethm}
    Let ${\bf b} \in B^{sm}_{p,q}$. The fibre $(h_{p,q}^{ss})^{-1}({\bf b})$ is birational to an \'{e}tale projective bundle $\mathbb{P}(\mathcal F)$ on $N^{ss}(r;d) \times \mathrm{Pic}^{\sigma, e}_+(S_{\bf b}^{sm})$, for $d=a-b-2q(g-1)$ and $e=2b+4q^2(g-1)$. The fibre of $\mathcal F$ over a point represented by a pair $(N,(\overline{M}, \overline{\sigma}))$ is given by the space of $\mathbb{Z}/2$-equivariant extensions of $(\overline{M}, \overline{\sigma})$ by $j_*N$.
\end{theorem}

\begin{proof}
Combining Proposition \ref{stabledecompprp} with Corollary \ref{SpectralCorrGeom1cor}, and using the degree calculations in \cite[Section 4]{BNR}, we can deduce that the Hitchin fibre contains a component birational to $\mathbb{P}(\mathcal F)$; so we need only justify that the fibre is irreducible. Using Proposition \ref{ExtDimensionprp} and the dimension calculation for $(h_{q,q}^{ss})^{-1}({\bf b})$ in \cite[Proposition 4.1]{Schaposnik}, we can calculate that $\mathbb{P}(\mathcal F)$ has dimension equal to the expected dimension of the Hitchin fibre, $(p^2+2pq-q^2-q)(g-1)+1$. Any other component of the fibre must have dimension at least as large as this.

Let $(V \oplus W,\Phi)$ be a stable $\U(p,q)$-Higgs bundle corresponding to a point in the Hitchin fibre. If it defines a $\mathbb{C}$-point of ${\bf M}^\circ(p,q)$ (as in Definition \ref{FUpqStackdef}), then by construction, the corresponding point of the Hitchin fibre is contained in the component birational to $\mathbb{P}(\mathcal F)$.

So we consider the points of the Hitchin fibre whose corresponding $\U(p,q)$-Higgs bundle does not define a $\mathbb{C}$-point of ${\bf M}^\circ(p,q)$. Since $(V \oplus W, \Phi)$ has smooth spectral curve, $N = Ker(\Phi)$ still defines a subbundle of $V$ of rank $r$, and the quotient Higgs bundle $(\overline{V} \oplus W, \overline{\Phi})$, for $\overline{V}=V/N$, defines a point of $(h_{q,q}^{ss})^{-1}({\bf b})$; $(V \oplus W, \Phi)$ can be expressed as an $\tilde{A}_1$-extension of $(\overline{V} \oplus W, \overline{\Phi})$ by $N$. The Toledo invariant of $(\overline{V} \oplus W, \Phi)$ is bounded as
\begin{equation}\label{StableHitchinFibreeqn}
	-2q(g-1) \leq \tau(\overline{V} \oplus W,\overline{\Phi}) < \tau_{max} := 2q(g-1),
\end{equation}
and fixing the Toledo invariant determines the topological invariants of $(\overline{V} \oplus W, \overline{\Phi})$ and the degree of $N$ (since the topological invariants of $(V \oplus W, \Phi)$ are fixed). In particular, there are finitely many possibilities for the topological invariants of $N$ and $(\overline{V} \oplus W, \overline{\Phi})$. 

Again using Proposition \ref{ExtDimensionprp} and \cite[Proposition 4.1]{Schaposnik}, we can calculate an upper bound for the dimension of the parameter space of isomorphism classes of all such $\U(p,q)$-Higgs bundles, and observe that this dimension is strictly smaller than the expected dimension of the Hitchin fibre. Thus these points cannot constitute a distinct component in the Hitchin fibre, and so the fibre is irreducible and the statement is proved.
\end{proof}

\begin{remark}\label{SUpqHitchinFibrermk}
    Denote by $h_{0;p,q}^{ss}$ the restriction of the Hitchin map on $M^{ss}(p,q;\tau/2,-\tau/2)$ to the moduli space of semistable $\SU(p,q)$-Higgs bundles $M^{ss}_0(p,q;\tau)$. For ${\bf b} \in B^{sm}_{p,q}$, the fibre $(h_{0;p,q}^{ss})^{-1}({\bf b})$ is birational to the restriction of the projective bundle $\mathbb{P}(\mathcal F)$ to the closed subscheme of $N^{ss}(r;d) \times \text{Pic}_+^{\sigma,e}(S_{\bf b}^{sm})$ whose points $(N, (\overline{M}, \overline{\sigma}))$ satisfy $\det(N) \otimes \text{Nm}(\overline{M}) \cong K^{n(n-1)/2.}$
\end{remark}

\subsection{Regularity and cameral data for \texorpdfstring{$\U(p,q)$}{U(p,q)}-Higgs bundles}\label{Regularsbn}
We will now focus on the open substack of regular $\U(p,q)$-Higgs bundles in ${\bf M}(p,q)$. We can incorporate regularity into our statements from Section \ref{HitchinGeomsbn} and we will describe the regular locus of the Hitchin fibration via a central gerbe extension. We will also consider the cameral data of \cite{GPPN} in the quasi-split cases and the intermediate abelian fibration of \cite{Fruh} in the non-quasi-split cases. 

Recall from Section \ref{Prelimssbn} the group $H_{p,q}$ (see \eqref{eq:Hpq}) and the isotropy representation of $H_{p,q}$ acting on $\mathfrak{m}_{p,q}$ from \eqref{isotropyrepeqn}.

A \textit{regular} element of $\mathfrak{m}_{p,q}$ is one whose centraliser in $H_{p,q}$ has minimal dimension.

\begin{remark}\label{RegularEvalsrmk}
    If, as usual, $p \geq q$ and $r=p-q$, we can explicitly describe a regular element of $\mathfrak{m}_{p,q}$ as a matrix of the form (\ref{isotropyrepeqn}) such that every eigenvalue has geometric multiplicity $1$, except the eigenvalue $0$ which has geometric multiplicity $r$, if $r \neq 0$.
\end{remark}

\begin{definition}\label{RegularUpqHiggsdef}
    A $\mbox{U}(p,q)$-Higgs bundle $(E,\Phi)$ over $\Sigma$ relative to a $\mathbb{C}$-scheme $X$ is \emph{regular} if for every geometric point $z \in X \times \Sigma$, $\Phi_z \in \mathfrak{m}_{p,q}$ is regular (in any trivialisation around $x$).

    The \emph{stack of regular $\mbox{U}(p,q)$-Higgs bundles} ${\bf M}^{reg}(p,q)$ is the open substack of ${\bf M}(p,q)$ whose points are regular relative $\mbox{U}(p,q)$-Higgs bundles.
\end{definition}

\begin{remark}\label{RegularUpqHiggs2rmk}
    If $p > q$, ${\bf M}^{reg}(p,q)$ is a substack of the stack ${\bf M}^\circ(p,q)$ of Definition \ref{FUpqStackdef}, by the geometric multiplicity condition on $0$. For $p=q$, it is known that ${\bf M}^{sm}(q,q)$ is a substack of ${\bf M}^{reg}(q,q)$; this can be seen directly by considering the implications of the exact sequence in \cite[Remark 3.7]{BNR} on the geometric multiplicity of eigenvalues.
\end{remark}

We can readily incorporate regularity into our spectral data using the following lemma; we use the notation of Proposition \ref{DecompHitchinFibreprp}.

\begin{lemma}\label{ExtBundleSplitlem}
    For ${\bf b} \in B_{q,q}^{sm}$, the restriction $\mathcal F$ of the universal extension bundle $R^1\alpha_*({\bf C}^\bullet)$ to ${\bf N}(r) \times h^{-1}_{q,q}({\bf b};\tau_{\max})$ splits as
    \begin{equation}\label{ExtBundleSplit1eqn}
        \mathcal F = \bigoplus_{z \in D_{\bf b}} \mathcal F_{[z]}
    \end{equation}
    where $D_{\bf b}$ is the set of $4q(g-1)$ points in $\Sigma$ where $b_q$ vanishes, and each $\mathcal F_{[z]}$ is locally free of rank $r$.
\end{lemma}

\begin{proof}
By Proposition \ref{TorsionExtprp}, there is an isomorphism from $\mathcal F$ to the sheaf $\mathcal T$ whose fibre over a $\mathbb{C}$-valued point $(N,(V\oplus W, \Phi))$ is the vector space $H^0(T)$ for $T$ defined as in (\ref{TorsionExt2eqn}). Since $T$ is a torsion sheaf on a curve, it splits as
\begin{equation}\label{ExtBundleSplit2eqn}
    T = \bigoplus_{z \in \text{supp}(T)}T_z
\end{equation}
and there is a corresponding splitting of $H^0(T)$. Noting that $\mbox{supp}(T)$ is exactly the vanishing of $b_q$ on $\Sigma$, and is thus independent of the point in ${\bf N}(r) \times h_{q,q}({\bf b};\tau_{\max})$, this moreover induces a global splitting of $\mathcal F$.
\end{proof}

 Using this splitting, we can describe the regular points in the Hitchin fibre precisely. Denote by $h^{reg}_{p,q}$ the restriction of $h_{p,q}$ to ${\bf M}^{reg}(p,q)$, and recall the notation of Corollary \ref{SpectralCorrGeom1cor}.
\begin{proposition}\label{RegSpecCorrprp}
    If $p > q$ and ${\bf b} \in B_{p,q}^{sm}$, the regular Hitchin fibre $(h^{reg}_{p,q})^{-1}({\bf b})$ can be identified, via the kernel-quotient map $F_{p,q}$, with the open substack 
    \begin{equation}\label{RegSpecCorreqn}
        \prod_{z \in D_{\bf b}} \mathcal F_{[z]}\backslash 0_{[z]}
    \end{equation}
    of the total space of the vector bundle $\mathcal F$ on ${\bf N}(r) \times {\bf Pic}^{\sigma}_+(S_{\bf b}^{sm})$, where $0_{[z]}$ is the zero section of $\mathcal F_{[z]}$.

    In particular, $(h^{reg}_{p,q})^{-1}({\bf b})$ is a fibre bundle over ${\bf N}(r) \times {\bf Pic}^{\sigma}_+(S_{\bf b}^{sm})$ whose fibres are isomorphic to $(\mathbb{C}^r\backslash \{ 0\})^{4q(g-1)}$.
\end{proposition}

\begin{proof}
The condition on ${\bf b}$ ensures that the associated quotient $\mbox{U}(q,q)$-Higgs bundle is regular, and so the geometric multiplicity condition on non-zero eigenvalues is satisfied. The condition on the eigenvalue zero is exactly that the Higgs field extension is non-vanishing whenever $b_q$ has a zero; so the statement follows by Proposition \ref{TorsionExtprp}.
\end{proof}

\begin{definition}
    A {\it cameral datum} is a $\C$-point of $\mathcal{F}$, corresponding to a $\U(p,q)$-Higgs bundle under Proposition \ref{RegSpecCorrprp}. 
\end{definition}

The name {\it cameral data} will become clear from Section \ref{sec:cam_quasi_split}, where we explain how elements in ${\bf Pic}^{\sigma}_+(S_{\bf b}^{sm})$ correspond to principal bundles on the so called {\it cameral cover}.

\subsection{The Hitchin fibration as a central gerbe extension}\label{CGerbeExtsbn}
The notion of regularity arises naturally in the context of {\it gerbes}, of which the Hitchin map yields an example when restricted to the regular locus, as proven by Donagi--Gaitgory for usual Higgs bundles for complex reductive  groups \cite{DG} (see also \cite{Scognamillo}, \cite{Donagi}) and by Garc\'ia-Prada and the second author for quasi split groups \cite{GPPN}. Indeed, it allows to control the inertia stack making the stack locally connected, so that by local non emptyness it is a gerbe. The same idea applies to other orbits of the adjoint action as shown by the first author in \cite{Fruh}.

We thus now consider the moduli stack of $\U(p,q)$-Higgs bundles from the perspective of \cite{GPPN}, and describe the Hitchin fibration for $\U(p,q)$ in terms of a central extension of gerbes when $p > q$. The case $p=q$ also has a gerbe structure which is abelian; that case, and the case of $p=q+1$ are considered in greater detail in Section \ref{sec:cam_quasi_split}.

The definition of a $\U(p,q)$-Higgs bundle in terms of the isotropy representation for $\U(p,q)$ gives an alternative description of the moduli stack of $\U(p,q)$-Higgs bundles in terms of mapping stacks. We have, in the notation of Section \ref{Prelimssbn},
\begin{equation}\label{UpqStackLie1eqn}
    {\bf M}(p,q) = \mathrm{Sec}(\Sigma,[\mathfrak{m}_{p,q} \otimes K/H_{p,q}])
\end{equation}
i.e. ${\bf M}(p,q)$ is the stack of sections of the quotient stack $[\mathfrak{m}_{p,q} \otimes K/H_{p,q}]$ viewed as a stack fibered over $\Sigma$. Similarly, we have
\begin{equation}\label{UpqStackLie2eqn}
    {\bf M}^{reg}(p,q) = \mathrm{Sec}(\Sigma,[\mathfrak{m}_{p,q}^{reg} \otimes K/H_{p,q}]).
\end{equation}

The Hitchin map also has a description in this set-up. We choose a maximal toral subalgebra $\mathfrak{a}_{p,q}$ of $\mathfrak{m}_{p,q}$; we take
\begin{equation}\label{MaxlToralSubalgeqn}
    \mathfrak{a}_{p,q} = \left\{ \begin{pmatrix}
        0 & A \\
        A^T & 0
    \end{pmatrix} \, |\, A = \begin{pmatrix}
        D_q \\
        0_{r\times q}
    \end{pmatrix}\right\}
\end{equation}
where $D_q$ is a diagonal $q \times q$ matrix. The group $W_{p,q} = N_{H_{p,q}}(\mathfrak{a}_{p,q})/C_{H_{p,q}}(\mathfrak{a}_{p,q})$ is a finite group acting by complex reflections on $\mathfrak{a}_{p,q}$; e.g. for our choice of $\mathfrak{a}_{p,q}$, $W_{p,q}$ can be identified with the group of linear transformations of $\mathfrak{a}_{p,q}$ generated by the permutations of the diagonal entries of $D_q$ together with the sign-change transformations for each of these entries.

There is a Chevalley map
\begin{equation}
    \label{eq:real_Chevalley}
    \chi_{p,q}:\mathfrak{m}_{p,q} \rightarrow \mathfrak{c}_{p,q} := \mathfrak{a}_{p,q}/W_{p,q},
\end{equation} 
which realises the affine GIT quotient of $\mathfrak{m}_{p,q}$ by $H_{p,q}$; in particular $\chi_{p,q}$ is $H$-invariant, and it is also equivariant with respect to the $\mathbb{G}_m$-actions on $\mathfrak{m}_{p,q}$ and $\mathfrak{c}_{p,q}$ induced by scaling. Thus it induces a map $\boldsymbol{\chi}_{p,q}:[\mathfrak{m}_{p,q} \otimes K/H_{p,q}] \rightarrow \mathfrak{c}_{p,q;K} := \mathfrak{c}_{p,q} \times^{\mathbb{G}_m} K$. We can identify the Hitchin base as
\begin{equation}\label{HitchinBaseLieeqn}
    B_{p,q} = H^0(\Sigma,\mathfrak{c}_{p,q;K});
\end{equation}
the Hitchin map $h_{p,q}$ is then the map induced from $\boldsymbol{\chi}_{p,q}$. The properties of the map $\boldsymbol{\chi}_{p,q}$ are reflected in the properties of the Hitchin map.

Denote the restrictions of $\chi_{p,q}$ to $\mathfrak{m}_{p,q}^{reg}$ and $\boldsymbol{\chi}_{p,q}$ to $[\mathfrak{m}_{p,q}^{reg} \otimes K/H_{p,q}]$ by $\chi_{p,q}^{reg}$ and $\boldsymbol{\chi}^{reg}_{p,q}$ respectively. By Theorem 9 of \cite{KR}, $\chi^{reg}_{p,q}$ is a geometric quotient for the conjugation action of the group $(H_{p,q})_\theta$, where
\begin{equation}
    (H_{p,q})_\theta = \{h \in \GL(n,\mathbb{C}) \, | \, h^{-1}\theta(h) = \lambda I_{n}, \, \lambda \in \mathbb{C}^*\}.
\end{equation}

\begin{lemma}\label{UpqGeometricQlem}
    For $p > q$, $(H_{p,q})_{\theta} = H_{p,q}$.
\end{lemma}

\begin{proof}
    If we write $g \in \GL(n,\C)$ in block matrix form (according to the partition $n = p+q$) as
    \begin{equation}
        g = \begin{pmatrix}
            A & B \\
            C & D
        \end{pmatrix},
    \end{equation}
    then
    \begin{equation}
        \theta(g) = \begin{pmatrix}
                       A & -B \\
                       -C & D
                    \end{pmatrix}.
    \end{equation}
    If $\theta(g) =\lambda g$ for some $\lambda \neq 1$, then in particular, $A = D = 0$, i.e. $g \in \m_{p,q}$ (under the inclusion of $\GL(n,\C)$ in $\gl(n,\C)$). But this is a contradiction, as $g$ then has a non-zero kernel so cannot be invertible.
\end{proof}

\begin{remark}
    When $p=q$, $(H_{p,p})_\theta$ is strictly larger than $H_{p,p}$ as discussed in Section \ref{sec:cam_quasi_split}. 
\end{remark}

We will consider the structure of $[\mathfrak{m}_{p,q}^{reg} \otimes K/H_{p,q}]$ as a gerbe; we recall the definition. Let $\mathcal X \rightarrow X$ be a stack over a scheme $X$; in general, we will not assume that $\mathcal X$ is algebraic (but see Remark \ref{AlgebraicGerbermk} below).

\begin{definition}\label{Gerbedef}
    The stack $\mathcal X$ is a \emph{gerbe} on $X$ if there is an \'{e}tale cover $U \rightarrow X$ and a sheaf of groups $\mathcal G$ on $U$ such that $\mathcal X \times_X U$ is isomorphic to the classifying stack ${\bf B}\mathcal G$ and the map $\mathcal X \rightarrow X$ can be locally identified with the structure map ${\bf B}\mathcal G \rightarrow U$.

    The gerbe is said to be \emph{trivial} if the \'{e}tale cover $U \rightarrow X$ can be taken to be the identity map $X \rightarrow X$.
\end{definition}

\begin{remark}\label{Gerbermk}
    For a trivial gerbe on $X$, we refer to a choice for the sheaf of groups $\mathcal G$ on $X$ in Definition \ref{Gerbedef} as a \emph{structure group} for the gerbe. There are notions of structure group (and the related notion of a band) for arbitrary gerbes, but we will not need them here.
\end{remark}

A choice of square root of $K$ determines a global section $\kappa_{p,q}$ to the Hitchin map $h^{reg}_{p,q}$; this is the Hitchin-Kostant-Rallis (or HKR) section constructed in \cite{GPPNR}. There is a variant of this for $\boldsymbol{\chi}^{reg}_{p,q}$.

\begin{lemma}\label{LocalHKRlem}
    A choice of square-root of $K$ determines a global section $\boldsymbol{\kappa}_{p,q}$ of $\boldsymbol{\chi}^{reg}_{p,q}$, compatible with the HKR section $\kappa_{p,q}$.
\end{lemma}

\begin{proof} 
The constructions in Section 6.3 and 6.4 of \cite{GPPNR} carry over to this setting, noting that this case is greatly simplified as we do not need to consider stability.
\end{proof}

We will call these sections $\boldsymbol{\kappa}_{p,q}$ the \emph{local HKR sections}. 

Let $\mathcal I_{p,q}$ denote the $H_{p,q}$-centraliser group scheme over $\mathfrak{m}_{p,q}^{reg}$, i.e. the group scheme whose fibre over a point $x \in \mathfrak{m}_{p,q}^{reg}$ is $(\mathcal I_{p,q})_x = C_{H_{p,q}}(x)$. By equivariance with respect to the actions of $H_{p,q}$ and $\mathbb{C}^*$, $\mathcal I_{p,q}$ induces a group stack, representable in schemes, over $[\mathfrak{m}^{reg}_{p,q}\otimes K/H_{p,q}]$; by an abuse of notation, we will denote this group stack also by $\mathcal I_{p,q}$.  Lemma \ref{LocalHKRlem} and \cite[Theorem 4.3.13]{Peon-Nieto1} (with the modifications of Section 3 of \cite{HM}) imply the following.

\begin{proposition}\label{Upqgerbeprp}
    The stack $[\mathfrak{m}_{p,q}^{reg}\otimes K/H_{p,q}]$ is a trivial gerbe over $\mathfrak{c}_{p,q;K}$, and for any local HKR section $\boldsymbol{\kappa}_{p,q}$ the group scheme  $\boldsymbol{\kappa}_{p,q}^*\mathcal I_{p,q}$ on $\mathfrak{c}_{p,q;K}$ is a structure group for the gerbe.
\end{proposition}

\begin{remark}\label{Upqgerbermk}
    In the particular case of $p=q+1$, the commutative group scheme $\mathcal I_{q+1,q}$ on $\mathfrak{m}_{q+1,q}^{reg}$ determines a commutative group scheme $\mathcal J_{q+1,q}$ on $\mathfrak{c}_{q+1,q;K}$ by $K$-twisted descent \cite[Proposition 11 \& Lemma 22]{GPPN}; in that case, $\boldsymbol{\kappa}_{q+1,q}^*\mathcal I_{q+1,q} = \mathcal J_{q+1,q}$. This group is described more explicitly in Section \ref{sec:cam_quasi_split}.
\end{remark}

We shall describe the structure of this gerbe in terms of a \emph{central gerbe extension} in the sense of \cite{Yekutieli}; we sketch this construction. Let $X$ be a scheme, and let $\mathscr G$ and $\mathscr H$ be gerbes on $X$. For any morphism $f:\mathscr G \rightarrow \mathscr H$ of stacks over $X$, there is a notion of \emph{kernel} $\mathcal N$ \cite[Proposition 3.7]{Yekutieli}. The kernel $\mathcal N$ is not a substack of $\mathscr G$, but rather a fibered subcategory whose objects coincide with those of $\mathscr G$ and whose morphisms are the automorphisms in $\mathrm{Mor}(\mathscr G)$ which map to the identity under $f$.

If $f$ is full and essentially surjective (as a functor on categories), then the diagram of functors
\begin{equation}\label{Gerbeextensioneqn}
\begin{tikzcd}
\mathcal N \arrow[r] & \mathscr G \arrow[r, "f"] & \mathscr H
\end{tikzcd}
\end{equation}
is referred to as an \emph{extension of gerbes}; $\mathscr G$ can be regarded as an extension of $\mathscr H$ by $\mathcal N$. The inclusion $\mathcal N \rightarrow \mathscr G$ induces for every object $Y$ of $\mathcal N$ a subgroup inclusion $\mathcal Aut_\mathcal N(Y) \leq \mathcal Aut_\mathscr G(Y)$; if the subgroup $\mathcal Aut_\mathcal N(Y)$ is contained in the centre of $\mathcal Aut_\mathscr G(Y)$ for every $Y \in \text{Ob}\, \mathcal N$, the extension (\ref{Gerbeextensioneqn}) is called \emph{central}. 

It is possible to reverse this construction using \cite[Theorem 3.13]{Yekutieli}. For a gerbe $\mathscr G$ and a fibered subcategory $\mathcal N$ of $\mathscr G$ satisfying a number of specific properties, it is possible to construct a gerbe $\mathscr H =\mathscr G/\mathcal N$ and a morphism $f:\mathscr G \rightarrow \mathscr G/\mathcal N$ such that the corresponding diagram (\ref{Gerbeextensioneqn}) is an extension of gerbes; in general, 
$\mathcal N$ is required to be a \emph{normal subgroupoid} of $\mathscr G$ in the terminology of \cite[Definition 3.6]{Yekutieli}. We will not give the full details, as we will only require the following specific case. Suppose the gerbe $\mathscr G$ is trivial with structure group $\mathcal I$ for some group scheme on $X$, and there is a subgroup scheme $\mathcal J$ of $\mathcal I$ such that for each geometric point $x \in X$, the fibre $\mathcal J_x$ is the centre of $\mathcal I_x$. Then $\mathcal J$ induces a normal subgroupoid $\mathscr Z$ of $\mathscr G$ such that
\begin{equation}\label{ZGerbeExtneqn}
\begin{tikzcd}
\mathscr Z  \arrow[r] & \mathscr G \arrow[r] & \mathscr G/\mathscr Z
\end{tikzcd}
\end{equation}
is a central extension of gerbes. The gerbe $\mathcal G/\mathscr Z$ is trivial on $X$, and has the sheaf of groups $\mathcal Inn(\mathcal I):=\mathcal I/\mathcal J$ of inner automorphisms of $\mathcal I$ as a structure group. 

\begin{remark}\label{AlgebraicGerbermk}
    The gerbes considered in \cite{Yekutieli} are not necessarily algebraic (as stacks). Nevertheless, in the construction above, the gerbes $\mathscr G$ and $\mathscr G/\mathscr Z$ are algebraic provided the group schemes $\mathcal J$ and $\mathcal I$ are smooth over $X$. One way of seeing this is by viewing $\mathscr G/\mathscr Z$ alternatively as the rigidification of $\mathscr G$ by $\mathcal J$ in the sense of \cite[Appendix A]{AOV}.
\end{remark}

We apply this construction to our setup, i.e. taking $\mathscr G = [\mathfrak{m}^{reg}_{p,q} \otimes K/H_{p,q}]$. We observe that there is an inclusion $\mathfrak{m}_{q+1,q} \subseteq \mathfrak{m}_{p,q}$ induced by the standard vector space inclusion $\mathbb{C}^{q+1} \oplus \mathbb{C}^q \hookrightarrow\mathbb{C}^p \oplus \mathbb{C}^q$. This restricts to an inclusion $\mathfrak{m}^{reg}_{q+1,q} \subseteq \mathfrak{m}_{p,q}^{reg}$ which identifies the maximal toral subalgebra $\mathfrak{a}_{q+1,q}$ with $\mathfrak{a}_{p,q}$ and induces an identification $W_{q+1,q} =W_{p,q}$. The key observation is the following.

\begin{lemma}\label{UpqCentrelem}
    There is a monomorphism of group schemes $\iota:\mathcal I_{q+1,q} \rightarrow \mathcal I_{p,q}|_{\mathfrak{m}_{q+1,q}^{reg}}$ over $\mathfrak{m}^{reg}_{q+1,q}$ which induces an identification of $C_{H_{q+1,q}}(x)$ with the centre of $C_{H_{p,q}}(x)$ for every $x \in \mathfrak{m}^{reg}_{q+1,q}$.
\end{lemma}

\begin{remark}\label{UpqCentrermk}
    The inclusion $\mathbb{C}^{q+1} \oplus \mathbb{C}^q \hookrightarrow \mathbb{C}^p \oplus \mathbb{C}^q$ also induces a subgroup inclusion $H_{q+1,q} \leq H_{p,q}$ which respects the isotropy actions; hence, there is a standard inclusion of group schemes $\mathcal I_{q+1,q} \leq \mathcal I_{p,q}|_{\mathfrak{m}_{q+1,q}^{reg}}$. However, the monomorphism $\iota$ of Lemma \ref{UpqCentrelem} does not coincide with this one.
\end{remark}

\begin{proof}
For any point $x \in \mathfrak{m}_{q+1,q}^{reg}$, regarded as an endomorphism of $\mathbb{C}^{q+1}\oplus \mathbb{C}^q$, $x$ has a kernel of dimension 1 contained in the first summand (see Remark \ref{RegularEvalsrmk}). The centraliser $C_{H_{q+1,q}}(x)$ preserves the kernel of $x$, and so defines a character $\rho:C_{H_{q+1,q}}(x) \rightarrow \mathbb{C}^*$ by sending an automorphism $h \in C_{H_{q+1,q}}(x)$ to $h|_{\Ker(x)}$. Fibrewise, we can define a homomorphism $\iota_x:C_{H_{q+1,q}}(x) \rightarrow H_{p,q}$ by assigning to each $h \in C_{H_{q+1,q}}(x)$ the linear automorphism $\iota_x(h)$ of $\mathbb{C}^{p} \oplus \mathbb{C}^q$ which acts by $h$ on the subspace $\mathbb{C}^{q+1} \oplus \mathbb{C}^q$ and acts by $\rho(h)$ on each of the remaining coordinate subspaces in the first summand. It is straightforward to see that $\iota_x$ is a monomorphism factoring through the subgroup $C_{H_{p,q}}(x)$ in $H_{p,q}$. 

One can verify by direct matrix calculations that $\iota_x$ identifies $C_{H_{q+1,q}}(x)$ with the centre of $C_{H_{p,q}}(x)$ for each $x \in \mathfrak{m}_{p,q}^{reg}$; we omit the details.
\end{proof}

We also observe that the local HKR sections are compatible under the inclusion $\mathfrak{m}_{q+1,q} \hookrightarrow\mathfrak{m}_{p,q}$; we assume that we have fixed some choice of square-root of $K$.

\begin{lemma}\label{HKRCompatlem}
    Under the identification $\mathfrak{c}_{q+1,q;K} = \mathfrak{c}_{p,q;K}$, the local HKR sections $\boldsymbol{\kappa}_{q+1,q}$ and $\boldsymbol{\kappa}_{p,q}$ coincide.
\end{lemma}

\begin{proof}
    The construction of the HKR sections is defined via a maximal split Lie subalgebra (see the local construction in \cite[Theorems 11, 12 and 13]{KR} and the global version in \cite[Theorem 6.13]{GPPNR}). Then it suffices to observe that a maximal split Lie subalgebra in $\mathfrak{m}_{q+1,q}$ also defines a maximal split Lie subalgebra in $\mathfrak{m}_{p,q}$ (e.g. using the characterisation in \cite[Proposition 23]{KR}).
\end{proof}

We have the following simple consequence. We denote by $\mathscr Z_{q+1,q}$ the normal subgroupoid of $[\mathfrak{m}^{reg}_{p,q} \otimes K/H_{p,q}]$ corresponding to the monomorphism $\iota:\mathcal J_{q+1,q} \rightarrow \boldsymbol{\kappa}_{p,q}^*\mathcal I_{p,q}$ over $\mathfrak{c}_{p,q;K}$.

\begin{theorem}\label{CentralExtensionthm}
  There is a gerbe $\mathscr H_{p,q}$ and a morphism $[\mathfrak{m}^{reg}_{p,q} \otimes K/H_{p,q}] \rightarrow \mathscr H_{p,q}$ such that the diagram
  \begin{equation}\label{CentralExtensioneqn}
        \begin{tikzcd}
        \mathscr Z_{q+1,q}  \arrow[r] & {[\mathfrak{m}^{reg}_{p,q} \otimes K/H_{p,q}]} \arrow[r] & \mathscr H_{p,q}
        \end{tikzcd}
    \end{equation}
    is a central extension of gerbes.
\end{theorem}

\begin{remark}\label{CentralExtensionrmk}
    The gerbe $\mathscr H_{p,q}$ is algebraic, since $\mathcal I_{q+1,q}$ is smooth over $\mathfrak{m}_{q+1,q}^{reg}$ by \cite[Lemma 5]{GPPN}.
\end{remark}

We can see this phenomenon at the level of the $\U(p,q)$-Hitchin fibration using a Picard stack action, in the spirit of \cite[Section 4]{Ngo1}. We restrict to the locus $B^{sm}_{p,q}$ in the Hitchin base $B_{p,q}$, and give a simple description in terms of spectral data.

We consider the restriction ${\bf M}^{sm}(p,q)$ of ${\bf M}(p,q)$ to the locus $B^{sm}_{p,q}$. We recall from Proposition \ref{RelativeSpectralprp} that ${\bf M}^{sm}(p,q)$ can be identified with the stack ${\bf S}^{sm}(p,q)$ of relative spectral data of Definition \ref{RelativeSpectraldef}. When $p=q+1$, we will make use of the following substack of ${\bf S}^{sm}(q+1,q)$.

\begin{definition}\label{def:pic_stack}
    We define the \emph{$\U(q+1,q)$-Picard stack} ${\bf P}_+^\sigma(q+1,q)$ over $B^{sm}_{q+1,q}$ as follows. 
    
    For every $\mathbb{C}$-scheme $X$ and point ${\bf b} \in B^{sm}_{q+1,q}(X)$, the groupoid ${\bf P}_+^\sigma(q+1,q)({\bf b})$ is the groupoid of $\mathbb{Z}/2$-equivariant line bundles $(L,\tilde{\sigma})$ on the relative spectral curve $S_{\bf b}$ such that:
    \begin{itemize}
        \item[$(*)$] for any fixed point $x \in S_{\bf b}$ of the involution $\sigma$, the induced map $\tilde{\sigma}_x:L_x \rightarrow L_x$ is the identity.
    \end{itemize}
\end{definition}

In fact, as a consequence of Theorem \ref{QSCameralthm} below, there is an identification of ${\bf P}^{\sigma}_+(q+1,q)$ with the stack of regular $\U(q,q)$-Higgs bundles over the locus $B^{sm}_{p,q}$. 

For each ${\bf b} \in B_{q+1,q}^{sm}$, there is a tensor structure on the groupoid ${\bf P}_+^\sigma(q+1,q)({\bf b})$ such that each object has an inverse, i.e. ${\bf P}_+^\sigma(q+1,q)({\bf b})$ is a \emph{Picard category}, and ${\bf P}_+^\sigma(q+1,q)$ is a \emph{Picard stack}. Under the canonical isomorphism $B_{p,q} \cong B_{q+1,q}$ of Remark \ref{SpectralCurvesrmk}, we view ${\bf P}^\sigma_+(q+1,q)$ as a stack over $B_{p,q}^{sm}$. 

\begin{proposition}\label{PicardActionprp}
    There is an action of ${\bf P}_+^\sigma(q+1,q)$ on ${\bf M}^{sm}(p,q)$ which preserves the substack ${\bf M}^{sm, reg}(p,q)$ of regular $\U(p,q)$-Higgs bundles over $B^{sm}_{p,q}$.
\end{proposition}

\begin{proof}
We identify ${\bf M}^{sm}(p,q)$ with ${\bf S}^{sm}(p,q)$ and define an action of ${\bf P}_+^\sigma(q+1,q)$ on ${\bf S}^{sm}(p,q)$ as follows. For any ${\bf b} \in B_{p,q}^{sm}(X)$ we can consider the relative spectral curves $S_{\bf b}^{p,q}$ (regarding ${\bf b}$ as a point of $B_{p,q}$) and $S_{\bf b}^{q+1,q}$ (regarding ${\bf b}$ as a point of $B_{q+1,q}$). We can identify $S_{\bf b}^{q+1,q}$ with the reduced subscheme of $S_{\bf b}^{p,q}$, and we denote the inclusion map by $i:S_{\bf b}^{q+1,q} \hookrightarrow S_{\bf b}^{p,q}$. For any objects $(L, \tilde{\sigma}_L)$ of ${\bf P}_+^\sigma(q+1,q)$ and $(M,\tilde{\sigma}_M)$ of ${\bf S}^{sm}(p,q)$ over the point ${\bf b}$, we assign the $\mathbb{Z}/2$-equivariant sheaf $(i_*L \otimes M,i_*\tilde{\sigma}_L \otimes \tilde{\sigma}_M)$ on $S_{\bf b}^{p,q}$; this assignment induces a morphism of stacks
$${\bf P}_+^\sigma(q+1,q) \times {\bf S}^{sm}(p,q) \rightarrow (\pi_1)_*{\bf Coh}^\sigma_{S_{\text{id}}/B^{sm}_{p,q} \times \Sigma}$$
using the notation of Section \ref{SpectralCurvessbn}.

     We first show that this morphism factors through ${\bf S}^{sm}(p,q)$; it suffices to check this on $\mathbb{C}$-points. Fix a $\mathbb{C}$-point ${\bf b} \in B_{p,q}^{sm}$, let $(L,\tilde{\sigma}_L)$ be a $\mathbb{Z}/2$-equivariant line bundle such that $\tilde{\sigma}_{L,x} = \text{id}_{L_x}$ for each $\sigma$-fixed point in $S_{\bf b}^{q+1,q}$, and let $(M,\tilde{\sigma}_M)$ be a rank 1 torsion-free $\mathbb{Z}/2$-equivariant sheaf on $S_{\bf b}^{p,q}$ such that $\tilde{\sigma}_M$ restricts to the identity on $M^{nil}$ (defined as in (\ref{Mnileqn})). 

    We observe by Propositions \ref{SpectralCorrespondenceprp} and \ref{SpectralDecompositionprp} that $M = i_*(i^*M)$, and by the projection formula $i_*L \otimes M = i_*(L \otimes i^*M)$ so that $i_*L \otimes M$ is affine-locally isomorphic to $M$ on $S_{\bf b}^{p,q}$. Since the properties of being torsion-free and of rank 1 are affine-local on $S_{\bf b}^{p,q}$, $i_*L \otimes M$ is rank 1 and torsion-free. Moreover, since $M^{nil}$ is supported on the non-reduced part $(S_{\bf b}^{p,q})^{nil}$ of the spectral curve (see Definition \ref{SpectralCurvedef} and Remark \ref{SpectralInvolutionrmk}) and $i_*\tilde{\sigma}_L$ acts as the identity over $(S_{\bf b}^{p,q})^{nil}$, $i_*\tilde{\sigma}_L \otimes \tilde{\sigma}_M$ restricts to the identity on $M^{nil}$. Hence, $(i_*L \otimes M,i_*\tilde{\sigma}_L \otimes \tilde{\sigma}_M)$ defines an object of ${\bf S}^{sm}(p,q)$ under the spectral correspondence.

    The morphism ${\bf P}_+^\sigma(q+1,q) \times {\bf S}^{sm}(p,q) \rightarrow {\bf S}^{sm}(p,q)$ is an action of the Picard stack: compatibility of the action with multiplication is clear, and the triviality of the identity follows from the equality $M = i_*(i^*M)$. The action also preserves regularity, since this is a property of $\U(p,q)$-Higgs bundles which is affine-local on $\Sigma$, and hence corresponds to a property of $\mathbb{Z}/2$-equivariant sheaves which is affine-local on $S_{\bf b}^{p,q}$. 
\end{proof}

We describe how to relate this to Theorem \ref{CentralExtensionthm}. Any regular $\U(p,q)$-Higgs bundle $(V \oplus W,\Phi)$ corresponds to a map $f_{(V \oplus W, \Phi)}:\Sigma \rightarrow [\mathfrak{m}_{p,q}^{reg} \otimes K/H_{p,q}]$, and the pullback of the  group stack $\mathcal I_{p,q}$ along $f_{(V \oplus W, \Phi)}$ defines a group scheme $\mathcal I_{(V \oplus W, \Phi)}$ on $\Sigma$. This can also be viewed as the group scheme of local automorphisms of $(V \oplus W, \Phi)$ on $\Sigma$. Meanwhile, for any ${\bf b} \in B^{sm}_{q+1,q}$, there is a group scheme $\mathcal J_{\bf b}$ on $\Sigma$ whose local sections can be identified with the local automorphisms for any object $(L,\tilde{\sigma}_L)$ of ${\bf P}^\sigma_+(q+1,q)({\bf b})$. The action of ${\bf P}^\sigma_+(q+1,q)$ on ${\bf M}^{sm}(p,q)$ induces a homomorphism of the group scheme $\mathcal J_{\bf b}$ to the centre of $\mathcal I_{(V \oplus W, \Phi)}$; this corresponds exactly to the inclusion $\mathcal I_{q+1,q} \hookrightarrow \mathcal I_{p,q}$ of Lemma \ref{UpqCentrelem}.

Conversely, the stack of regular $\U(q+1,q)$-Higgs bundles on $\Sigma$ with spectral curve $S^{q+1,q}_{\bf b}$ can be identified with the stack of $\mathcal J_{\bf b}$-torsors. For any regular $\U(p,q)$-Higgs bundle $(V \oplus W, \Phi)$, the central inclusion $\mathcal J_{\bf b} \hookrightarrow \mathcal I_{(V \oplus W, \Phi)}$ determines a way of twisting $(V \oplus W, \Phi)$ by $\mathcal J_{\bf b}$-torsors. This constructs an action of ${\bf P}^\sigma_+(q+1,q)$ on the regular locus of ${\bf M}^{sm}(p,q)$ (noting that the compatibility of the action with multiplication relies upon the centrality of the inclusion). The fact that this extends to an action on the full stack ${\bf M}^{sm}(p,q)$ follows from a generalisation of \cite[Proposition 3.2]{Ngo1} to this context.

We now consider the quotient ${\bf Q}_{p,q} ={\bf M}^{sm,reg}(p,q)/{\bf P}^\sigma_+(q+1,q)$, whose structure is related to the gerbe $\mathscr H_{p,q}$. In general, a quotient by a Picard stack is a 2-category, but in this case ${\bf Q}_{p,q}$ is equivalent to a 1-category since the homomorphisms $\mathcal J_{\bf b} \rightarrow \mathcal I_{(V \oplus W, \Phi)}$ are injective (see \cite[Lemme 4.7]{Ngo1}). Moreover, by the discussion above, ${\bf Q}_{p,q}$ can be identified with the image of the map ${\bf M}^{sm}(p,q) \rightarrow \mathrm{Sec}_\Sigma(\Sigma, \mathscr H_{p,q})$ induced by the morphism of Theorem \ref{CentralExtensionthm}. 

In fact, ${\bf Q}_{p,q}$ has the following simple description as a relative stack of parabolic projective bundles. We denote by $h_{{\bf{Q}}_{p,q}}:{\bf Q}_{p,q} \rightarrow B_{p,q}^{sm}$ the morphism induced by the Hitchin map. Fix a $\mathbb{C}$-point ${\bf b} = (b_1, ..., b_q) \in B_{p,q}^{sm}$, and let $D_{\bf b} \subset \Sigma$ be the finite set of distinct zeroes of $b_q$ as in Lemma \ref{ExtBundleSplitlem}. In the terminology of \cite[Section 8]{LS}, we let ${\bf Q}(D_{\bf b}, r)$ be the stack of quasi-parabolic $\PGL(r,\mathbb{C})$-bundles with marked points at $D_{\bf b}$ and parabolic subgroup $P \leq \PGL(r, \mathbb{C})$ chosen with Levi factor $\mathrm{P}(\mathbb{C}^* \times \GL(r-1,\mathbb{C}))$; the $\mathbb{C}$-points of ${\bf Q}(D_{\bf b}, r)$ are pairs $(Q,(l_x)_{x \in D_{\bf b}})$ where $Q$ is a $\mathbb{P}^{r-1}$-bundle on $\Sigma$ and, for each $x \in D_{\bf b}$, $l_x$ is a point in $Q_x$. 

\begin{proposition}\label{PicardQuotientprp}
    The stack-theoretic fibre $h_{{\bf Q}_{p,q}}^{-1}({\bf b})$ can be identified with ${\bf Q}(D_{\bf b}, r)$.
\end{proposition}

\begin{proof}
    This follows from the description of the action in Proposition \ref{PicardActionprp} and the characterisation of ${\bf M}^{sm,reg}(p,q)$ given in Proposition \ref{RegSpecCorrprp}; this uses in particular the characterisation of the sheaves $\mathcal F_{[z]}$ appearing in Proposition \ref{RegSpecCorrprp} as spaces of sections of torsion sheaves $T_z$, where $T_z$ is supported on some $z \in D_{\bf b}$ and has non-zero fibre which can be identified with the kernel $N$ of the Higgs field after twisting by a line bundle.
\end{proof}

\begin{remark}\label{PicardQuotientrmk}
    We can explicitly describe the map ${\bf M}^{sm, reg}(p,q) \rightarrow {\bf Q}_{p,q}$ on $\mathbb{C}$-points using Proposition \ref{TorsionExtprp}: a regular $\U(p,q)$-Higgs bundle $(V\oplus W, \Phi)$ with spectral curve $S_{\bf b}^{p,q}$ for ${\bf b} \in B^{sm}_{p,q}$ is sent to the $\mathbb{C}$-point
    $$(\mathbb{P}(\text{Ker}(\Phi)), ((\text{Im}(\Phi_x)\otimes K^{-1}_x) \cap \text{Ker}(\Phi_x))_{x \in D_{\bf b}})$$
    of ${\bf Q}_{p,q}$ over ${\bf b} \in B^{sm}_{p,q}$; this is well-defined by regularity of $\Phi_x$ for all $x \in \Sigma$.
\end{remark}

All of the constructions above can be modified to the case of $\SU(p,q)$-Higgs bundles. In that case, the role of the group $H_{p,q}$ is replaced by the group $H^0_{p,q} = S(\GL(p,\mathbb{C}) \times \GL(q,\mathbb{C}))$, i.e. the group of block diagonal matrices
\begin{equation}
    \begin{pmatrix}
        A & B \\
        C & D
    \end{pmatrix}
\end{equation}
with $\det(A) = \det(D)^{-1}$. The isotropy action for $\SU(p,q)$ is the action of $H_{p,q}^0$ on $\m_{p,q}^{reg}$. Thus, we can write
\begin{equation}\label{SUpqMapStackeqn}
    {\bf M}_0(p,q) = \mathrm{Sec}(\Sigma,[\mathfrak{m}_{p,q} \otimes K/H^0_{p,q}])
\end{equation}
and
\begin{equation}\label{SUpqregMapStackeqn}
    {\bf M}_0^{reg}(p,q) = \mathrm{Sec}(\Sigma,[\mathfrak{m}^{reg}_{p,q} \otimes K/H^0_{p,q}]),
\end{equation}
where ${\bf M}^{reg}_0(p,q)$ is the stack of regular $\SU(p,q)$-Higgs bundles. 

The action of $H_{p,q}^0$ on $\m_{p,q}$ has the same orbits as the action of $H_{p,q}$, and the centraliser $C_{H_{p,q}}(x)$ for any $x \in \m_{p,q}$ can be written as
\begin{equation}
    C_{H_{p,q}}(x) = Z(\GL(p+q;\C).C_{H^0_{p,q}}(x) = \C^*.C_{H^0_{p,q}}(x).
\end{equation}
Thus, by the same argument as in Proposition \ref{Upqgerbeprp}, the stack $[\mathfrak{m}_{p,q} \otimes K/H^0_{p,q}]$ is a trivial gerbe over $\mathfrak{c}_{p,q;K}$. Denoting the $H_{p,q}^0$-centraliser scheme on $\m_{p,q}^{reg}$ as $\mathcal I^0_{p,q}$, a structure group of this gerbe is given by $\boldsymbol{\kappa}_{p,q}^*\mathcal I^0_{p,q}$ for any local HKR section. If $p=q+1$, this can be identified with a canonical abelian group scheme $\mathcal J_{q+1,q}^0$ on $\mathfrak{c}_{p,q;K}$. 

The monomorphism $\iota:\mathcal J_{q+1,q} \rightarrow \boldsymbol{\kappa}_{p,q}^*\mathcal I_{p,q}$ restricts to a monomorphism $\iota:\mathcal J^0_{q+1,q} \rightarrow \boldsymbol{\kappa}_{p,q}^*\mathcal I^0_{p,q}$, determining a normal subgroupoid $\mathscr Z_{q+1,q}^0$ of $[\m_{p,q}^{reg}\otimes K/H^0_{p,q}]$. The version of Theorem \ref{CentralExtensionthm} for $\SU(p,q)$ is the following. 

\begin{proposition}\label{CentralExtensionSUpqprp}
    The diagram
    \begin{equation}\label{CentralExtensionSUpqeqn}
        \begin{tikzcd}
        \mathscr Z^0_{q+1,q}  \arrow[r] & {[\mathfrak{m}^{reg}_{p,q} \otimes K/H^0_{p,q}]} \arrow[r] & \mathscr H_{p,q}
        \end{tikzcd}
    \end{equation}
    is a central extension of gerbes, where the map $[\mathfrak{m}_{p,q}^{reg} \otimes K/H_{p,q}^0] \rightarrow \mathscr H_{p,q}$ is induced by the map $[\mathfrak{m}_{p,q}^{reg} \otimes K/H_{p,q}] \rightarrow \mathscr H_{p,q}$ in diagram (\ref{CentralExtensioneqn}).
\end{proposition}

\begin{proof}\label{SOpqex}
    This follows from Theorem \ref{CentralExtensionthm}, noting that for any object $Y$ of $\mathscr G^0 =[\mathfrak{m}^{reg}_{p,q} \otimes K/H^0_{p,q}]$, which can also be viewed as an object of $\mathscr G = [\mathfrak{m}^{reg}_{p,q} \otimes K/H_{p,q}]$, there is a canonical identification
    \begin{equation}
        \mathcal Aut_{\mathscr G^0}(Y)/\mathcal Aut_{\mathscr Z_{q+1,q}^0}(Y) = \mathcal Aut_{\mathscr G}(Y)/\mathcal Aut_{\mathscr Z_{q+1,q}}(Y).
    \end{equation}
\end{proof}

\begin{remark}
    This also has an interpretation in terms of the Picard stack action. The fibre of the norm map $\text{Nm}:{\bf P}_+^\sigma(q+1,q) \rightarrow {\bf Pic}(\Sigma)$ over the trivial line bundle defines a Picard substack ${\bf P}^\sigma_{0,+}(q+1,q)$ of ${\bf P}_+^\sigma(q+1,q)$, and the action of ${\bf P}_{0,+}^\sigma(q+1,q)$ on ${\bf M}^{sm}(p,q)$ restricts to actions on ${\bf M}^{sm}_0(p,q)$ and ${\bf M}^{sm, reg}_0(p,q)$ (the fibres of ${\bf M}_0(p,q)$ and ${\bf M}_0^{sm,reg}(p,q)$ respectively over $B^{sm}_{p,q}$). The quotient ${\bf M}_0^{sm,reg}(p,q)/{\bf P}_{0,+}^\sigma(q+1,q)$ is still identified with ${\bf Q}_{p,q}$. 

The key difference for the $\SU(p,q)$ case is that ${\bf P}_{0,+}^\sigma(q+1,q)$ is not directly identified with ${\bf M}^{reg,sm}_0(q+1,q)$ under Proposition \ref{RelativeSpectralprp} (see Remark \ref{SUpqSpectralDatarmk}); nonetheless, ${\bf M}^{reg,sm}_0(q+1,q)$ is a trivial torsor for the action of ${\bf P}_{0,+}^\sigma(q+1,q)$.
\end{remark}
 
The techniques of this section could also be applied to describing the structure of $G_\R$-Hitchin fibrations for other groups $G_\R$. The pattern above suggests that the central part of the gerbe may be governed by a ``maximal quasi-split'' subgroup $G_\R^{\max qs}$ inside $G_\R$. However, the following example shows that the analogy of Lemma \ref{UpqCentrelem} may fail in general, thus obstructing a direct generalisation of the statements of this section to arbitrary groups.

\begin{example}
    Let $G_\R = \SO(p,q)$ for $p>q+2$, the special orthogonal group with signature $(p,q)$. Then $G_\R^{\max qs}$ certainly contains a copy of $\SO(q+2,q)$. For the corresponding isotropy representations, the centralisers of elements in $\m_{\SO(p,q)}$ generically have finite centre, while the centralisers of elements of $\m_{SO(q+2,q)}$ are always infinite.
\end{example}

\subsection{Cameral data: the quasi-split cases}\label{sec:cam_quasi_split}

When the real form is quasi-split, the regular part of the Hitchin fibration can be described in terms of \emph{cameral data}, introduced by Donagi--Gaitsgory for Higgs bundles for complex reductive groups \cite{DG} (see also \cite{Scognamillo}, \cite{Donagi}) and by Garc\'ia-Prada and the second author for quasi-split real groups \cite{GPPN}. In this section we make this description explicit for $\U(p,q)$, in the conventions of the previous sections, and compare it with the spectral description of Sections \ref{SpectralCurvessbn}--\ref{Regularsbn}. We continue to assume $p \geq q$.

\begin{definition}\label{QuasiSplitdef}
    A real form $G_\R$ of a complex reductive group $G$ is \emph{quasi-split} if it contains a subgroup $B_\R$ whose complexification is a Borel subgroup of $G$. Equivalently, if $\mathfrak{a} \subseteq \mathfrak{m}$ is a maximal abelian subspace, the centraliser $\mathfrak{z}_\mathfrak{h}(\mathfrak{a})$ is abelian, i.e. $\mathfrak{a}\oplus\mathfrak{z}_\mathfrak{h}(\mathfrak{a})$ is a Cartan subalgebra of $\mathfrak{g}$.
\end{definition}

Throughout this section we realise $\U(p,q)$ through the involution
\begin{equation}\label{eq theta 2}
    \theta_{p,q} = \Ad\begin{pmatrix}
        I_p & 0\\
        0 & -I_q
    \end{pmatrix}
\end{equation}
of $\gl(n,\C)$, as in (\ref{isotropyinveqn}); so $H_{p,q} = \GL(p,\C)\times\GL(q,\C)$, $\mathfrak{m}_{p,q}$ consists of the matrices (\ref{isotropyrepeqn}), and we use the maximal abelian subspace $\mathfrak{a}_{p,q}\subseteq\mathfrak{m}_{p,q}$ of (\ref{MaxlToralSubalgeqn}). We write $\theta = \theta_{p,q}$ when no confusion is possible.

For $\U(p,q)$ we have $\mathfrak{z}_{\mathfrak{h}_{p,q}}(\mathfrak{a}_{p,q}) \cong \C^q\oplus\gl(r,\C)$ (see the proof of Lemma \ref{CameralSetuplem} below), so $\U(p,q)$ is quasi-split if and only if $r\leq 1$, i.e. $p \in \{q,q+1\}$. In these cases every regular element of $\mathfrak{m}_{p,q}$ is regular in $\gl(n,\C)$ (Remark \ref{RegularEvalsrmk}), so that its centraliser in $H_{p,q}$ is abelian; in particular, the automorphism group of a regular $\U(p,q)$-Higgs bundle is abelian. For $r>1$ this fails: the centraliser in $H_{p,q}$ of a generic element of $\mathfrak{a}_{p,q}$ contains a copy of $\GL(r,\C)$, acting on the kernel $\langle v_{q+1},\dots,v_p\rangle$ (in the notation below). When $p=q$, $\U(q,q)$ is moreover a \emph{regular} real form in the sense of \cite{Peon-Nieto1}, i.e. $\mathfrak{c}_{q,q}$ parametrises regular orbits of $\gl(2q,\C)$.

We use the same notation as Section \ref{SpectralCurvessbn}, in particular denoting the curves $S_{\bf b}$, $S_{\bf b}^{sm}$ and $C_{\bf b}$ defined by (\ref{Spectraleqn}), (\ref{UqqSpectraleqn}) and (\ref{IntSpectraleqn}) respectively via the polynomial $P_{\bf b}$ defined in (\ref{Spectralpolyeqn}). We will also denote by $P_{\bf b}$ the corresponding polynomial for a point ${\bf b}\in\mathfrak{c}_{p,q}$.

Consider the dense open subset of $B^{sm}_{p,q}$ of smooth spectral curves. As in Lemma \ref{ExtBundleSplitlem}, $D_{\bf b}\subseteq\Sigma$ denotes the set of the $4q(g-1)$ zeros of $b_q$; for $z \in D_{\bf b}$ we write $x_z := (z,0)\in S^{sm}_{\bf b}\subseteq\mathrm{Tot}(K)$ and $c_z := \rho(x_z) = (z,0) \in C_{\bf b}\subseteq\mathrm{Tot}(K^2)$.

\begin{lemma}\label{QSSmoothlem}
    Let ${\bf b} \in B_{p,q}$ have $4q(g-1)$ distinct zeroes and suppose that $C_{\bf b}$ is smooth.
    \begin{itemize}
        \item[(i)] The curves $S^{sm}_{\bf b}$ and $C_{\bf b}$ are smooth and irreducible (and conversely, if $S^{sm}_{\bf b}$ is smooth then so is $C_{\bf b}$). The quotient map $\rho:S^{sm}_{\bf b}\rightarrow C_{\bf b}$, $\lambda\mapsto\lambda^2$, is a double cover branched exactly at the points $c_z$, $z\in D_{\bf b}$, and $\rho^{-1}(c_z) = \{x_z\}$; the points $x_z$ are the fixed points of $\sigma$ on $S^{sm}_{\bf b}$.
        \item[(ii)] $C_{\bf b}$ meets the zero section $\Sigma\subseteq\mathrm{Tot}(K^2)$ transversally, exactly at the points $c_z$; so the curve $C_{\bf b}\cup\Sigma\subseteq\mathrm{Tot}(K^2)$ defined by $\eta P_{\bf b}(\eta) = 0$ is nodal, with nodes $c_z$. Similarly, $S^{sm}_{\bf b}$ meets the zero section of $\mathrm{Tot}(K)$ transversally, exactly at the points $x_z$; so if $p = q+1$, the spectral curve $S_{\bf b} = S^{sm}_{\bf b}\cup\Sigma$ is nodal, with nodes $x_z$.
    \end{itemize}
\end{lemma}

\begin{proof}
    The squaring map $s:\mathrm{Tot}(K)\rightarrow\mathrm{Tot}(K^2)$ is \'etale away from the zero section, and $S^{sm}_{\bf b} = s^{-1}(C_{\bf b})$; so away from $\lambda = 0$, $S^{sm}_{\bf b}$ is smooth if and only if $C_{\bf b}$ is. At a point with $\lambda = 0$ (resp. $\eta = 0$) we have $b_q(z) = P_{\bf b}(0) = 0$, and the local equation $P_{\bf b}(\lambda^2) = b_q+\lambda^2(\dots)$ (resp. $P_{\bf b}(\eta) = b_q+\eta(\dots)$) has non-zero differential, since $b_q$ has a simple zero at $z$. This proves the smoothness statements, and also that the intersections with the zero sections are transverse; they are defined by $b_q = 0$, i.e. they consist of the points $x_z$ (resp. $c_z$). The restriction of $s$ to $S^{sm}_{\bf b}$ is the quotient by $\sigma:\lambda\mapsto-\lambda$, whose fixed points are the points with $\lambda = 0$. Since $\pi_*\mathcal O_{S^{sm}_{\bf b}}\cong\bigoplus_{i=0}^{2q-1}K^{-i}$ and $(\pi_C)_*\mathcal O_{C_{\bf b}}\cong\bigoplus_{i=0}^{q-1}K^{-2i}$, both curves have $h^0(\mathcal O) = 1$, so they are connected; being smooth, they are irreducible. Finally, if $p = q+1$ then (\ref{Spectraleqn}) is the product of the equations $\lambda = 0$ and $P_{\bf b}(\lambda^2) = 0$, which gives the last statement.
\end{proof}

For $p = q+1$ we can now describe the Picard stack ${\bf P}^\sigma_+(q+1,q)$ of Definition \ref{def:pic_stack} explicitly.

\begin{lemma}\label{QSPiclem}
    Let ${\bf b}\in B_{q+1,q}(\C)$ be such that $C_{\bf b}$ is smooth. The groupoid ${\bf P}^\sigma_+(q+1,q)({\bf b})$ is equivalent to the groupoid of line bundles on the nodal curve $C_{\bf b}\cup\Sigma$, i.e. of triples $(L_C,L_\Sigma,(\varphi_z)_{z\in D_{\bf b}})$, where $L_C$ and $L_\Sigma$ are line bundles on $C_{\bf b}$ and $\Sigma$, and $\varphi_z:(L_C)_{c_z}\rightarrow(L_\Sigma)_z$ are isomorphisms. In particular, its set of isomorphism classes is an extension of $\mathrm{Pic}(C_{\bf b})\times\mathrm{Pic}(\Sigma)$ by $(\C^*)^{D_{\bf b}}/\C^*$, where $\C^*$ is embedded diagonally.
\end{lemma}

\begin{proof}
    By Lemma \ref{QSSmoothlem}(ii), $S_{\bf b}$ is obtained by gluing $S^{sm}_{\bf b}$ and $\Sigma$ transversally at the points $x_z$, so a line bundle $L$ on $S_{\bf b}$ is the same as line bundles $\overline{L} = L|_{S^{sm}_{\bf b}}$ and $L_\Sigma = L|_\Sigma$ together with isomorphisms $\overline{L}_{x_z}\cong(L_\Sigma)_z$. The fixed point locus of $\sigma$ on $S_{\bf b}$ is $\Sigma$, which contains the points $x_z$; so a lift $\tilde{\sigma}$ satisfying $(*)$ is the identity on $L_\Sigma$, and is determined by a $\mathbb{Z}/2$-equivariant structure on $\overline{L}$ acting by $+1$ on the fibres $\overline{L}_{x_z}$. By Kempf's descent lemma \cite[Th\'eor\`eme 2.3]{DNPicard}, the functor $L_C\mapsto\rho^*L_C$ is an equivalence between line bundles on $C_{\bf b}$ and such equivariant line bundles on $S^{sm}_{\bf b}$, and $(\rho^*L_C)_{x_z} = (L_C)_{c_z}$. The automorphisms $\C^*\times\C^*$ of $(L_C,L_\Sigma)$ act on the gluing data $(\varphi_z)\in(\C^*)^{D_{\bf b}}$ through the quotient by the diagonal, which gives the last statement.
\end{proof}

In order to describe cameral data we need a $\theta$-stable Cartan subalgebra of $\gl(n,\C)$ containing $\mathfrak{a}_{p,q}$. Let $v_1,\dots,v_p$ and $w_1,\dots,w_q$ be the standard bases of $\C^p$ and $\C^q$, so that the element of $\mathfrak{a}_{p,q}$ in (\ref{MaxlToralSubalgeqn}) with $D_q = \mathrm{diag}(d_1,\dots,d_q)$ sends $v_i \mapsto d_iw_i$ and $w_i \mapsto d_iv_i$ for $i \leq q$, and $v_{q+1},\dots,v_p\mapsto 0$. For $1 \leq i \leq q$ let $u_i^\pm = v_i\pm w_i$, and if $r=1$ let $u_0 = v_{q+1}$.

\begin{lemma}\label{CameralSetuplem}
    Let $p \in \{q,q+1\}$, and let $\mathfrak{d}\subseteq\gl(n,\C)$ be the Cartan subalgebra of endomorphisms which are diagonal in the basis $(u_i^\pm, u_0)$, with corresponding maximal torus $D\leq\GL(n,\C)$. Identify $\mathfrak{d}\cong\C^n$ via the eigenvalues $(\lambda_1^+,\lambda_1^-,\dots,\lambda_q^+,\lambda_q^-,\lambda_0)$ on $(u_1^+,u_1^-,\dots,u_q^+,u_q^-,u_0)$ (omitting $\lambda_0$ if $r=0$), and the Weyl group $W$ of $(\GL(n,\C),D)$ with the symmetric group $S_n$.
    \begin{itemize}
        \item[(i)] $\mathfrak{d}$ is $\theta$-stable, $\mathfrak{d} = \mathfrak{a}_{p,q}\oplus\mathfrak{t}$ with $\mathfrak{t} = \mathfrak{d}\cap\mathfrak{h}_{p,q} = \mathfrak{z}_{\mathfrak{h}_{p,q}}(\mathfrak{a}_{p,q})$, and $T_\theta := D\cap H_{p,q} = C_{H_{p,q}}(\mathfrak{a}_{p,q}) \cong (\C^*)^{q+r}$, with coordinates $t_i$ (the eigenvalue on $u_i^\pm$) and $t_0$ (the eigenvalue on $u_0$).
        \item[(ii)] $\theta|_\mathfrak{d}$ is the permutation $w_0 := \prod_{i=1}^q(\lambda_i^+\ \lambda_i^-) \in W$, and $\mathfrak{a}_{p,q} = \{y \in \mathfrak{d}\,|\,w_0(y) = -y\}$, with $d_i = \lambda_i^+ = -\lambda_i^-$ and $\lambda_0=0$.
        \item[(iii)] The centraliser $Z_W(w_0) \cong (\mathbb{Z}/2)^q\rtimes S_q$ preserves $\mathfrak{a}_{p,q}$, and restriction to $\mathfrak{a}_{p,q}$ gives an isomorphism $Z_W(w_0) \cong W_{p,q}$. The induced action of $W_{p,q}$ on $T_\theta$ permutes $t_1,\dots,t_q$ (through $W_{p,q}\rightarrow S_q$) and fixes $t_0$.
        \item[(iv)] The inclusion $\mathfrak{a}_{p,q}\subseteq\mathfrak{d}$ induces a closed embedding $\mathfrak{c}_{p,q} = \mathfrak{a}_{p,q}/W_{p,q} \rightarrow \mathfrak{c}_n := \mathfrak{d}/W$, which in terms of characteristic polynomials sends ${\bf b}$ to $t^rP_{\bf b}(t^2)$.
    \end{itemize}
\end{lemma}

\begin{proof}
    The involution $\theta$ of (\ref{eq theta 2}) fixes $v_i$ and $u_0$ and negates $w_i$, so it exchanges $u_i^+$ and $u_i^-$; this gives (ii) and the $\theta$-stability of $\mathfrak{d}$. An element of $\mathfrak{d}$ is fixed by $\theta$ if and only if $\lambda_i^+=\lambda_i^-$ for all $i$, i.e. if it acts by a scalar $t_i$ on $\langle v_i,w_i\rangle$ and by $t_0$ on $u_0$; these are exactly the elements of $\mathfrak{h}_{p,q}$ commuting with $\mathfrak{a}_{p,q}$, since a generic element of $\mathfrak{a}_{p,q}$ acts on $\langle v_i,w_i\rangle$ with distinct eigenvalues $\pm d_i$ and by $0$ on $\langle v_{q+1},\dots,v_p\rangle$ (for general $r$ this computation gives $\mathfrak{z}_{\mathfrak{h}_{p,q}}(\mathfrak{a}_{p,q})\cong\C^q\oplus\gl(r,\C)$). This proves (i). For (iii), $Z_W(w_0)$ is the group of permutations preserving the partition of the coordinates into the pairs $\{\lambda_i^+,\lambda_i^-\}$ (and fixing $\lambda_0$); it acts on $\mathfrak{a}_{p,q}$ by signed permutations of the $d_i$, faithfully, and every signed permutation arises. The transposition $(\lambda_i^+\ \lambda_i^-)$ fixes $t_i$, which gives the action on $T_\theta$. Statement (iv) follows from the fact that the characteristic polynomial of an element of $\mathfrak{a}_{p,q}$ is $t^r\prod_i(t^2-d_i^2)$, and that the image (the polynomials of the form $t^rP(t^2)$) is a linear subspace of $\mathfrak{c}_n\cong\C^n$ mapped onto isomorphically.
\end{proof}

We compare the Chevalley map (\ref{eq:real_Chevalley}) with the usual one in the complex setup,
\begin{equation}\label{eq:complex_Chevalley}
\chi_{n}:\gl(n,\C)\longrightarrow \mathfrak{c}_n = \mathfrak{d}/W.
\end{equation}
Let $\mathfrak{c}_{n;K} := \mathfrak{c}_n\times^{\mathbb{G}_m}K \cong \bigoplus_{i=1}^n K^i$ and $B_n = H^0(\Sigma,\mathfrak{c}_{n;K})$. The Hitchin map $h_n:{\bf H}(n)\rightarrow B_n$ is induced from (\ref{eq:complex_Chevalley}) by equivariance under the $\mathbb{G}_m$- and $\GL(n,\C)$-actions, and by Remark \ref{UpqHitchinStackrmk} and Lemma \ref{CameralSetuplem}(iv) the forgetful map ${\bf M}(p,q)\rightarrow{\bf H}(n)$ fits into a commutative diagram
\begin{equation}\label{eq cartesian higgs}
\xymatrix{
{\bf M}(p,q)\ar[r]\ar[d]_{h_{p,q}}&{\bf H}(n)\ar[d]^{h_n}\\
B_{p,q}\ar[r]&B_{n},
}
\end{equation}
where the bottom map is the closed embedding sending ${\bf b}$ to the coefficients of $t^rP_{\bf b}(t^2)$.

\begin{definition}\label{defi cam covers}
Let ${\bf b}\in B_{p,q}$, regarded also as a point of $B_n$.
\begin{itemize}
    \item[(i)] The \emph{(complex) cameral cover} of ${\bf b}$ is $\specc := \Sigma\times_{\mathfrak{c}_{n;K}}(\mathfrak{d}\otimes K)$, i.e.
    \begin{equation}\label{eq cam cover}
    \specc=\left\{(z;\lambda)\in \mathrm{Tot}(K^{\oplus n})\ \Big|\ (t-\lambda_0)^r\prod_{i=1}^q(t-\lambda^+_i)(t-\lambda_i^-)= t^rP_{\bf b}(t^2)\right\},
    \end{equation}
    where $\lambda = (\lambda_1^+,\lambda_1^-,\dots,\lambda_q^+,\lambda_q^-,\lambda_0)$, with its action of $W$; this is the usual cameral cover of the $\GL(n,\C)$-spectral curve $S_{\bf b}$ \cite{DG, Donagi}. (If $r=0$ there is no coordinate $\lambda_0$, and the factor $(t-\lambda_0)^r$ is omitted.)
    \item[(ii)] The \emph{real cameral cover} of ${\bf b}$ is $\specr := \Sigma\times_{\mathfrak{c}_{p,q;K}}(\mathfrak{a}_{p,q}\otimes K)$, i.e.
    \begin{equation}\label{eq real cam}
    \specr=\left\{(z;d_1,\dots,d_q)\in \mathrm{Tot}(K^{\oplus q})\ \Big|\ \prod_{i=1}^q(\eta-d_i^2) = P_{\bf b}(\eta)\right\},
    \end{equation}
    with its action of $W_{p,q}$.
\end{itemize}
\end{definition}

Let $W^{(1)}\leq W^{(1)}_+\leq W_{p,q}$ be the stabilisers of the functions $d_1$ and $d_1^2$ on $\mathfrak{a}_{p,q}$, so that $W^{(1)}\cong(\mathbb{Z}/2)^{q-1}\rtimes S_{q-1}$ and $W^{(1)}_+ = W^{(1)}\times\langle\epsilon_1\rangle$, where $\epsilon_1$ is the sign change of $d_1$. Similarly let $S_{n-1}\leq W$ be the stabiliser of the coordinate $\lambda_1^+$.

\begin{lemma}\label{CameralStructurelem}
    Let $p\in\{q,q+1\}$ and let ${\bf b}\in B^{sm}_{p,q}$.
    \begin{itemize}
        \item[(i)] $\specr\rightarrow\Sigma$ is finite and flat of degree $|W_{p,q}| = 2^qq!$, and the inclusion $\mathfrak{a}_{p,q}\subseteq\mathfrak{d}$ identifies $\specr$ with the fixed-point subscheme of the involution $-w_0$ of $\specc$.
        \item[(ii)] $\specc$ and $\specr$ are reduced, and $\specc$ is the union of the $n!/(2^qq!)$ translates $w(\specr)$, $w \in W/Z_W(w_0)$.
        \item[(iii)] The maps $(d_i)\mapsto d_1$ and $(d_i)\mapsto d_1^2$ induce isomorphisms
        \begin{equation*}
            \specr/W^{(1)}\cong S^{sm}_{\bf b},\qquad \specr/W^{(1)}_+\cong C_{\bf b},
        \end{equation*}
        under which the quotient map $\rho:S^{sm}_{\bf b}\rightarrow C_{\bf b}$ is the quotient by $\epsilon_1$, and the involution $\sigma$ is induced by $\epsilon_1$, or equivalently by the central element $-1\in W_{p,q}$. Similarly $\specc/S_{n-1}\cong S_{\bf b}$, compatibly with the inclusion $\specr\subseteq\specc$.
    \end{itemize}
\end{lemma}

\begin{proof}
For (i), $\mathfrak{a}_{p,q}\rightarrow\mathfrak{c}_{p,q}$ is finite and flat of degree $|W_{p,q}|$, since $W_{p,q}$ is a reflection group, and so is its base change $\specr\rightarrow\Sigma$. The fixed-point subscheme of $-w_0$ in $\mathfrak{d}\otimes K$ is $\mathfrak{a}_{p,q}\otimes K$ by Lemma \ref{CameralSetuplem}(ii), and on $\mathfrak{a}_{p,q}$ the equation of (\ref{eq cam cover}) becomes $t^r\prod_i(t^2-d_i^2) = t^rP_{\bf b}(t^2)$, which is equivalent to the equation of (\ref{eq real cam}).

For (ii), $\specc$ and $\specr$ are finite and flat over $\Sigma$, hence Cohen--Macaulay of pure dimension one, so it suffices to show that they are generically reduced. For a generic point $z\in\Sigma$, $b_q(z)\neq 0$ and $P_{\bf b}(\eta)$ has distinct roots at $z$ (as $C_{\bf b}$ is smooth, hence reduced); so the numbers $\pm d_i$ and $0$ are pairwise distinct, $W$ and $W_{p,q}$ act simply transitively on the fibres over $z$, and these fibres are reduced. Every point of $\specc$ has coordinates which are a permutation of $(d_1,-d_1,\dots,d_q,-d_q,0)$ for some point $(z;d_i)$ of $\specr$, so it lies in some translate $w(\specr)$; and $w(\specr)$ only depends on the coset $wZ_W(w_0)$, since $Z_W(w_0)$ preserves $\mathfrak{a}_{p,q}$. As $\specc$ is reduced, it is the scheme-theoretic union of these translates.

For (iii), the ring of $W^{(1)}$-invariant functions on $\mathfrak{a}_{p,q}$ is the polynomial ring in $d_1$ and $f_k = e_k(d_2^2,\dots,d_q^2)$, $1\leq k\leq q-1$, and the map to $\{({\bf c},\lambda)\in\mathfrak{c}_{p,q}\times\C\,|\,P_{\bf c}(\lambda^2)=0\}$ given by $({\bf c}(d),d_1)$ is an isomorphism: indeed $c_k = (-1)^k(f_k+d_1^2f_{k-1})$ (with $f_0=1$, $f_q = 0$), which can be solved recursively for the $f_k$, and the hypersurface is the graph of $c_q = -(\lambda^{2q}+c_1\lambda^{2q-2}+\dots+c_{q-1}\lambda^2)$. The same argument with $\eta = d_1^2$ in place of $d_1$ applies to $W^{(1)}_+$. These isomorphisms are $\mathbb{G}_m$-equivariant, and taking invariants of a finite group commutes with base change in characteristic $0$; base-changing along ${\bf b}:\Sigma\rightarrow\mathfrak{c}_{p,q;K}$ gives the two isomorphisms. The statements about $\rho$ and $\sigma$ follow since $W^{(1)}_+/W^{(1)} = \langle\epsilon_1\rangle$, $\epsilon_1$ acts by $d_1\mapsto -d_1$, and $-1 = \epsilon_1\cdot w'$ with $w' \in W^{(1)}$. The complex statement is the analogous classical fact for $S_{n-1}$ (see \cite[Section 4]{Donagi}).
\end{proof}

\begin{remark}\label{CameralSingrmk}
    In general $\specc$ is singular, even for generic ${\bf b}$: distinct translates $w(\specr)$ meet, for instance over $D_{\bf b}$ when $r=1$ (where $d_1 = 0 = \lambda_0$), and over the branch points of $C_{\bf b} \rightarrow \Sigma$ when $q\geq 2$ (where $d_i^2=d_j^2$ for some $i\neq j$). For this reason it is more convenient to work with the real cameral cover $\specr$, or directly with the spectral curves. For $\U(1,1)$, $W = Z_W(w_0)$ and $\specc = \specr\cong S_{\bf b}$.
\end{remark}

We next describe the sheaf of local automorphisms of regular $\U(p,q)$-Higgs bundles in the quasi-split cases. In the following statement, $S_{\bf b}/\sigma$ denotes the curve $\{\eta^rP_{\bf b}(\eta) = 0\}\subseteq\mathrm{Tot}(K^2)$, i.e. $C_{\bf b}$ if $p=q$ and the nodal curve $C_{\bf b}\cup\Sigma$ of Lemma \ref{QSSmoothlem}(ii) if $p = q+1$; this is justified by the proof of Proposition \ref{JthetaSpectralprp} below. We denote by $\mathcal J^\theta_{\bf b}$ the sheaf of abelian groups on $\Sigma$ given by
\begin{equation}\label{Jthetaeqn}
    \mathcal J^\theta_{\bf b} := (\pi_*\mathcal O^\times_{S_{\bf b}})^\sigma = \mathrm{Res}_{(S_{\bf b}/\sigma)/\Sigma}\mathbb{G}_m,
\end{equation}
i.e. $\mathcal J^\theta_{\bf b}(U)$ is the group of units on the preimage of $U$ in $S_{\bf b}/\sigma$. For $p=q+1$, $\mathcal J^\theta_{\bf b}$ is the group scheme $\mathcal J_{\bf b}$ of Section \ref{CGerbeExtsbn}, i.e. the pullback along ${\bf b}$ of the group scheme $\mathcal J_{q+1,q}$ of Remark \ref{Upqgerbermk}: by Proposition \ref{JthetaSpectralprp}(ii) below, both are the sheaf of local automorphisms of any regular $\U(q+1,q)$-Higgs bundle with Hitchin image ${\bf b}$.

\begin{proposition}\label{JthetaSpectralprp}
    Let $p\in\{q,q+1\}$, let ${\bf b}\in B^{sm}_{p,q}$, and let $(V\oplus W,\Phi)$ be a $\U(p,q)$-Higgs bundle with Hitchin image ${\bf b}$, corresponding to $(M,\tilde{\sigma})$ under Proposition \ref{SpectralCorrespondenceprp}.
    \begin{itemize}
        \item[(i)] $(V\oplus W,\Phi)$ is regular if and only if $M$ is a line bundle on $S_{\bf b}$. If $p=q$, this is always the case.
        \item[(ii)] If $(V\oplus W,\Phi)$ is regular, its sheaf of local automorphisms is canonically isomorphic to $\mathcal J^\theta_{\bf b}$, a local section $g$ (a $\sigma$-invariant function on $S_{\bf b}$) acting by $g(\Phi)$.
        \item[(iii)] $\mathcal J^\theta_{\bf b}$ is isomorphic to the sheaf $\mathcal T^\theta_{\bf b}$ of $W_{p,q}$-equivariant morphisms $f:\specr\rightarrow T_\theta$ such that, if $p=q+1$, $t_1(f(x)) = t_0(f(x))$ at all points $x \in \specr$ with $d_1(x) = 0$.
    \end{itemize}
\end{proposition}

\begin{proof}
For (i), let $z\in\Sigma$. The fibre $(\pi_*M)\otimes k(z)$ is a module over $\C[\lambda]/(\det(\lambda-\Phi_z))$, with $\lambda$ acting by $\Phi_z$, and it is cyclic if and only if $\Phi_z$ is regular in $\gl(n,\C)$. By Nakayama's lemma, this holds for all $z$ if and only if $\pi_*M$ is locally a cyclic $\pi_*\mathcal O_{S_{\bf b}}$-module, i.e. (comparing the ranks of $\pi_*M$ and $\pi_*\mathcal O_{S_{\bf b}}$ over $\Sigma$) if and only if $M$ is a line bundle on $S_{\bf b}$ (compare \cite[Remark 3.7]{BNR}). Since $r\leq 1$, by Remark \ref{RegularEvalsrmk} an element of $\mathfrak{m}_{p,q}$ is regular if and only if it is regular in $\gl(n,\C)$. If $p=q$, $S_{\bf b} = S^{sm}_{\bf b}$ is smooth by Lemma \ref{QSSmoothlem}(i), so the torsion-free sheaf $M$ is a line bundle.

For (ii), if $x \in \mathfrak{m}_{p,q}$ is regular then it is regular in $\gl(n,\C)$, so $C_{\GL(n,\C)}(x) = \C[x]^\times$ and $C_{H_{p,q}}(x) = (\C[x]^\times)^\theta$ consists of the $g(x)$ with $g$ even, as $\theta(g(x)) = g(-x)$. Globally, since $M$ is a line bundle, $\mathcal End_{\mathcal O_{S_{\bf b}}}(M) = \mathcal O_{S_{\bf b}}$, so the sheaf of local automorphisms of $(V\oplus W,\Phi)$ as a $\GL(n,\C)$-Higgs bundle is $\pi_*\mathcal O^\times_{S_{\bf b}}$, acting through $\lambda \mapsto \Phi$; the automorphisms commuting with the involution (\ref{vbundleautomorphismeqn}) are the $\sigma$-invariant ones. Finally, $\pi_*\mathcal O_{S_{\bf b}} = \mathcal O_\Sigma[\lambda]/(\lambda^rP_{\bf b}(\lambda^2))$ is free over $\mathcal O_\Sigma$ with basis $1,\lambda,\dots,\lambda^{n-1}$, on which $\sigma$ acts by $\lambda^i\mapsto(-1)^i\lambda^i$; so its $\sigma$-invariant part is free with basis the even powers of $\lambda$, and it is the image of the injective homomorphism $\mathcal O_\Sigma[\eta]/(\eta^rP_{\bf b}(\eta))\rightarrow\pi_*\mathcal O_{S_{\bf b}}$, $\eta\mapsto\lambda^2$ (which is well defined since $\lambda^rP_{\bf b}(\lambda^2)$ divides $\lambda^{2r}P_{\bf b}(\lambda^2)$ for $r\leq 1$, and is injective since both sides are free of rank $q+r$). Hence $(\pi_*\mathcal O_{S_{\bf b}})^\sigma = (\pi_C)_*\mathcal O_{S_{\bf b}/\sigma}$.

For (iii), let $f = (f_1,\dots,f_q,f_0)$ be a $W_{p,q}$-equivariant morphism $\specr|_U\rightarrow T_\theta$. By Lemma \ref{CameralSetuplem}(iii), $f_1$ is $W^{(1)}_+$-invariant, $f_0$ is $W_{p,q}$-invariant, and $f_i(x) = f_1(w(x))$ for any $w \in W_{p,q}$ whose underlying permutation sends $i$ to $1$; so by Lemma \ref{CameralStructurelem}(iii), $f$ is the same as a unit $g_C$ on $C_{\bf b}|_U$ (with $f_i(x) = g_C(d_i(x)^2)$) and, if $p=q+1$, a unit $g_\Sigma$ on $U$. The points of $\specr$ with $d_1=0$ lie over the points $c_z\in C_{\bf b}$, $z \in D_{\bf b}$, so the condition in (iii) says $g_C(c_z) = g_\Sigma(z)$, i.e. that $(g_C,g_\Sigma)$ is a unit on the nodal curve $C_{\bf b}\cup\Sigma$.
\end{proof}

\begin{theorem}\label{QSCameralthm}
    Let ${\bf b}\in B^{sm}_{p,q}$.
    \begin{itemize}
        \item[(i)] If $p = q+1$, the regular Hitchin fibre $(h^{reg}_{q+1,q})^{-1}({\bf b})$ is isomorphic to ${\bf P}^\sigma_+(q+1,q)({\bf b})$, and hence to the Picard stack of $\mathcal J^\theta_{\bf b}$-torsors on $\Sigma$, i.e. of line bundles on the nodal curve $C_{\bf b}\cup\Sigma$ (Lemma \ref{QSPiclem}). In particular, its set of isomorphism classes is a torsor under $(\C^*)^{4q(g-1)}/\C^*$ over $\mathrm{Pic}(C_{\bf b})\times\mathrm{Pic}(\Sigma)$.
        \item[(ii)] If $p=q$, every $\U(q,q)$-Higgs bundle with Hitchin image ${\bf b}$ is regular, and there is a decomposition into open and closed substacks
        \begin{equation}\label{SignDecompeqn}
            h^{-1}_{q,q}({\bf b}) = \bigsqcup_{\epsilon:D_{\bf b}\rightarrow\{\pm 1\}}{\bf M}_\epsilon({\bf b}),
        \end{equation}
        where ${\bf M}_\epsilon({\bf b})$ consists of the $(M,\tilde{\sigma})$ such that $\tilde{\sigma}$ acts on $M_{x_z}$ by $\epsilon(z)$ for each $z\in D_{\bf b}$. Each ${\bf M}_\epsilon({\bf b})$ is non-empty and is a torsor under the Picard stack of $\mathcal J^\theta_{\bf b}$-torsors, which is ${\bf Pic}(C_{\bf b})$; and the Toledo invariant of the objects of ${\bf M}_\epsilon({\bf b})$ is
        \begin{equation}\label{ToledoSigneqn}
            \tau = 2q(g-1)-|\epsilon^{-1}(-1)|.
        \end{equation}
        In particular, ${\bf M}_{+1}({\bf b}) = {\bf Pic}^\sigma_+(S^{sm}_{\bf b}) = h_{q,q}^{-1}({\bf b};\tau_{\max})$ is the trivial torsor.
    \end{itemize}
\end{theorem}

\begin{proof}
For (i), by Propositions \ref{SpectralCorrespondenceprp} and \ref{JthetaSpectralprp}(i), the objects of $(h^{reg}_{q+1,q})^{-1}({\bf b})$ correspond to the pairs $(M,\tilde{\sigma})$ with $M$ a line bundle on $S_{\bf b}$ and $\tilde{\sigma}$ the identity on $M^{nil}$. For such $M$, locally $M\cong\mathcal O_{S_{\bf b}}$ and $M^{nil} = \mathrm{Ker}(\lambda) = P_{\bf b}(\lambda^2)M$, and multiplication by the $\sigma$-invariant function $P_{\bf b}(\lambda^2)$ induces a $\tilde{\sigma}$-equivariant isomorphism $M|_\Sigma = M/\lambda M\rightarrow M^{nil}\otimes K^{2q}$. Hence $\tilde{\sigma}$ is the identity on $M^{nil}$ if and only if it is the identity on $M|_\Sigma$, i.e. on the fibres of $M$ over all the fixed points of $\sigma$; this is condition $(*)$ of Definition \ref{def:pic_stack}, and proves the first statement. A $\mathcal J^\theta_{\bf b}$-torsor $\mathcal T$ corresponds to the line bundle $\mathcal T\times^{\mathcal J^\theta_{\bf b}}\pi_*\mathcal O_{S_{\bf b}/\sigma}$ on $S_{\bf b}/\sigma = C_{\bf b}\cup\Sigma$, and the remaining statements follow from Lemma \ref{QSPiclem}, recalling that $|D_{\bf b}| = 4q(g-1)$.

For (ii), every object of $h^{-1}_{q,q}({\bf b})$ is regular by Proposition \ref{JthetaSpectralprp}(i), and corresponds to a $\mathbb{Z}/2$-equivariant line bundle $(M,\tilde{\sigma})$ on $S_{\bf b} = S^{sm}_{\bf b}$, with no further condition since $r=0$. The sign $\epsilon(z)$ by which $\tilde{\sigma}$ acts on $M_{x_z}$ is locally constant in families, which gives (\ref{SignDecompeqn}). The Picard stack ${\bf Pic}(C_{\bf b})$ of $\mathcal J^\theta_{\bf b} = (\pi_C)_*\mathcal O^\times_{C_{\bf b}}$-torsors acts on ${\bf M}_\epsilon({\bf b})$ by $(M,\tilde{\sigma})\mapsto(M\otimes\rho^*L_C,\tilde{\sigma}\otimes\sigma^*)$, preserving $\epsilon$. If $(M,\tilde{\sigma})$ and $(M',\tilde{\sigma}')$ lie in ${\bf M}_\epsilon({\bf b})$, then $M'\otimes M^{-1}$, with the induced equivariant structure, acts by $+1$ at every fixed point, so by Kempf's descent lemma \cite[Th\'eor\`eme 2.3]{DNPicard} it is $\rho^*L_C$ for a line bundle $L_C$ on $C_{\bf b}$ which is unique up to unique isomorphism; so the action is simply transitive. For $A\subseteq D_{\bf b}$, the line bundle $\mathcal O_{S^{sm}_{\bf b}}(\sum_{z \in A}x_z)$ with its canonical $\mathbb{Z}/2$-equivariant structure (induced by $\sigma^*$ on rational functions) has a local generator $1/\lambda$ near $x_z$ for $z \in A$, on which $\sigma$ acts by $-1$, and the generator $1$ near $x_z$ for $z\notin A$; so all sign patterns $\epsilon$ occur.

Finally we compute the Toledo invariant. We have $b_q = \det(\Phi)$ and $\det(\Phi) = (-1)^q\det(\beta)\det(\gamma)$, so the section $\det(\gamma)$ of $\det(V)^{-1}\otimes\det(W)\otimes K^q$ is non-zero; we compute its zeros. Away from $D_{\bf b}$, $\Phi$ is invertible, so $\gamma$ is an isomorphism. Let $z\in D_{\bf b}$, let $u$ be a local coordinate on $\Sigma$ centred at $z$, and trivialise $K$ near $z$. By Lemma \ref{QSSmoothlem}, $\lambda$ is a local coordinate on $S^{sm}_{\bf b}$ at $x_z$ and $\eta = \lambda^2$ is a local coordinate on $C_{\bf b}$ at $c_z$; so $u = \lambda^{2k}\cdot a$ near $x_z$, where $k\geq 1$ is the ramification index of $\pi_C$ at $c_z$ and $a$ is a $\sigma$-invariant unit. Over a small neighbourhood $U$ of $z$, $\pi^{-1}(U)$ is the disjoint union of a $\sigma$-stable neighbourhood $U_0$ of $x_z$ and a $\sigma$-stable open set $U_1$ on which $\lambda$ is invertible; the summand $\pi_*(M|_{U_1})$ of $\pi_*M|_U$ is $\Phi$-stable, $\tilde{\sigma}$-stable, and $\Phi$ is invertible on it, so the corresponding blocks of $\beta$ and $\gamma$ are isomorphisms. On $U_0$, choose a generator $e$ of $M$ with $\tilde{\sigma}(e) = \epsilon(z)e$ (replace any generator $e'$ by $\frac{1}{2}(e'+\epsilon(z)\tilde{\sigma}(e'))$). Then $\pi_*(M|_{U_0})$ is free over $\mathcal O_U$ with basis $e,\lambda e,\dots,\lambda^{2k-1}e$, and $\lambda\cdot\lambda^{2k-1}e = u\,a^{-1}e$, where $a^{-1} = a_0+a_2\lambda^2+\dots+a_{2k-2}\lambda^{2k-2}$ with $a_i\in\mathcal O_U$ and $a_0(z)\neq 0$. If $\epsilon(z) = +1$, the invariant part (contributing to $V$) has basis $e,\lambda^2e,\dots,\lambda^{2k-2}e$, the anti-invariant part (contributing to $W$) has basis $\lambda e,\dots,\lambda^{2k-1}e$, and $\gamma$ (multiplication by $\lambda$ from the former to the latter) has identity matrix; so $\gamma$ is an isomorphism near $z$, while $\det(\beta)$ equals $\pm ua_0$ and so $\beta_z$ has a one-dimensional kernel. If $\epsilon(z) = -1$ the roles are exchanged: the invariant part has basis $\lambda e,\dots,\lambda^{2k-1}e$, the anti-invariant part has basis $e,\lambda^2e,\dots,\lambda^{2k-2}e$, $\beta$ is an isomorphism near $z$, and $\det(\gamma) = \pm ua_0$ has a simple zero at $z$. Therefore $\det(\gamma)$ vanishes exactly at the points of $\epsilon^{-1}(-1)$, each with multiplicity one, and
\begin{equation*}
    |\epsilon^{-1}(-1)| = \deg(W)+2q(g-1)-\deg(V) = 2q(g-1)-\tau,
\end{equation*}
since $\tau = \deg(V)-\deg(W)$ for $p=q$ by (\ref{Toledoeqn}). This proves (\ref{ToledoSigneqn}); the last statement follows, since $\epsilon\equiv +1$ if and only if $\tau = 2q(g-1)$ (compare Proposition \ref{SpectralToledoprp}).
\end{proof}

\begin{remark}\label{QSCameralrmk}
    The decomposition (\ref{SignDecompeqn}) reflects the fact, mentioned in Section \ref{CGerbeExtsbn}, that $(H_{q,q})_\theta$ is strictly larger than $H_{q,q}$. Indeed, if $g\in\GL(2q,\C)$ satisfies $\theta(g) = \lambda g$ with $\lambda\neq 1$, then $\lambda = -1$ since $\theta$ is an involution, so $g$ is block anti-diagonal; hence
    \begin{equation*}
        (H_{q,q})_\theta = H_{q,q}\sqcup g_0H_{q,q},\qquad g_0 = \begin{pmatrix}
            0 & I_q\\
            I_q & 0
        \end{pmatrix},
    \end{equation*}
    and conjugation by $g_0$ preserves $\mathfrak{m}_{q,q}$ and exchanges $\beta$ and $\gamma$. For $z \in D_{\bf b}$, the proof of Theorem \ref{QSCameralthm}(ii) shows that the regular element $\Phi_z\in\mathfrak{m}_{q,q}$ has a one-dimensional kernel, which lies in $W_z$ if $\epsilon(z)=+1$ and in $V_z$ if $\epsilon(z) = -1$; the regular elements of the fibre of $\chi_{q,q}$ through $\Phi_z$ form two $H_{q,q}$-orbits, distinguished in this way and exchanged by $g_0$ (they form a single $(H_{q,q})_\theta$-orbit by \cite[Theorem 9]{KR}). Accordingly, the operation $(V\oplus W,\Phi)\mapsto(W\oplus V,\Phi)$ (which, in terms of $\mathfrak{m}_{q,q}$-valued Higgs fields, is conjugation by $g_0$) exchanges the $\pm1$-eigenbundles of the involution (\ref{vbundleautomorphismeqn}), so it replaces $\tilde{\sigma}$ by $-\tilde{\sigma}$, $\epsilon$ by $-\epsilon$ and $\tau$ by $-\tau$, consistently with (\ref{ToledoSigneqn}). This is why the description of \cite{GPPN} for $p=q$ involves the larger group $(H_{q,q})_\theta$ and a finite extension of the group scheme of regular centralisers.
\end{remark}

\begin{remark}\label{GPPNComparisonrmk}
    By Proposition \ref{JthetaSpectralprp}(iii), $\mathcal J^\theta_{\bf b}$-torsors are the same as $\mathcal T^\theta_{\bf b}$-torsors, where $\mathcal T^\theta_{\bf b}$ is defined in terms of $W_{p,q}$-equivariant maps from the real cameral cover $\specr$ to $T_\theta$, with a condition at the ramification points; as in \cite{DG}, such torsors can be described as $W_{p,q}$-equivariant $T_\theta$-bundles on $\specr$ satisfying conditions at the ramification points. Thus Theorem \ref{QSCameralthm} can be viewed as an explicit form, for $\U(p,q)$, of the description of regular Higgs bundles for quasi-split real forms in terms of cameral data given in \cite{GPPN}, with the sign patterns $\epsilon$ of Theorem \ref{QSCameralthm}(ii) accounting for the components of the regular fibre in the case $p=q$. In particular, this explains the name \emph{cameral data} used in Section \ref{Regularsbn}.
\end{remark}

\begin{example}\label{U21ex}
Let us analyse the case of $\U(2,1)$, so $q = r = 1$ and $n=3$. A point of $B_{2,1}$ is a section $b_1$ of $K^2$, $P_{\bf b}(\eta) = \eta+b_1$, and ${\bf b}\in B^{sm}_{2,1}$ if and only if $b_1$ has simple zeros; $D_{\bf b}$ is the set of its $4(g-1)$ zeros. The curve $C_{\bf b} = \{\eta = -b_1\}$ is a copy of $\Sigma$ (in particular it is smooth), $S^{sm}_{\bf b} = \{\lambda^2 = -b_1\}$ is the double cover of $\Sigma$ branched over $D_{\bf b}$, and $S_{\bf b} = S^{sm}_{\bf b}\cup\Sigma$. The real cameral cover is $\specr = \{d_1^2 = -b_1\}\cong S^{sm}_{\bf b}$, with $W_{2,1} = \{\pm 1\}$. The complex cameral cover is
$$
\specc = \{(\lambda^+,\lambda^-,\lambda_0)\ |\ \lambda^++\lambda^-+\lambda_0 = 0,\ \lambda^+\lambda^-+\lambda^+\lambda_0+\lambda^-\lambda_0 = b_1,\ \lambda^+\lambda^-\lambda_0 = 0\},
$$
the union of the three translates $\{(d,-d,0)\}$, $\{(d,0,-d)\}$ and $\{(0,d,-d)\}$ (with $d^2=-b_1$) of $\specr$, which meet pairwise over $D_{\bf b}$; the transpositions $(\lambda^+\ \lambda^-)$, $(\lambda^+\ \lambda_0)$ and $(\lambda^-\ \lambda_0)$ restrict to the covering involutions of the three translates, respectively. The curve $S_{\bf b}/\sigma = C_{\bf b}\cup\Sigma$ consists of two copies of $\Sigma$ glued at the points of $D_{\bf b}$, so
$$
\mathcal J^\theta_{\bf b}(U) = \{(g_1,g_0)\in\mathcal O^\times(U)^2\ |\ g_1(z) = g_0(z) \text{ for } z \in D_{\bf b}\cap U\}.
$$
By Theorem \ref{QSCameralthm}(i), regular $\U(2,1)$-Higgs bundles with Hitchin image ${\bf b}$ correspond to triples $(L_1,L_0,(\varphi_z)_{z \in D_{\bf b}})$ of two line bundles on $\Sigma$ and isomorphisms $\varphi_z:(L_1)_z\rightarrow(L_0)_z$. This agrees with Proposition \ref{RegSpecCorrprp}, where the fibres $(\C\backslash\{0\})^{4(g-1)}$ lie over ${\bf N}(1)\times{\bf Pic}^\sigma_+(S^{sm}_{\bf b})\cong{\bf N}(1)\times{\bf Pic}(C_{\bf b})$ (Corollary \ref{SpectralCorrGeom2cor}), and the dimension $6(g-1)$ of this stack is $\dim{\bf M}(2,1)-\dim B_{2,1} = 9(g-1)-3(g-1)$. For $\SU(2,1)$, the relevant Picard substack is ${\bf P}^\sigma_{0,+}(2,1)$ of Section \ref{CGerbeExtsbn}, the kernel of the norm map; in terms of the triples above, the norm is $(L_1,L_0,(\varphi_z))\mapsto L_0\otimes L_1^{\otimes 2}$.
\end{example}

\subsection{Abelianised cameral data in the non quasi-split case}\label{sec:cam_non_quasi_split}
When $p>q+1$, namely, in the non quasi split case, the first author proposes in \cite{Fruh} an ``abelianised'' cameral datum. In some sense, this approach is dual to the one which we take in Section \ref{CGerbeExtsbn}. The calculations below elaborate on details sketched in \cite[Example 7.26]{Fruh}.

The construction of \cite{Fruh} rests on a description of regular $\U(p,q)$-Higgs bundles as Higgs bundles valued in a certain sheet of the Lie algebra $\gl(n,\C)$. We do not need the full background here, but we recall the relevant details.

To any real group $G_\R$, we can associate a Levi subgroup $L$ in the complexification $G$ of $G_\R$, well-defined up to conjugacy. Taking a maximal toral subalgebra $\mathfrak{a}$ in the isotropy representation space $\mathfrak{m}$ as in Sections \ref{CGerbeExtsbn} and \ref{sec:cam_quasi_split}, we define $L = C_G(\mathfrak{a})$. The abelianisation of $L$ defines a torus $Z = L/[L,L]$, whose Lie algebra we denote $\mathfrak{z}$. There is a finite group $W_L = N_G(L)/L$ which acts on $Z$ (and hence also on $\mathfrak{z}$).

In the case that $G_\R = \U(p,q)$, we have 
\begin{equation}
  L_{p,q}=C_{\GL(n;\C)}(\mathfrak{a}_{p,q}) \cong \GL(r,\C) \times \prod_{i=1}^{2q} \C^*.   
\end{equation}
The torus $Z_{p,q} \cong (\C^*)^{2q+1}$, where the last factor of $\C^*$ arises from the determinant of the factor of $\GL(r,\C)$ in $L_{p,q}$; and $W_{L_{p,q}} \cong S_{2q}$ acts by permutation on the first $2q$ factors of $\C^*$ in $Z_{p,q}$. There is an inclusion $\mathfrak{a}_{p,q} \hookrightarrow \mathfrak{z}_{p,q}$, which induces a map $\mathfrak{a}_{p,q}/W_{p,q} \rightarrow \mathfrak{z}_{p,q}/W_{L_{p,q}}$. Thus, any point ${\bf b} \in B_{p,q}$ determines a map
\begin{equation}
    {\bf b}:\Sigma \rightarrow\mathfrak{z}_{p,q} \otimes K/W_{L_{p,q}}.
\end{equation}
This determines a variant of the cameral curves  of Definition \ref{defi cam covers} by pullback:
\begin{equation}
\begin{tikzcd}
\check{S}^{p,q}_{\bf b} \arrow[d] \arrow[r] & \mathfrak{z}_{p,q} \otimes K \arrow[d] \\
\Sigma \arrow[r, "{\bf b}"]            & \mathfrak{z}_{p,q} \otimes K/W_{L_{p,q}}      
\end{tikzcd}
\end{equation}
In the terminology of \cite{Fruh}, $\check{S}_{\bf b}$ is the \emph{$\fs_{p,q}$-cameral curve} where $\fs_{p,q}$ is the Dixmier sheet corresponding to the Levi subgroup $L_{p,q}$ in $G$. The group $W_{L_{p,q}}$ acts on $\check{S}^{p,q}_{\bf b}$; and the defining involution for $\U(p,q)$ given by $\theta_{p,q}$ as in (\ref{eq theta 2}) determine involutions $\theta_{p,q}$ on the torus $Z_{p,q}$ and the group $W_{L_{p,q}}$, and also an involution $(-\theta_{p,q})$ on the curve $\check{S}^{p,q}_{\bf b}$. Let $W_{p,q;\theta} = W_{L_{p,q}} \rtimes \Z/2$; this acts on $Z_{p,q}$ and $\check{S}^{p,q}_{\bf b}$ via these involutions.

The basic objects for the abelianised cameral data of \cite{Fruh} are \emph{ $W_{p,q;\theta}$-equivariant $Z_{p,q}$-bundles} on $\check{S}^{p,q}_{\bf b}$; these are $Z_{p,q}$-bundles $Q$ together with isomorphisms $w^*Q^w \cong Q$ for every $w \in W_{p,q;\theta}$. The theorem of \cite{Fruh} can be stated as follows.

\begin{theorem}\label{AbnCamthm}\cite[Theorem 7.20]{Fruh}
     There is a canonical factorisation of $h_{p,q}^{reg}:{\bf M}^{reg}(p,q) \rightarrow B_{p,q}$ as
     \begin{equation}\label{AbnHitchinFacteqn}
    \begin{tikzcd}
        {{\bf M}^{reg}(p,q)} \arrow[r, "{\mathrm{Ab}_{p,q}}"] & {{\bf M}^{ab}(p,q)} \arrow[r, "h^{ab}_{p,q}"] & {B_{p,q}}
        \end{tikzcd}
     \end{equation}
     where $h^{ab}_{p,q}$ is an abelian fibration.

     For a suitably generic point ${\bf b} \in B_{p,q}$, there is a finite, open, and closed map $\phi:(h^{ab}_{p,q})^{-1}({\bf b}) \rightarrow {\bf C}_{p,q}({\bf b})$, where ${\bf C}_{p,q}({\bf b})$ is the stack of $W_{p,q;\theta}$-equivariant $Z_{p,q}$-bundles $Q$ on $\check{S}^{p,q}_{\bf b}$ with the property that:
    \begin{itemize}
        \item[ACD1] For each ramification point $x \in \check{S}^{p,q}_{\bf b}$, the induced $\mathrm{Stab}_{W_{p,q;\theta}}(x)$-action on the fibre $Q_x$ is trivial.
    \end{itemize}
\end{theorem}

The stack ${\bf M}^{ab}(p,q)$ and the maps $\mathrm{Ab}_{p,q}$ and $h^{ab}_{p,q}$ are constructed in \cite{Fruh} using the gerbe considered in Section \ref{CGerbeExtsbn}. We use the notation of that section, and view ${\bf M}^{reg}(p,q)$ as 
$${\bf M}^{reg}(p,q) = \mathrm{Sec}(\Sigma, [\m_{p,q}^{reg} \otimes K/H_{p,q}])$$
as in (\ref{UpqStackLie2eqn}). We recall by Proposition \ref{Upqgerbeprp} that $[\m_{p,q}^{reg} \otimes K/H_{p,q}]$ is a trivial gerbe over $\mathfrak{c}_{p,q;K}$, which is trivialised by any choice of local Hitchin-Kostant-Rallis section $\boldsymbol{\kappa}_{p,q}$; and a choice of structure group of the gerbe is given by $\boldsymbol{\kappa}_{p,q}^*\mathcal I_{p,q}$ where $\mathcal I_{p,q}$ is the group stack on $[\m_{p,q}^{reg}\otimes K/H_{p,q}]$ induced by the $H_{p,q}$-centraliser group scheme on $\m_{p,q}$. 

It is shown in \cite[Proposition 4.24 \& Proposition 7.15]{Fruh} that there is a smooth commutative group scheme $\mathcal I^{ab}_{p,q}$ on $\mathfrak{c}_{p,q;K}$ which defines an abelianisation for $\boldsymbol{\kappa}_{p,q}^*\mathcal I_{p,q}$ in the category of smooth separated group schemes over $\mathfrak{c}_{p,q;K}$; moreover this abelianisation does not depend on the choice of local HKR section $\boldsymbol{\kappa}_{p,q}$. This induces a factorisation of the gerbe as
\begin{equation}\label{AbnGerbeFacteqn}
\begin{tikzcd}
{[\m_{p,q}^{reg} \otimes K/H_{p,q}]} \arrow[r] & {[\m_{p,q}^{reg} \otimes K/H_{p,q}]^{ab}} \arrow[r] & {\mathfrak{c}_{p,q;K}}
\end{tikzcd} 
\end{equation}
by \cite[Proposition 4.27]{Fruh}, where $[\m_{p,q}^{reg} \otimes K/H_{p,q}]^{ab}$ is a trivial gerbe over $\mathfrak{c}_{p,q;K}$ with structure group $\mathcal I^{ab}_{p,q}$. The stack ${\bf M}^{ab}(p,q)$ is defined as
\begin{equation}
    {\bf M}^{ab}(p,q) = \mathrm{Sec}(\Sigma,[\m_{p,q}\otimes K/H_{p,q}]^{ab})
\end{equation}
and the factorisation (\ref{AbnHitchinFacteqn}) is induced by (\ref{AbnGerbeFacteqn}).

Theorem \ref{AbnCamthm} applies (with suitable modifications) to arbitrary real groups, but we can make all of the ingredients in the theorem completely explicit in our case of $G_\R = \U(p,q)$ as follows.

\begin{proposition}\label{UpqAbnprp}
Suppose $p-q>1$.
    \begin{itemize}
        \item[(i)] The stack ${\bf M}^{ab}(p,q)$ can be identified with ${\bf Pic}(\Sigma) \times {\bf M}^{reg}(q,q;2q(g-1))$ over $B_{p,q}$ (using the canonical isomorphism $B_{p,q} \cong B_{q,q}$ of Remark \ref{SpectralCurvesrmk}).
        \item[(ii)] The abelianisation map $\mathrm{Ab}_{p,q}:{\bf M}^{reg}(p,q) \rightarrow {\bf M}^{ab}(p,q)$ can be identified with the composition
        \begin{equation}\label{Uqqabneqn}
\begin{tikzcd}
{{\bf M}^{reg}(p,q)} \arrow[r, "{F_{p,q}}"] & {{\bf N}(r) \times {\bf M}^{reg}(q,q;2q(g-1))} \arrow[r, "\det \times \mathrm{id}"] & {{\bf Pic}(\Sigma) \times {\bf M}^{reg}(q,q;2q(g-1))}.
\end{tikzcd}
        \end{equation}
        \item[(iii)] For any ${\bf b} \in B^{sm}_{p,q}$, the $\fs_{p,q}$-cameral curve $\check{S}^{p,q}_{\bf b}$, together with its involution $(-\theta_{p,q})$ and action of $W_{L_{p,q}} = \sigma_{2q}$, can be identified with the $\GL(2q;\C))$-cameral cover $\speccqq$ of Definition \ref{defi cam covers} with its involution $(-w_0)$ and action of $W_{2q}$.
        \item[(iv)] The torus $Z_{p,q}$, with its involution and action of $\sigma_{2q}$, can be identified with $D_{q,q} \times \C^*$, where $D_{q,q}$ is the maximal torus in $\GL(2q;\C)$ with the involution $\theta_{q,q}$ of (\ref{eq theta 2}) and permutation action of $\sigma_{2q}$, and the involution and $\sigma_{2q}$-action on the second factor $\C^*$ are both trivial.
    \end{itemize}
\end{proposition}

\begin{proof}
    Parts (iii) and (iv) follow from the descriptions of $Z_{p,q}$ and $W_{L_{p,q}}$ we have given above. 

    For parts (i) and (ii), we will identify $[\m^{reg}_{p,q} \otimes K/H_{p,q}]^{ab}$ with a substack of ${\bf B}\C^* \times [\m^{reg}_{q,q} \otimes K/H_{q,q}]$. Let $s:X\rightarrow \mathfrak{c}_{p,q;K}$ be a $\mathfrak{c}_{p,q;K}$-scheme, and consider an $X$-point of $[\m_{p,q}^{reg} \otimes K/H_{p,q}],$ i.e. a ``local regular $\U(p,q)$-Higgs bundle'' on $X$ over $s$. Explicitly, this is defined by a pair $(V \oplus W, \Phi)$ where $V$ and $W$ are vector bundles on $X$ of rank $p$ and $q$ respectively, and $\Phi$ is a section of $E(\m_{p,q}) \otimes s^*K$ with the usual block diagonal form (\ref{UpqHiggseqn}) such that:
    \begin{itemize}
        \item the characteristic equation of $\Phi$ determines the structure map $s:X\rightarrow \mathfrak{c}_{p,q;K}$;
        \item and $\Phi_x$ defines a regular element in $\m_{p,q}$ for every $x \in X$.
    \end{itemize}
As in Proposition \ref{Decompositionprp} and Remark \ref{RegularUpqHiggs2rmk}, one can define a kernel-quotient map
\begin{equation}\label{LocalDecompeqn}
    F_{p,q}:[\m_{p,q}^{reg} \otimes K/H_{p,q}] \rightarrow {\bf B}\GL(r;\C) \times [\m_{q,q}^{reg} \otimes K/H_{q,q}],
\end{equation}
as a map of stacks over $\mathfrak{c}_{p,q;K} = \mathfrak{c}_{q,q;K}$;
and the determinant map on the factor of ${\bf B}\GL(r;\C)$ induces a map
\begin{equation}\label{BigLocalAbeqn}
  \alpha_{p,q}:[\m_{p,q}^{reg} \otimes K/H_{p,q}] \rightarrow {\bf B}\C^* \times [\m_{q,q}^{reg} \otimes K/H_{q,q}].
\end{equation}
If we let $\m_{q,q}^{reg;\circ} \subseteq\m^{reg}_{q,q}$ be the open subset of points in $\m^{reg}_{q,q}$ of the form 
$$ \begin{pmatrix}
        0_q & B\\
        C & 0_q
    \end{pmatrix}$$
where $C$ is an isomorphism, one can see that $\alpha_{p,q}$ factors through
$${\bf B}\C^* \times [\m_{q,q}^{reg;\circ} \otimes K/H_{q,q}].$$
Moreover, the map of stacks
\begin{equation}\label{LocalAbeqn}
  \alpha_{p,q}:[\m_{p,q}^{reg} \otimes K/H_{p,q}] \rightarrow {\bf B}\C^* \times [\m_{q,q}^{reg;\circ} \otimes K/H_{q,q}].
\end{equation}
is essentially surjective e.g., by Lemma \ref{UpqGeometricQlem}. Thus, there is a factorisation of gerbes
\begin{equation}
\begin{tikzcd}
{[\m_{p,q}^{reg} \otimes K/H_{p,q}]} \arrow[r] & {{\bf B}\C^* \times[\m^{reg;\circ}_{q,q} \otimes K/H_{q,q}]} \arrow[r] & {\mathfrak{c}_{p,q;K}}.
\end{tikzcd}
\end{equation}
We claim that this can be identified with the factorisation (\ref{AbnGerbeFacteqn}); given this, parts (i) \& (ii) follow, since 
\begin{equation}
    {\bf M}^{reg}(q,q;(2q(g-1)) = \mathrm{Sec}(\Sigma,[\m^{reg;\circ}_{q,q} \otimes K/H_{q,q}])
\end{equation}
by Remark \ref{UqqMfrmk}.

To prove this claim, it suffices  by \cite[Remark A.2]{AOV} to show that the induced map on structure groups of the gerbes over $\mathfrak{c}_{p,q;K}$ is the abelianisation map in the category of separated smooth group schemes. This can be seen on the locus $\mathfrak{c}_{p,q;K}^{rs}$ over which the quotient map $\mathfrak{a}_{p,q}\otimes K \rightarrow \mathfrak{c}_{p,q;K}$ is unramified: on this locus the map on structure groups can fibrewise be identified with the abelianisation map for $C_{H_{p,q}}(\mathfrak{a}_{p,q})$. But then, the structure group for the gerbe $[\mathfrak{m}^{reg;\circ}_{q,q} \otimes K/H_{q,q}]$ is separated, commutative and smooth over $\mathfrak{c}_{p,q;K}$, as it is a $K$-twisted descent of the $H_{q,q}$-centraliser group scheme on $\mathfrak{m}_{q,q}^{reg;\circ}$ which is affine and smooth by \cite[Lemma 5]{GPPN}. Hence, by the universal property of abelianisation and by Zariski's main theorem this proves the claim, and hence the proposition.
\end{proof}

The consequence of Theorem \ref{QSCameralthm} and Proposition \ref{UpqAbnprp} is the following.

\begin{corollary}\label{Upqcamcor}
    For ${\bf b} \in B_{p,q}^{sm}$, the abelianised cameral data of \cite{Fruh} for a regular $\U(p,q)$-Higgs bundle is equivalent to a pair $(L_1,L_2)$ where $L_1$ is a line bundle on $C_{\bf b}$ and $L_2$ is a line bundle on $\Sigma$.
    
    Moreover, the map $\phi:(h^{ab}_{p,q})^{-1}({\bf b}) \rightarrow {\bf C}_{p,q}({\bf b})$ can be chosen to be an isomorphism.
\end{corollary}

\begin{remark}
    In the abelianised cameral data for a regular $\U(p,q)$-Higgs bundle $(V \oplus W,\Phi)$ of Corollary \ref{Upqcamcor}, $L_1$ corresponds to the cameral data for the quotient $\U(q,q)$-Higgs bundle $(V/\Ker(\Phi)\oplus W,\overline{\Phi})$ and $L_2$ is the line bundle $\det(\Ker(\Phi))$.

    For $\SU(p,q)$, the abelianised cameral data can instead be given by pairs $(L_1,L_2)$ such that $\mathrm{Nm}(L_1)\cong L_2^{-1}$. See also \cite[Example 7.26]{Fruh} where that case is sketched.
\end{remark}

We note in comparison with Section \ref{CGerbeExtsbn} that the data of the abelianisation appears to be weaker than that of the centre when $\U(p,q)$ is non-quasi-split; the central part also includes information about the extension data missing from Corollary \ref{Upqcamcor}. On the other hand, there is no way to directly produce central data from a given $\U(p,q)$-Higgs bundle; instead the central data is encoded within the symmetries of the Hitchin fibre.

\bibliographystyle{plain}
\bibliography{bibliography}
\end{document}